\documentclass{elsarticle}
\usepackage[utf8]{inputenc}
\usepackage{amsmath,amsfonts,amssymb,amsthm}
\usepackage{graphicx,xcolor}
\usepackage{caption,subcaption}
\usepackage{booktabs,multirow}
\usepackage{algorithm,algpseudocode}
\usepackage{enumitem,natbib}
\usepackage{adjustbox,rotating}
\usepackage{geometry,placeins,needspace}
\usepackage[absolute,overlay]{textpos}
\usepackage{titlesec}
\usepackage{colortbl}
\titleformat{\subsection}
{\normalfont\bfseries}
{\thesubsection.}{0.8em}{}
\usepackage[colorlinks,linkcolor=blue,anchorcolor=blue,linktocpage=true,urlcolor=blue,citecolor=blue]{hyperref}
\makeatletter
\renewcommand{\@biblabel}[1]{[#1]}

\def\ps@pprintTitle{%
	\let\@oddhead\@empty % 清空页眉
	\let\@evenhead\@empty % 清空偶页页眉
	\let\@oddfoot\@empty % 清空页脚
	\let\@evenfoot\@oddfoot % 偶页页脚也清空
}
\def\@authormark#1{\textsuperscript{\alph{#1}}} % 作者标记转字母
\def\@addressmark#1{\textsuperscript{\alph{#1}}} % 地址标记保持字母
\makeatother

\journal{}
\title{\textbf{A new subspace minimization conjugate gradient method with an adaptive initial stepsize strategy for vector optimization}}

\author[1]{Can He}
\author[1,2]{Zexian Liu\corref{cor2}}
\date{}

\address[1]{School of Mathematics and Statistics, Guizhou University, 550025, Guiyang, China}
\address[2]{Guizhou Provincial Key Laboratory of Applied Mathematics and Computing Power Algorithms, Guizhou University, Guiyang, 550025, Guizhou, China}

\cortext[cor2]{Corresponding author at: School of Mathematics and Statistics, Guizhou University, 550025, Guiyang, China.
	\hspace{50em}E-mail addresses: hecan2025@163.com (C. He),  liuzexian2008@163.com (Z. Liu).}

\allowdisplaybreaks[2]
\begin{document}
\begin{frontmatter}
\begin{abstract}
Subspace minimization conjugate gradient (SMCG) methods, as extensions of traditional conjugate gradient methods, have shown significant theoretical advantages and achieved numerical improvements for scalar unconstrained optimization. However, they have received little attention in vector optimization so far. The SMCG method of Liu et al. (J. Optim. Theory Appl., 200(2), 820–851, 2024) has the finite termination property without any line search when minimizing two-dimensional convex quadratic functions and has demonstrated promising numerical performance. In this work, we extend this SMCG method for scalar unconstrained optimization to vector optimization with respect to the nonnegative orthant by incorporating a modified Liu–Storey search direction. To accelerate the proposed method, we also develop an adaptive initial stepsize strategy that combines memoryless BFGS approximations for the individual objectives with a scaling rule based on recent stepsizes. We prove that the search directions satisfy the sufficient descent property and establish global convergence of the proposed method under the strong Wolfe line search. Numerical experiments compare the proposed method with several efficient CG methods, confirming its effectiveness and demonstrating that it yields competitive approximate Pareto fronts.
\end{abstract}
\end{frontmatter}
	
\textbf{Keywords}
Vector optimization $\cdot$ Conjugate gradient method $\cdot$ Pareto optimality $\cdot$ Sufficient descent condition $\cdot$ Global convergence
	
\section{Introduction}\label{sec:introduction}
Vector optimization problems have wide and important applications in many fields such as engineering design \cite{ed}, location problems \cite{lp, lp2}, antenna design \cite{ed}, finance and economics \cite{fe}, aerospace engineering \cite{ae}, and waste management \cite{wm}. The development of efficient algorithms for solving such problems has long been a central topic in the field of numerical optimization. For unconstrained vector optimization problems, iterative algorithms have become mainstream methods due to their advantage of flexible adaptation to different problem characteristics. 

\hspace{2em}We consider the following unconstrained vector optimization problem
\begin{align} \label{1}
	\min_{O} F(x), \quad x \in \mathbb{R}^n, 
\end{align}
where $F: \mathbb{R}^n \to \mathbb{R}^m$ is a continuously differentiable vector-valued function, and the partial order relation $\preceq_O$ (and its strict form $\prec_O$) is induced by a closed, convex, pointed cone $O \subseteq \mathbb{R}^m$ with a nonempty interior. Let $\text{int}(O)$ be the interior of the cone $O$. The partial order relations $\preceq_O$ (and $\prec_O$) are defined by 
\begin{align*}
	M \preceq_O N \Leftrightarrow N - M \in O \quad (M \prec_O N \Leftrightarrow N - M \in \text{int}(O)).
\end{align*}
When the partial order relation is induced by the nonnegative orthant $\mathbb{R}^m_+$, the problem \eqref{1} reduces to the classical multi-objective optimization problem. 
 In this paper, we study smooth finite-dimensional vector optimization with \(O=\mathbb R_+^m\), and  use the canonical basis as the generating set of the dual cone.

\hspace{2em}Unlike single-objective optimization, which aims to seek the minimal value of a scalar objective function $f(x)$, the core goal of solving vector optimization problems \eqref{1} is to find points that can characterize the trade-off relationships among various objective functions of the vector-valued function $F(x)$. Among various criteria for characterizing solution sets, Pareto optimality is a commonly used criterion, defined as follows: a point $x^* \in \mathbb{R}^n$ is said to be an $O$-Pareto-optimal point for the mapping $F$ if no point $x \in \mathbb{R}^n$ satisfies both $F(x) \preceq_{{O}} F(x^*)$ and $F(x) \neq F(x^*)$.

\hspace{2em}The cone order used to define Pareto optimality also provides a framework for studying extremal elements in more general spaces. Farajzadeh \cite{farajzadeh2024} investigated the existence of maximal and minimal elements of sets preordered by convex cones in real linear spaces. Antczak and Farajzadeh \cite{antczak2023} studied nonsmooth vector optimization and provide optimality conditions and exact-penalty results for semi-infinite multiobjective problems with interval-valued functions. Khazayel and Farajzadeh \cite{khazayel2022} derived sufficient optimality conditions for approximate local Pareto solutions to vector problems. Such vector problems involve differences of convex mappings.

\hspace{2em}Recently, nonlinear conjugate gradient (CG) methods have garnered considerable attention for solving vector optimization problems. Several important developments  have been made across various CG families. For instance, Hu et al. \cite{hu2024alternative} extended the Hager-Zhang CG method \cite{HZ} to vector optimization, showing that the sufficient descent condition can be satisfied without relying on the line search  or convexity assumptions. For Dai-Liao-type methods \cite{dai2001}, Zhang et al. \cite{zhang2025dl} extended four scalar variants to vector optimization and proved their global convergence. For the Polak-Ribière-Polyak (PRP) method, Chen et al. \cite{chen2025prp} proposed a modified PRP method with a new nonnegative conjugate parameter, eliminating the need for the usual truncation step. Meanwhile, Hu et al. \cite{hu2025prp} introduced  another modified PRP  scheme that guarantees a descent direction without relying on an inner loop or a highly accurate line search, even when the conjugate parameter is negative. To overcome the issue  that the Liu-Storey method \cite{goncalves2022liu}  may not produce a descent direction, Peng et al. \cite{peng2025ls} introduced a modified version that works with the standard Wolfe line search. Furthermore, inspired by Kou and Dai’s self-scaling memoryless BFGS algorithm, Chen et al. \cite{chen2026three} designed a three-term CG-type method that guarantees sufficient descent without  line search. Lastly, Fukuda et al. \cite{fukuda2022conjugate} put forward a conjugate direction-type method capable of achieving finite-step termination for strongly convex quadratic vector optimization problems.

\hspace{2em}Since nonlinear CG methods for unconstrained vector optimization were originally developed for unconstrained scalar optimization, we begin by introducing these methods in the context of single-objective minimization problems
\begin{align*}
	\min f(x), \quad x \in \mathbb{R}^n, 
\end{align*}
where $f: \mathbb{R}^n \to \mathbb{R}$ is smooth. Nonlinear CG methods have the following iterative form: $x_{k+1} = x_k + \alpha_k d_k$, where $\alpha_k > 0$ is the step size, and the search direction $d_k$ is given by
\begin{align*}
	d_k = 
	\begin{cases}
		-g_k, & \text{if } k = 0, \\
		-g_k + \beta_k d_{k-1}, & \text{if } k \geq 1,
	\end{cases}
\end{align*}
where $g_k = \nabla f(x_k)$. The choice of the conjugate parameter $\beta_k$ dictates the specific form of the CG method. Some classical and famous conjugate methods include the Fletcher-Reeves (FR) \cite{fr1964}, Polak-Ribière-Polyak (PRP) \cite{prp1969}, Dai-Yuan (DY) \cite{dai1999nonlinear}, and Hestenes-Stiefel (HS) \cite{hs1952} methods. The corresponding parameters for the above CG methods are defined as follows
\begin{align*}
	\beta_k^{FR} = \frac{\|g_k\|^2}{\|g_{k-1}\|^2}, \quad
	\beta_k^{PRP} = \frac{g_k^T y_{k-1}}{\|g_{k-1}\|^2},\quad
	\beta_k^{DY} = \frac{\|g_k\|^2}{d_{k-1}^T y_{k-1}}, \quad 
	\beta_k^{HS} = \frac{g_k^T y_{k-1}}{d_{k-1}^T y_{k-1}},
\end{align*}
where $y_{k-1}= g_k - g_{k-1}$, and $\|\cdot\|$ denotes the Euclidean norm. 

\hspace{2em}To fully exploit the search direction, Yuan and Stoer \cite{yuan1995subspace} designed the subspace minimization conjugate gradient (SMCG) method for single-objective problems. This method obtains the search direction by minimizing the approximate quadratic model within the two-dimensional subspace spanned by the current gradient and the previous search direction. By utilizing the two-dimensional subspace fully, SMCG methods possess theoretical advantages and nice numerical performance compared to traditional CG methods.

\hspace{2em}Recently, Liu et al. \cite{liu2024subspace} proposed a new SMCG method for unconstrained optimization, where the search direction is generated by projecting the search direction of the memoryless quasi-Newton method \cite{1977,1978}
\begin{align*}
	d_k^{PS} = -g_k + \left[ \frac{g_k^T y_{k-1}}{s_{k-1}^T y_{k-1}} - \left( \gamma_k + \frac{\|y_{k-1}\|^2}{s_{k-1}^T y_{k-1}} \right) \frac{g_k^T s_{k-1}}{s_{k-1}^T y_{k-1}} \right] s_{k-1} + \frac{g_k^T s_{k-1}}{s_{k-1}^T y_{k-1}} y_{k-1}
\end{align*}
into the two-dimensional subspace ${\Omega _k} = \text{Span} \left\lbrace g_k, s_{k-1} \right\rbrace$, where $s_{k-1}=\alpha_{k-1}d_{k-1}$. Evidently, $d_k^{PS}$ satisfies the Dai-Liao conjugate condition \cite{dai2001}: $(d_k^{PS})^T y_{k-1} = -\gamma_k g_k^T s_{k-1}$. In unconstrained optimization, the parameter $\gamma_k$ serves as the scaling factor for the memoryless quasi-Newton method and affects the numerical performance of the resulting algorithm. Generally, the following three choices for $\gamma_k$ are considered
\begin{align*}
	\gamma_k^{B} = \frac{s_{k-1}^T y_{k-1}}{\|s_{k-1}\|^2}, \quad
	\gamma_k^{H} = \frac{\|y_{k-1}\|^2}{s_{k-1}^T y_{k-1}}, \quad \text{and} \quad
	\gamma_k^{(1)} = 1.
\end{align*}
This leads to the following projection problem
\begin{align} \label{eq:dSMCG}
	\min_{\bar d_{k} \in \Omega_k} \left\| d_k^{PS} - \bar{d}_{k} \right\|_2^2,
\end{align}	
which yields the search direction 
\begin{align*} 
    \bar{d}_k = \widetilde{\zeta}_k g_k+ \widetilde{\beta}_k s_{k-1},
\end{align*}
where
\begin{align}\label{1a}
	\widetilde{\zeta}_k = \frac{1}{1 - \widetilde{\omega}_k} \left( -1 + \frac{g_k^T y_{k-1} g_k^T s_{k-1}}{s_{k-1}^T y_{k-1} \| g_k \|^2} \right), \;\; 
\end{align}
\begin{align}\label{1b}
	\widetilde{\beta}_k = \frac{1 - 2\widetilde{\omega}_k}{1 - \widetilde{\omega}_k} \frac{g_k^T y_{k-1}}{s_{k-1}^T y_{k-1}} - \widetilde{a}_k \frac{g_k^T s_{k-1}}{s_{k-1}^T y_{k-1}}.
\end{align}
Here, $\widetilde{\omega}_k=\frac{(g_k^T s_{k-1})^2}{\| g_k \|^2 \| s_{k-1} \|^2}$ and $\widetilde{a}_k = \left( \gamma_k + \frac{\| y_{k-1} \|^2}{s_{k-1}^T y_{k-1}} - \frac{s_{k-1}^T y_{k-1}}{(1 - \widetilde{\omega}_k) \| s_{k-1} \|^2} \right)$. Therefore, the  search direction $d_k$ for the SMCG method \cite{liu2024subspace} is given by
\begin{align} \label{15}
	d_k = 
	\begin{cases} 
		-g_k, & \text{if } k = 0 \text{ or } \widetilde{\omega}_k > \widetilde{\xi}_1, \\
		\widetilde{\zeta}_k g_k + \widetilde{\beta}_k s_{k - 1}, & \text{otherwise},
	\end{cases}
\end{align}
where $0<\widetilde{\xi}_1<1$. The new SMCG method \cite{liu2024subspace} is different from Yuan and Stoer’s method \cite{yuan1995subspace} in the way of generating the search direction and possesses the finite termination property when minimizing two-dimensional strictly convex quadratic functions without using line search.

\hspace{2em}Despite SMCG methods have robust theoretical properties and strong empirical performance, the research on generalizing SMCG to solve vector optimization problems has been relatively scarce. Currently, we can only find a subspace minimization Barzilai-Borwein method  for solving multi-objective optimization problems \cite{chen2025bb}.  Motivated by the nice theoretical property and good numerical effect of SMCG methods, it is interesting to study the new SMCG method \cite{liu2024subspace} for vector optimization.

\hspace{2em}In this paper, we extend the projection-based
scalar SMCG method of Liu et al. \cite{liu2024subspace} to unconstrained
vector optimization and propose the SMCG-W method. Our main contribution lies in an adaptive search direction for vector optimization, which employs two thresholds to select between a pair of update rules governing the coefficient of the steepest-descent direction and the conjugate parameter.  Within the subspace update, we scale negative conjugate parameters by a positive factor chosen to guarantee the sufficient descent property. Additionally, we devise an adaptive initial stepsize strategy to reduce computational overhead. This strategy adopts Barzilai--Borwein (BB) scaling \cite{bb1988} to construct positive-definite memoryless BFGS approximations for each objective function and subsequently adjusts the trial stepsize using historical accepted stepsize information. We establish the sufficient descent condition and prove global convergence under the strong Wolfe line search. \label{chg:contributions} In numerical experiments, we compare the SMCG-W method against the AVHZ \cite{hu2024alternative}, HS+ \cite{lucambio2018nonlinear}, LS+ \cite{goncalves2022liu}, and SD \cite{sd2000} methods with respect to computational cost and the quality of approximate Pareto fronts. The proposed SMCG-W method exhibits competitive performance, especially in terms of iteration count and CPU time. We further conduct two ablation studies to separately investigate the impacts of the direction update rule and the initial trial stepsize strategy.
	 
\hspace{2em}The rest of this paper is organized as follows. Section 2 introduces necessary notations and preliminary concepts. In Section 3, we derive the sufficient descent direction by extending the scalar-valued framework and formulate the general iterative schemes of the SMCG-W method for vector optimization. Section 4 establishes the global convergence of the proposed method. 
Section 5 presents the experimental settings, comparisons, and ablation studies.
Finally, Section 6 provides our conclusions.
	
\section{Preliminaries}\label{sec:preliminaries}
This section summarizes the fundamental definitions, notations, and preliminary results relevant to the subsequent analysis. For further details on the theoretical tools of vector optimization, the reader is referred to \cite{drummond2005steepest,lucambio2018nonlinear}. The positive polar cone of $O \subseteq \mathbb{R}^m$ is the set 
\begin{align*}
	O^* = \{ p \in \mathbb{R}^m \mid \langle y, p \rangle \geq 0,  \forall y \in O \}.
\end{align*}
Since $O$ is a closed and convex cone, we invoke the property $O = O^{**}$, which implies:
\begin{align*}
	- O = \{ y \in \mathbb{R}^m \mid \langle y, p \rangle \leq 0, \forall p \in O^* \}
\end{align*}
as well as
\begin{align*}
	- \text{int}(O) = \{ y \in \mathbb{R}^m \mid \langle y, p \rangle < 0, \forall p \in O^* \setminus \{0\} \}.
\end{align*}

\label{chg:m2}Consider a compact generating set
$Y\subseteq O^*\cap\{p\in\mathbb R^m:\|p\|=1\}$.
We normalize each nonzero generator before forming $Y$. This normalization does not change its conic hull. This set satisfies the relation

\begin{align*}
	O^* = \text{cone}(\text{conv}(Y)),
\end{align*}
which indicates that $O^*$ is the conic hull of the convex hull of $Y$. To illustrate, in classical optimization, if $O = \mathbb{R}_+$, then $O^* = \mathbb{R}_+$ and we may select $Y = \{1\}$. For multiobjective optimization, if $O = \mathbb{R}_+^m$, then $O^* = O$, and $Y$ can be taken as the canonical basis of $\mathbb{R}^m$. If $O$ is a polyhedral cone, $O^*$ is also polyhedral, and $Y$ can be chosen as 
a finite set of unit representatives of the extreme rays of $O^*$.
For a general closed convex pointed cone $O$, the set
\begin{align*}
	Y = \{ p \in O^* \mid \| p \| = 1 \}
\end{align*}
satisfies the required properties. \\
	
\textbf{Definition 2.1} \cite{luc1989} For $x^*$ to be an $O$-Pareto-optimal point of $F$, a necessary condition holds as follows:
\begin{align*}
	-\text{int}(O) \cap \text{Image}(J F(x^*)) =  \varnothing,
\end{align*}
where $J F(x^*)$ denotes the Jacobian of $F$ at $x^*$, and $\text{Image}(J F(x^*))$ represents the image of the linear operator $J F(x^*)$ in $\mathbb{R}^m$. \\

\textbf{Definition \textcolor{blue}{2.2}} \cite{drummond2005steepest} Define the function $\theta : \mathbb{R}^m \to \mathbb{R}$ by
\begin{align*}
	\theta(y) = \sup \{ \langle y, p \rangle \mid p \in Y \}.
\end{align*}
The function $\theta$ provides scalar characterizations of $-O$ and $-\text{int}(O)$:
\begin{align*}
	- O = \{ y \in \mathbb{R}^m \mid \theta(y) \leq 0 \} \quad \text{and} \quad - \text{int}(O) = \{ y \in \mathbb{R}^m \mid \theta(y) < 0 \}.
\end{align*}
The following lemma states several key properties of $\theta$.\\
	
\textbf{Lemma 2.1} \cite[Lemma 3.1]{drummond2005steepest} Let $y, y' \in \mathbb{R}^m$. Then the following hold
\begin{enumerate}
	\item[(a)] If $y \preceq_{{O}} y'$, then $\theta(y) \leq \theta(y')$; if $y \prec_{{O}} y'$, then $\theta(y) < \theta(y')$.
	\item[(b)] $\theta(y + y') \leq \theta(y) + \theta(y')$ and $\theta(y) - \theta(y') \leq \theta(y - y')$.
	\item[(c)] 
$\theta$ is Lipschitz continuous with constant $1$. Indeed,
$\theta(y)-\theta(y')\leq\sup_{p\in Y}\langle y-y',p\rangle
\leq\|y-y'\|$, and interchanging $y$ and $y'$ gives the absolute-value
bound. Without normalization the constant would be
$\max_{p\in Y}\|p\|$.

\end{enumerate}

Now, define the mapping $h : \mathbb{R}^n \times \mathbb{R}^n \to \mathbb{R}$ by
\begin{align}\label{999}
	h(x^k,d^k) = \theta(J F(x^k)d^k) = \sup \{ \langle J F(x^k)d^k, p \rangle \mid p \in Y \}.
\end{align}

\textbf{Definition 2.3} \cite{drummond2005steepest}\label{chg:m1}
A vector \(d^k\) is a strict first-order \(O\)-descent direction at \(x^k\) if \(JF(x^k)d^k\in-\operatorname{int}O\). This condition is equivalent to

\begin{align} \label{4}
	h(x^k,d^k) < 0. 
\end{align}

If \(h(x,d)<0\), the Taylor expansion gives \(F(x+td)-F(x)=tJF(x)d+o(t)\). Lemma 2.1(c) yields \(\theta(F(x+td)-F(x))\leq t h(x,d)+o(t)\). Since \(h(x,d)<0\), this value is negative for all sufficiently small \(t>0\). Hence, \(F(x+td)\prec_O F(x)\). 
The converse is not true. Let \(f(t)=-t^3\) at \(x=0\) with \(d=1\). We have \(f(td)<f(0)\) for every \(t>0\), but \(f'(0)d=0\).\label{chg:m1-end}
In this paper, a descent direction refers to a strict first-order descent direction. A point \(x^k\) is called an \(O\)-critical point for \(F\) if and only if

\begin{align} \label{5}
	h(x^k,d^k) \geq 0, \quad \forall \, d^k \in \mathbb{R}^n. 
\end{align}

It is well known that in unconstrained scalar optimization, the negative gradient provides the steepest descent direction. A natural generalization of this concept to vector optimization can be obtained by solving the following optimization problem.\\
	
\textbf{Definition 2.4} \cite{drummond2005steepest} Let $v : \mathbb{R}^n \to \mathbb{R}^n$ be the mapping given by
\begin{align} \label{6}
	v(x^k) = \text{argmin} \left\{ h(x^k,d^k) + \frac{\|d^k\|^2}{2} \;\middle|\; d^k \in \mathbb{R}^n \right\}, 
\end{align}
with the optimal value 
\begin{align} \label{7}
	D(x^k) = h(x^k,v(x^k)) + \frac{\|v(x^k)\|^2}{2}. 
\end{align}
The strong convexity of the objective mapping $d^k \mapsto h(x^k, d^k) + \frac{\|d^k\|^2}{2}$ ensures that the minimizer $v(x^k)$ exists and is uniquely determined. 
   
\hspace{2em}The general nonlinear CG method for the vector optimization problem \eqref{1} is outlined as follows. Given an initial guess $x^0 \in \mathbb{R}^n$, the CG method recursively generates an iterative sequence $\{ x^k \}$ via
\begin{align} \label{2}
	x^{k + 1} = x^{k} + \alpha_{k}d^{k}, \quad k \geq 0, 
\end{align}
where the step size $\alpha_{k} > 0$ is obtained by some line search technique, and $d^{k}$ is the search direction defined by 
\begin{align} \label{3}
	d^{k} =
	\begin{cases}
		v(x^k), & \text{if } k = 0,\\
		v(x^k) + \beta_{k}d^{k - 1}, & \text{if } k \geq 1. 
	\end{cases}
\end{align}
Here, $\beta_k$ is the conjugate parameter, and $v(x^k)$ is defined by \eqref{6}. Different choices of the CG parameter lead to different CG methods. Some well-known CG methods include the Fletcher-Reeves (FR) method \cite{lucambio2018nonlinear}, Conjugate Descent (CD) method \cite{lucambio2018nonlinear}, Dai-Yuan (DY) method \cite{lucambio2018nonlinear}, Polak-Ribière-Polyak (PRP) method \cite{lucambio2018nonlinear}, Hestenes-Stiefel (HS) method \cite{lucambio2018nonlinear}, Liu-Storey (LS) method \cite{goncalves2022liu}, and Hager-Zhang (HZ) method \cite{goncalves2020hager}. The CG parameters are respectively given by
\begin{align*}
	\beta_k^{FR} &= \frac{h(x^k, v(x^k))}{h(x^{k-1}, v(x^{k-1}))}, \\
	\beta_k^{CD} &= \frac{h(x^k, v(x^k))}{h(x^{k-1}, d^{k-1})}, \\
	\beta_k^{DY} &= \frac{-h(x^k, v(x^k))}{h(x^k, d^{k-1}) - h(x^{k-1}, d^{k-1})}, \\
	\beta_k^{PRP} &= \frac{-h(x^k, v(x^k)) + h(x^{k-1}, v(x^k))}{-h(x^{k-1}, v(x^{k-1}))}, \\
	\beta_k^{HS} &= \frac{-h(x^k, v(x^k)) + h(x^{k-1}, v(x^k))}{h(x^k, d^{k-1}) - h(x^{k-1}, d^{k-1})},\\
	\beta_k^{LS} &= \frac{-h(x^k, v(x^k)) + h(x^{k-1}, v(x^k))}{ - h(x^{k-1}, d^{k-1})},\\
	\beta_k^{HZ} &= \frac{-h(x^k, v(x^k)) + h(x^{k-1}, v(x^k))}{ h(x^k, d^{k-1})- h(x^{k-1}, d^{k-1})} \\
	&\quad - \mu h(x^k, d^{k-1}) \frac{-h(x^k, v(x^k)) + h(x^{k-1}, v(x^k)) + h(x^k, v(x^{k-1})) - h(x^{k-1}, v(x^{k-1}))}{( h(x^k, d^{k-1}) - h(x^{k-1}, d^{k-1}) )^2}.
\end{align*}

\textbf{Lemma 2.2} Suppose $F: \mathbb{R}^n \to \mathbb{R}^m$ is smooth. Then the statements below hold
\begin{enumerate}
	\item[(a)] $h(x^k, ad^k) = a h(x^k, d^k)$ for all $x^k, d^k \in \mathbb{R}^n$ and $a \geq 0$;
	\item[(b)] $|h(x^{k-1}, v(x^k)) - h(x^k, v(x^k))| \leq \|JF(x^k) - JF(x^{k-1})\|\|v(x^k)\|$ for all $x^k, x^{k-1}, v(x^k) \in \mathbb{R}^n$;
	\item[(c)] $h(x^k, a v(x^k) + b s^{k-1}) \leq a h(x^k, v(x^k)) + b h(x^k, s^{k-1})$ for all $x^k, v(x^k), s^{k-1} \in \mathbb{R}^n$ and $a, b \geq 0$.
\end{enumerate}
   
The proof of Lemma 2.2 is standard (see, e.g., \cite{drummond2005steepest}) and is thus omitted here. \\
	
The following lemma outlines the key properties of the mappings defined in \eqref{6} and \eqref{7}.\\
	
\textbf{Lemma 2.3} \cite[Lemma 3.3]{drummond2005steepest} The following assertions hold:
\begin{enumerate}
	\item[(a)] If $x^k$ is $O$-critical, then $v(x^k) = 0$ and $D(x^k) = 0$.
	\item[(b)] If $x^k$ is not $O$-critical, then $v(x^k) \neq 0$, $D(x^k) < 0$, $h(x^k,v(x^k)) < - \frac{\|v(x^k)\|^2}{2} < 0$, and $v(x^k)$ is an $O$-descent direction for $F$ at $x^k$.
	\item[(c)] The mappings $v$ and $D$ are continuous.
\item[(d)] 
The exact identities
\begin{align}\label{eq:exact-steepest}
 h(x,v(x))=-\|v(x)\|^2,\qquad D(x)=-\tfrac12\|v(x)\|^2
\end{align}
hold. For $v(x)\ne0$, restrict the minimization in \eqref{6} to
$t v(x)$ with $t\geq0$. Positive homogeneity gives the function
$t h(x,v(x))+\tfrac12t^2\|v(x)\|^2$, whose minimum is attained at
the interior point $t=1$. Differentiating at $1$ proves the first
identity, and \eqref{7} proves the second. Both are immediate if
$v(x)=0$.

\end{enumerate}
	
\textbf{Definition 2.5} \cite{lucambio2018nonlinear} Let $d^k$ be an $O$-descent direction, $0 < \rho < \sigma < 1$, and $e \in \text{int}(O)$ be such that $0 < \langle p, e \rangle \leq 1$ for any $p \in Y$. 
\begin{enumerate}
	\item[(a)] A stepsize $\alpha_k > 0$ satisfies the standard Wolfe conditions if it holds that 
\begin{align} \label{8} 
	&F(x^k + \alpha_k d^k) \preceq_{{O}} F(x^k) + \rho \alpha_k h(x^k,d^k) e, \\
\label{9} 
	&h(x^k + \alpha_k d^k,d^k) \geq \sigma h(x^k,d^k). 
\end{align}
	\item[(b)] A stepsize $\alpha_k > 0$ satisfies the strong Wolfe conditions if it holds that 
\begin{align} \label{10} 
	&F(x^k + \alpha_k d^k) \preceq_{{O}} F(x^k) + \rho \alpha_k h(x^k,d^k) e, \\
 \label{11}
	&|h(x^k + \alpha_k d^k,d^k)| \leq \sigma |h(x^k,d^k)|. 
\end{align}
\end{enumerate}

\section{A new subspace minimization conjugate gradient method for vector optimization}

This section develops a novel search direction,  exploits a new initial stepsize strategy, and presents an efficient SMCG method for solving vector optimization problems \eqref{1}. We also prove that the search directions of the proposed method satisfy the sufficient descent property. 

\subsection{The proposed search directions}
\label{sec:direction}\label{chg:direction-start}
\hspace{2em}The scalar SMCG method \cite{liu2024subspace} does not require estimating any parameters and exhibits the finite termination property when minimizing two-dimensional strictly convex quadratic functions without a line search. Motivated by its strong empirical performance, we extend the SMCG method \cite{liu2024subspace} from general unconstrained scalar optimization to the vector optimization framework.
	
\hspace{2em}The scalar parameters $\widetilde{\zeta}_k$ and $\widetilde{\beta}_k$ of the search direction $d_k$ in \eqref{15} are extended to their vector-valued counterparts. We first consider the parameters $\widetilde{\zeta}_k$ and $\widetilde{\omega}_k$ from \eqref{1a}, whose vector-valued counterparts are defined as follows
\begin{align}
\zeta_k&=\frac{1-A_k}{1-\omega_k},\label{16}
\end{align}
where
\begin{align}
 \omega_k&=\frac{h^2(x^k,s^{k-1})}
 {-h(x^k,v(x^k))\|s^{k-1}\|^2},\label{17}\\
 A_k&=\frac{[-v(x^k)^Ty_{k-1}]h(x^k,s^{k-1})}
 {-h(x^k,v(x^k))(s^{k-1})^Ty_{k-1}}.\label{18}
\end{align}
For the scalar quantities $\widetilde{\beta}_k$ and $\widetilde{a}_k$ in \eqref{1b}, their vector extensions are
    
\begin{align}
 \beta_k&=\frac{(1-2\omega_k)[-v(x^k)^Ty_{k-1}]}
 {(1-\omega_k)(s^{k-1})^Ty_{k-1}}-\mu\frac{\|y_{k-1}\|^2h(x^k,s^{k-1})}
 {[(s^{k-1})^Ty_{k-1}]^2}+\frac{h(x^k,s^{k-1})}
 {(1-\omega_k)\|s^{k-1}\|^2}\notag\\
 &=\frac{1-2\omega_k}{1-\omega_k}
          \frac{-v(x^k)^Ty_{k-1}}{(s^{k-1})^Ty_{k-1}}
          -a_k\frac{h(x^k,s^{k-1})}{(s^{k-1})^Ty_{k-1}}, \label{19}
\end{align}
where
\begin{align}
 a_k&=\mu\frac{\|y_{k-1}\|^2}{(s^{k-1})^Ty_{k-1}}
       -\frac{(s^{k-1})^Ty_{k-1}}
       {(1-\omega_k)\|s^{k-1}\|^2},\qquad\mu>1.\label{eq:a}
\end{align}

\textbf{Remark 3.1} The term \(\left(s^{k-1}\right)^{T} y_{k-1}\) in the denominator of the above formula is strictly positive. In fact, for $k\geq1$, let $s^{k-1}=x^k-x^{k-1}$ and choose
\begin{align}\label{eq:active}
 i_k&\in\mathop{\rm argmax}_{1\leq i\leq m}
                \nabla F_i(x^k)^Ts^{k-1},&
 y_{k-1}&=\nabla F_{i_k}(x^k)-\nabla F_{i_k}(x^{k-1}).
\end{align}
In case of a tie, we select the smallest index. By the choice of $i_k$ and the strong Wolfe conditions, we obtain
\begin{align}\label{eq:secant-positive}
 (s^{k-1})^Ty_{k-1}
 &=h(x^k,s^{k-1})-\nabla F_{i_k}(x^{k-1})^Ts^{k-1}\notag\\
 &\geq h(x^k,s^{k-1})-h(x^{k-1},s^{k-1})\notag\\
 &=\alpha_{k-1}
       [h(x^k,d^{k-1})-h(x^{k-1},d^{k-1})]\notag\\
 &\geq\alpha_{k-1}(1-\sigma)[-h(x^{k-1},d^{k-1})]>0.
\end{align}

\textbf{Remark 3.2.} Table \ref{tab:scalar-vector} shows how each expression in the scalar
case is extended to the vector case.\par

\begin{table}[htbp]
\centering

\captionsetup{}
\arrayrulecolor{black}
\caption{Correspondence between scalar quantity and vector counterpart.}
\label{tab:scalar-vector}
\renewcommand{\arraystretch}{1.35}
\begin{tabular}{@{\hspace{1em}}c@{\hspace{4em}}c@{\hspace{1em}}}
\toprule
scalar quantity & vector counterpart \\
\midrule
$\|g_k\|^2$        & $-h(x^k,v(x^k))=\|v(x^k)\|^2$ \\
$g_k^Ts_{k-1}$     & $h(x^k,s^{k-1})$ \\
$\|s_{k-1}\|^2$    & $\|s^{k-1}\|^2$ \\
$g_k^Ty_{k-1}$     & $-v(x^k)^Ty_{k-1}$ \\
$s_{k-1}^Ty_{k-1}$ & $(s^{k-1})^Ty_{k-1}$ \\
$\|y_{k-1}\|^2$    & $\|y_{k-1}\|^2$ \\
\bottomrule
\end{tabular}
\arrayrulecolor{black} 
\end{table}

When $m=1$, $v(x^k)=-g_k$ and $\zeta_k = -\widetilde{\zeta}_k, \zeta_k v(x^k) = \widetilde{\zeta}_k g_k$, $\beta_k = \widetilde{\beta}_k$ with $\gamma_k=(\mu-1)\|y_{k-1}\|^2/(s_{k-1}^Ty_{k-1})$ in the scalar formula for $\widetilde a_k$.\\
Let $0<\kappa<1/2$ and $0<\lambda\leq1$. When $\beta_k<0$ in \eqref{19}, we set
\begin{align}\label{eq:bmax}
 b_k^{\max}=\min\left\{
 \frac{\kappa\zeta_k\|v(x^k)\|}{\|s^{k-1}\|},\
 \min_{\substack{1\leq i\leq m\\
          \nabla F_i(x^k)^Ts^{k-1}<0}}
 \frac{\zeta_k[-\nabla F_i(x^k)^Tv(x^k)
                 -(1-\kappa)\|v(x^k)\|^2]}
      {-\nabla F_i(x^k)^Ts^{k-1}}
 \right\},
\end{align}
where the inner minimum is $+\infty$ if its index set is empty. Define
\begin{align}\label{eq:beta-damping}
 \bar\beta_k=
 \begin{cases}
 \beta_k,&\beta_k\geq0,\\[3pt]
 \displaystyle\frac{\lambda\beta_k}{1-\beta_k/b_k^{\max}},
       &\beta_k<0.
 \end{cases}
\end{align}
where $\beta_k$ is  provided in \eqref{19}.
Below is the specific definition of the proposed search direction
\begin{align}\label{22}
 d^k=
 \begin{cases}
 v(x^k),&k=0,\\[3pt]
 v(x^k)+\beta_k^{\rm MLS}d^{k-1},
  &k\geq1,\ \omega_k>\xi_1\ \text{or}\ \zeta_k\leq c_1,\\[3pt]
 \zeta_kv(x^k)+\bar\beta_ks^{k-1},&\text{otherwise},
 \end{cases}
\end{align}
where $\zeta_k$ and the truncated parameter $\bar{\beta}_{k}$ are respectively given by \eqref{16} and \eqref{eq:beta-damping}, and $\beta^{MLS}_{k}$ is 
\begin{align}\label{eq:MLS}
 \beta_k^{\rm MLS}=
 \max\left\{\frac{-h(x^k,v(x^k))-|h(x^{k-1},v(x^k))|}
 {-h(x^{k-1},d^{k-1})},0\right\}.
\end{align}

Here, $\xi_1 \in (0, 1)$, $c_1 \in (0, 1)$.\\

\textbf{Remark 3.3} If the search direction is generated by the third branch of \eqref{22}, the condition $\omega_k \le \xi_1 < 1$ holds, yielding
	\begin{align} \label{26}
		1-\omega_k> 0.
	\end{align}
This  ensures the strict positivity of the denominators in the subsequent parameter updates. In addition, by choosing $c_1$ sufficiently small, we ensure that $\zeta_k$ is bounded away from zero when $d^{k}=\zeta_k v(x^k) + \bar{\beta}_{k} s^{k-1}$. This lower bound is required to establish the sufficient descent condition.\\

\textbf{Remark 3.4}
When $d^k=\zeta_kv(x^k)+\bar\beta_ks^{k-1}$ and $\beta_k<0$, write $b=|\bar\beta_k|$, so that $d^k=\zeta_kv(x^k)-bs^{k-1}$. To ensure sufficient descent, we choose $b$ so that
\[
\nabla F_i(x^k)^Td^k
\leq -(1-\kappa)\zeta_k\|v(x^k)\|^2
\qquad \text{for every } i.
\]
Taking the maximum over $i$ and using $\zeta_k>c_1$ give
\[
h(x^k,d^k)\leq -(1-\kappa)c_1\|v(x^k)\|^2.
\]

By \eqref{eq:exact-steepest},
$\zeta_k\nabla F_i(x^k)^Tv(x^k)\leq-\zeta_k\|v(x^k)\|^2$
for every $i$. The term $-bs^{k-1}$ contributes
$-b\nabla F_i(x^k)^Ts^{k-1}$ to $\nabla F_i(x^k)^Td^k$. If $\nabla F_i(x^k)^Ts^{k-1}\geq0$, this contribution is nonpositive, so the required bound holds. If $\nabla F_i(x^k)^Ts^{k-1}<0$, substituting the expression for $d^k$ and solving the inequality for $b$ gives
\[
b\leq
\frac{\zeta_k\bigl[-\nabla F_i(x^k)^Tv(x^k)
                  -(1-\kappa)\|v(x^k)\|^2\bigr]}
     {-\nabla F_i(x^k)^Ts^{k-1}}.
\]
Taking the minimum of these bounds gives the inner minimum in \eqref{eq:bmax}. Each numerator is at least $\kappa\zeta_k\|v(x^k)\|^2>0$. The first term in \eqref{eq:bmax} is also positive, so $b_k^{\max}>0$. The formula for $\bar\beta_k$ gives
\[
0<b=\lambda\frac{(-\beta_k)b_k^{\max}}{-\beta_k+b_k^{\max}}
<\lambda b_k^{\max}\leq b_k^{\max}.
\]

The first term in \eqref{eq:bmax} ensures that
$\|bs^{k-1}\|\leq\kappa\zeta_k\|v(x^k)\|$. By the triangle and reverse triangle inequalities, we have
\[
(1-\kappa)\zeta_k\|v(x^k)\|
\leq\|d^k\|
\leq(1+\kappa)\zeta_k\|v(x^k)\|.
\]

\subsection{The initial stepsize strategy }
\label{sec:initializer}
\hspace{2em}Beyond the search direction, the choice of the initial stepsize is also crucial for the numerical performance of CG methods in vector optimization. To  accelerate convergence and improve the purity of the obtained Pareto fronts, motivated by the approximately optimal stepsize in \cite{LiuAOS}, we introduce an initial stepsize strategy combining a memoryless BFGS approximation with a history-based scaling rule.
	
\hspace{2em}Inspired by the Barzilai-Borwein (BB) method \cite{bb1988}, we take the reciprocal of the BB2 stepsize as a scaling factor. To ensure a conservative  approximation across all objective functions, we use the smallest admissible scaling among all objective components
\begin{align} \label{eq:sigma_bb}
\sigma_k = \min_{i \in \langle m \rangle} \left\{ \frac{\|y_{i}^{k-1}\|^2}{(s^{k-1})^T y_{i}^{k-1}} \;\middle|\; (s^{k-1})^T y_{i}^{k-1} > 0 \right\}.
\end{align}
If $(s^{k-1})^T y_{i}^{k-1} \leq 0$ for all $i \in \langle m \rangle$, we  set $\sigma_k = 10^{-6}$ to prevent singularity. 
	
\hspace{2em}Next, we approximate the Hessian for each objective using the memoryless BFGS update initialized with $B_0 = \sigma_k I$. To maintain strict positive definiteness and numerical stability, this update is applied only if the secant condition $(s^{k-1})^T y_j^{k-1} > 0$ holds for all objectives $j \in \langle m \rangle$. Otherwise, we fall back to the scaled identity. Thus, the approximated curvature along the search direction $d^k$ for the $i$-th objective is 
\begin{align}\label{eq:BFGS_curv}
q_i^k = 
\begin{cases} 
\sigma_k \|d^k\|^2 - \sigma_k \frac{((s^{k-1})^T d^k)^2}{\|s^{k-1}\|^2} + \frac{((y_i^{k-1})^T d^k)^2}{(s^{k-1})^T y_i^{k-1}}, & \text{if } (s^{k-1})^T y_j^{k-1} > 0 \text{ for all } j \in \langle m \rangle, \\[8pt]
\sigma_k \|d^k\|^2, & \text{otherwise},
\end{cases}
\end{align}
where the first term  arises from $\|{d^k}\|_{B_i^k}^2 = {d^k}^TB_i^kd^k.$ 

To avoid numerical singularity, we bound the curvature from below by setting $\bar q_i^k= \max\left( q_i^k, 10^{-6} \right)$, For each objective $i\in\langle m\rangle$, we obtain the candidate $\alpha_{k,i}=-h(x^k,d^k)/\bar q_i^k$ by minimizing the common-slope surrogate \eqref{eq:common-model}. We take the minimum of these
candidates and clip it to $[\alpha_{\min},\alpha_{\max}]$ to obtain the raw BFGS stepsize
\begin{align} \label{381}
\alpha_k^{\text{BFGS}} = \max \left( \alpha_{\min}, \min \left( \alpha_{\max}, \min_{i \in \langle m \rangle} \left\{ \frac{-h(x^{k},d^{k})}{\bar q_i^k} \right\} \right) \right),
\end{align}
where  $0< \alpha_{\min}<\alpha_{\max}$.

\hspace{2em}Because highly nonlinear vector objectives can cause the quadratic model to misestimate the ideal stepsize, we introduce a history-based scaling mechanism to accelerate the line search. Let $N\geq1$ be the history-window length. When $k\geq N$, let
$\bar\alpha_k$ be the ordinary median of the $N$ most recent
accepted steps, $\alpha_{k-N},\ldots,\alpha_{k-1}$. Having computed the current \(\alpha_k^{\rm BFGS}\), we update \(\tau_{k+1}\) as follows:
\begin{align}\label{eq:tau_update}
\tau_{k}=
\begin{cases}
\tau_0,&0\leq k<N,\\[2pt]
\displaystyle\max\left\{\tau_{\min},
\min\left\{\tau_{\max},(1-\eta)\tau_{k-1}
               +\eta\frac{\bar\alpha_k}{\alpha_k^{\rm BFGS}}\right\}\right\},
& k\geq N,
\end{cases}
\end{align}
where $0<\eta<1$ and
$0<\tau_{\min}\leq\tau_0\leq\tau_{\max}$. The trial is
\begin{align}\label{eq:alpha_init}
 \alpha_k^{(0)}=\tau_k\alpha_k^{\rm BFGS}.
\end{align}
With $N=3$, $\tau_1=\tau_2=\tau_0$. The zeroth raw and trial steps are
\begin{align}\label{eq:first-trial}
\alpha_0^{\rm BFGS}
 &=\max\left\{\alpha_{\min},\min\left\{\alpha_{\max},
 \frac{\|v(x^0)\|^2}{\max\{\sigma_0\|v(x^0)\|^2,10^{-6}\}}
 \right\}\right\},\notag\\
\alpha_0^{(0)}&=\tau_0\alpha_0^{\rm BFGS},\qquad \sigma_0=1.
\end{align}
The line search starts from $\alpha_k^{(0)}$ and determines
$\alpha_k$ using \eqref{10}--\eqref{11}.
\label{chg:initializer-end}

\textbf{Remark 3.5}
The exact minimizer of the individual directional quadratic
\[
F_i(x^k)+\alpha\nabla F_i(x^k)^Td^k+\tfrac12\alpha^2q_i^k
\]
is $-\nabla F_i(x^k)^Td^k/q_i^k$. Since
$\nabla F_i(x^k)^Td^k\leq h(x^k,d^k)<0$ for each $i$, we use
the common slope $h(x^k,d^k)$ in the surrogate
\begin{align}\label{eq:common-model}
F_i(x^k)+\alpha h(x^k,d^k)
                 +\tfrac12\alpha^2\bar q_i^k.
\end{align}
Its minimizer is $\frac{-h(x^{k},d^{k})}{\bar q_i^k}$.
For
$0<\alpha\leq\min_{i \in \langle m \rangle} \left\{ \frac{-h(x^{k},d^{k})}{\bar q_i^k} \right\}$,
\begin{align}\label{eq:model-decrease}
&\left[F_i(x^k)+\alpha\nabla F_i(x^k)^Td^k
+\tfrac12\alpha^2\bar q_i^k\right]-F_i(x^k)\notag\\
&=\alpha\nabla F_i(x^k)^Td^k+
          \tfrac12\alpha^2\bar q_i^k\notag\\
&\leq
\alpha h(x^k,d^k)+\tfrac12\alpha^2\bar q_i^k
\leq\tfrac12\alpha h(x^k,d^k)<0.
\end{align}
Therefore, taking the minimum of these candidates yields a step that simultaneously decreases every safeguarded directional quadratic. Since this step is no larger than any individual candidate minimizer, it serves as a conservative choice. Note that this decrease estimate holds before clipping and history scaling.

\subsection{The proposed method}
\label{sec:algorithm}\label{chg:algorithm}
\hspace{2em}By combining the adaptive search direction \eqref{22} with the memoryless BFGS history-based stepsize strategy, we obtain the full SMCG‑W algorithm summarized below.

\begin{algorithm}[htbp]
\caption{A subspace minimization conjugate gradient method for vector optimization (SMCG-W)}
\label{alg3}
\begin{algorithmic}[0]
\State \textbf{Step 1 (initialization):} Given an initial point \(x^0 \in \mathbb{R}^n\) and line search parameters \(0 < \rho < \sigma < 1\). Set the parameters \(\mu>1\), \(0<\xi_1<1\), \(0<c_1<1\),
\(0<\kappa<1/2\), and \(0<\lambda\leq1\).
Set \(O=\mathbb R_+^m\), \(Y=\{e_1,\ldots,e_m\}\) and
\(e=(1,\ldots,1)^T\). Initialize
\(\sigma_0=\sigma_1=1\), \(N=3\), \(\eta=0.3\),
\(\alpha_{\min}=10^{-4}\), \(\alpha_{\max}=10^{10}\),
\(\tau_0=95\), \((\tau_{\min},\tau_{\max})=(10,200)\) and an empty step size history buffer \(\mathcal H=\varnothing\). Set \(k=0\).
\State \textbf{Step 2 (Criticality Check):} Compute the steepest descent direction \(v(x^k)\) by solving \eqref{6}. If \(v(x^k)=0\), STOP.
\State \textbf{Step 3 (Search Direction):} Compute the search direction \(d^k\) according to the adaptive mechanism \eqref{22} as follows:
\begin{enumerate}
    \setlength{\itemsep}{0pt} % 保持行距紧凑
    \item If \(k = 0\), directly set \(d^0 = v(x^0)\).
    \item If \(k \ge 1\), first compute \(\omega_k\). If \(\omega_k > \xi_1\), directly select MLS.
    \item Only when \(\omega_k \le \xi_1\), compute \(\zeta_k\). If \(\zeta_k \le c_1\), select MLS.
    \item Only when \(\zeta_k > c_1\), compute the subspace coefficient \(\beta_k\). Only when this coefficient is negative, compute \(b_k^{\max}\).
\end{enumerate}
\State \textbf{Step 4 (Initial Stepsize):}\If{\(k = 0\)}
\State Set the trial initial stepsize \(\alpha_0^{(0)}=\tau_0\alpha_0^{\rm BFGS}\).
\Else
\State When \(k=1\), we choose \(\sigma_1=1\). When \(k \geq 2\), compute the uniform BB scaling factor \(\sigma_k\) via \eqref{eq:sigma_bb}.
\State Evaluate the memoryless BFGS curvature \(q_i^k\) for each objective via \eqref{eq:BFGS_curv}.
\State Compute the raw conservative stepsize \(\alpha_k^{\text{BFGS}}\) via \eqref{381}.
\State Set the trial initial stepsize \(\alpha_k^{(0)} = \tau_k \alpha_k^{\text{BFGS}}\) via \eqref{eq:alpha_init}.
\EndIf

\State \textbf{Step 5 (Line Search):} Perform the strong Wolfe line search \eqref{10}-\eqref{11} starting from the trial initial stepsize \(\alpha_k^{(0)}\) to obtain the final accepted stepsize \(\alpha_k\).
\State \textbf{Step 6 (Update):} Update the iterate \(x^{k + 1} = x^k + \alpha_k d^k\). Compute \(s^k = x^{k+1} - x^k\) and \(y_i^k = \nabla F_i(x^{k+1}) - \nabla F_i(x^k)\) for all \(i \in \langle m \rangle\). Update the stepsize history buffer \(\mathcal{H}\) with \(\alpha_k\), and adaptively update \(\tau_{k}\) via the convex combination and truncation scheme \eqref{eq:tau_update}. Set \(k = k + 1\), and go to Step 2.
\end{algorithmic}
\end{algorithm}

\subsection{The sufficient descent property}
In the following lemma, we   prove that the search direction constructed by Algorithm 1 satisfies the sufficient descent condition.\\
    
\label{sec:descent}\label{chg:descent-start}
\textbf{Lemma 3.1.}
The search direction $d^k$ defined by Algorithm 1 satisfies the sufficient descent condition
	\begin{align} \label{28}
h(x^k,d^k)\leq c\,h(x^k,v(x^k)),\qquad
\end{align}
where $c=\min\{1-\sigma,\ 1-1/\mu,\ (1-\kappa)c_1\}>0$.\\

\textbf{Proof.} We proceed by induction on $k$. For  $k=0$, $d^0 = v(x^0)$, which trivially satisfies \eqref{28} with $c=1$. Assume  that $d^{k-1}$  satisfies  \eqref{28}  . We now prove that $d^k$ also satisfies \eqref{28}.\\

Case I: Suppose $k \geq 1$ and at least one of the following conditions holds $\omega_k > \xi_1$, $c_1 \geq \zeta_k $. The search direction then is given by $d^k = v(x^k) + \beta^{MLS}_{k} d^{k-1}$.
	
(a1)If $\beta^{MLS}_{k} = 0$, then $d^k = v(x^k)$ and \eqref{28} follows immediately.
	
(a2)If $\beta^{MLS}_{k} = \frac{-h(x^k, v(x^k)) - |h(x^{k-1}, v(x^k))|}{-h(x^{k-1}, d^{k-1})} > 0$, two subcases are considered based on the sign of $h(x^k, d^{k-1})$.
	
Assume first that $h(x^k, d^{k - 1}) \leq 0$. Since $\beta^{MLS}_{k} > 0$, we have
\begin{equation*}
h(x^k, d^k) \leq h(x^k, v(x^k)) + \beta^{MLS}_{k}h(x^k, d^{k - 1}) \leq h(x^k, v(x^k)),
\end{equation*}
which gives \eqref{28} with $c=1$.
	
Conversely, suppose $h(x^k, d^{k - 1}) > 0$. By the definition of $\beta^{MLS}_{k}$ and the strong Wolfe condition $h(x^k, d^{k - 1}) \leq -\sigma h(x^{k - 1}, d^{k - 1})$, we obtain
\begin{align*}
h(x^k, d^k) &\leq h(x^k, v(x^k)) + \beta^{MLS}_{k}h(x^k, d^{k - 1}) \\
&\leq h(x^k, v(x^k)) + \frac{-h(x^k, v(x^k))}{-h(x^{k-1}, d^{k-1})} h(x^k, d^{k - 1}) \\
&\leq h(x^k, v(x^k)) + \frac{-h(x^k, v(x^k))}{-h(x^{k-1}, d^{k-1})} \bigl(-\sigma h(x^{k - 1}, d^{k - 1})\bigr) \\
&= (1-\sigma)h(x^k, v(x^k)),
\end{align*}
where $\sigma \in (0,1)$ is the line search parameter, ensuring $1-\sigma > 0$, which verifies \eqref{28}.\\
    
Case II: Suppose $d^k = \zeta_k v(x^k) + \bar{\beta}_{k} s^{k-1}$. We consider three subcases depending on $\bar{\beta}_{k}$.

(b1) If $\bar{\beta}_{k} = 0$, then $d^k = \zeta_k v(x^k)$. Because  $\zeta_k \ge c_1 > 0$ and  $h(x^k, v(x^k)) < 0$, it follows that
\begin{equation*}
h(x^k, d^k) \leq \zeta_k h(x^k, v(x^k)) \leq c_1 h(x^k, v(x^k)),
\end{equation*}
which verifies \eqref{28}.

(b2) If ${\beta}_{k} > 0$, then $d^k = \zeta_k v(x^k) + {\beta}_{k} s^{k-1}$. Substituting the definitions of \(\zeta_k\) and \(\beta_k\) into \(h(x^k,d^k)\), we obtain
\begin{align}\label{eq:positive-descent-expand}
h(x^k,d^k)
&\leq-\zeta_k\|v(x^k)\|^2+\beta_kh(x^k,s^{k-1})\notag\\
&=-\frac{\|v(x^k)\|^2}{1-\omega_k}
 +\frac{[1+(1-2\omega_k)][-v(x^k)^Ty_{k-1}]h(x^k,s^{k-1})}
       {(1-\omega_k)(s^{k-1})^Ty_{k-1}}\notag\\
&\quad-\mu\frac{\|y_{k-1}\|^2h^2(x^k,s^{k-1})}
                    {[(s^{k-1})^Ty_{k-1}]^2}
 +\frac{h^2(x^k,s^{k-1})}
              {(1-\omega_k)\|s^{k-1}\|^2}\notag\\
&=-\|v(x^k)\|^2
+2\frac{[-v(x^k)^Ty_{k-1}]h(x^k,s^{k-1})}
          {(s^{k-1})^Ty_{k-1}}
-\mu\frac{\|y_{k-1}\|^2h^2(x^k,s^{k-1})}
                    {[(s^{k-1})^Ty_{k-1}]^2}.
\end{align}
In the last equality, we used 
\(h^2(x^k,s^{k-1})/\|s^{k-1}\|^2=\omega_k\|v(x^k)\|^2\) and 
\(1+(1-2\omega_k)=2(1-\omega_k)\). 
By completing the square, the last expression becomes
\begin{align}\label{eq:positive-square}
&-\|v(x^k)\|^2+
 \frac{[v(x^k)^Ty_{k-1}]^2}{\mu\|y_{k-1}\|^2}
-\mu\left(
\frac{\|y_{k-1}\|h(x^k,s^{k-1})}{(s^{k-1})^Ty_{k-1}}
-\frac{-v(x^k)^Ty_{k-1}}{\mu\|y_{k-1}\|}
\right)^2 \notag\\
&\leq-\|v(x^k)\|^2+
 \frac{[v(x^k)^Ty_{k-1}]^2}{\mu\|y_{k-1}\|^2}
\leq-(1 - \frac{1}{\mu})\|v(x^k)\|^2= (1 - \frac{1}{\mu})h(x^k, v(x^k)),
\end{align}
which verifies \eqref{28}.\\
(b3) If $\beta_{k}<0$, then $d^k = \zeta_k v(x^k) + \frac{\lambda\beta_k}{1-\beta_k/b_k^{\max}} s^{k-1}$. Substituting the definitions of \(\zeta_k\) and \(\beta_k\) into \(h(x^k,d^k)\), if $\nabla F_i(x^k)^Ts^{k-1}\geq0$, we obtain
\[
\nabla F_i(x^k)^Td^k
=\zeta_k\nabla F_i(x^k)^Tv(x^k)
       -b\nabla F_i(x^k)^Ts^{k-1}
\leq-\zeta_k\|v(x^k)\|^2\leq-(1-\kappa)\zeta_k\|v(x^k)\|^2.
\]
If $\nabla F_i(x^k)^Ts^{k-1}<0$,
the inner bound in \eqref{eq:bmax} gives
\begin{align*}
\nabla F_i(x^k)^Td^k
&=\zeta_k\nabla F_i(x^k)^Tv(x^k)
          +b[-\nabla F_i(x^k)^Ts^{k-1}]\\
&\leq\zeta_k\nabla F_i(x^k)^Tv(x^k)
 +\zeta_k[-\nabla F_i(x^k)^Tv(x^k)
                         -(1-\kappa)\|v(x^k)\|^2]\\
&=-(1-\kappa)\zeta_k\|v(x^k)\|^2.
\end{align*}
Taking the maximum over $i$, and using $\zeta_k>c_1$, we have
\begin{align*}
h(x^k,d^k)\leq-(1-\kappa)c_1\|v(x^k)\|^2=(1-\kappa)c_1h(x^k, v(x^k)),
\end{align*}
which verifies \eqref{28}.\\
Setting $c=\min\left\{1,1-\sigma,c_1,1 - \frac{1}{\mu},(1-\kappa)c_1\right\}>0$, we conclude that \eqref{28} holds in all cases.\qed
\label{chg:descent-end}

\section{Convergence analysis}
\label{sec:convergence}
This section is devoted to establishing the global convergence of Algorithm 1 under   mild assumptions.\\

\textbf{Assumption 4.1.}
\begin{enumerate}[label=(\alph*)]
\item The ordering cone is $O=\mathbb R_+^m$ and
$Y=\{e_1,\ldots,e_m\}$. In particular, $O$ is finitely generated.
\item The level set $\mathcal{L} = \{ x \in \mathbb{R}^n \mid F(x) \preceq_O F(x^0) \}$ is bounded, where $x^0$ denotes the initial point. Specifically, there exists a constant $B > 0$ such that $\| x \| \leq B$ for all $ x \in \mathcal{L}$. Moreover, the image set $F(\mathcal{L})$ is bounded below with respect to the cone $O$, i.e., there exists a vector $A \in \mathbb{R}^{m}$ satisfying $A \preceq_O F(x) $ for all $x \in \mathcal{L}$.
\item The objective mapping $F$ is continuously differentiable, and
its Jacobian $JF$ is Lipschitz continuous on an open set $U$
containing $\mathcal L$. Thus there exists $L>0$ such that
\begin{align}\label{30}
\|JF(x)-JF(y)\|_{2,\infty}\leq L\|x-y\|,\quad x,y\in U,
\qquad \|JF(x)\|_{2,\infty}=\max_i\|\nabla F_i(x)\|.
\end{align}
By \eqref{30} and the bound on the absolute difference of two maxima, we have
\begin{align}\label{eq:h-lipschitz}
|h(x,d)-h(y,d)| \leq\|(JF(x)-JF(y))d\|_\infty \leq\|JF(x)-JF(y)\|_{2,\infty}\|d\|\ \leq L\|x-y\|\|d\|.
\end{align}

By Lemma 3.1, each direction is an $O$-descent direction. The
Armijo condition then gives $F(x^{k+1})\preceq_OF(x^k)$, so
$x^k\in\mathcal L$ for all $k$. The level set is closed by continuity of
$F$ and bounded by Assumption 4.1(b), hence it is compact. The continuity
of $v$ and $JF$ yields constants $\bar r, \bar c>0$ such that
\begin{align}\label{31}
\|v(x^k)\|\leq\bar r,\qquad
\|JF(x^k)\|_{2,\infty}\leq\bar c,\qquad k\geq0.
\end{align}

For each $p=e_i\in Y$, the definition of $h$ and
\eqref{eq:exact-steepest} give
\begin{align}\label{32}
0 \geq h(x^k,v(x^k))
\geq\langle JF(x^k)v(x^k),p\rangle\ \geq-\|JF(x^k)\|_{2,\infty}\,\|v(x^k)\|
\geq-\bar c\bar r,
\end{align}
where $\langle JF(x^k)v(x^k),e_i\rangle\geq-\|JF(x^k)v(x^k)\|_\infty$ and the last inequality follows from \eqref{31}.
\end{enumerate}

\textbf{Lemma 4.1} \cite[Proposition 3.3]{lucambio2018nonlinear} Suppose that Assumption 4.1 holds and consider an iteration of the form \eqref{2} with $O$-descent directions $d^k$ and stepsizes $\alpha_k$ satisfying the standard Wolfe conditions \eqref{8}-\eqref{9}. Then, the Zoutendijk-type condition holds
\begin{align} \label{33}
	\sum_{k\geq 0}\frac{h^{2}(x^{k},d^{k})}{\|d^{k}\|^{2}} < \infty.
\end{align}

\textbf{Lemma 4.2.}
\label{chg:M1-lemma}
Suppose that Assumption 4.1 holds, and let $\{x^k\}$ be an infinite
sequence generated by Algorithm~\ref{alg3}. If there exists
$r>0$ such that $\|v(x^k)\|\geq r$ for all $k\geq0$, then
\begin{equation}\label{36}
\sum_{k\geq1}\|u^k-u^{k-1}\|^2<\infty,
\end{equation}
where $u^k=d^k/\|d^k\|$.\\

\textbf{Proof.}
For $k\geq1$, when $d^k=\zeta_kv(x^k)+\bar\beta_ks^{k-1}$, we obtain
\begin{align}\label{44}
0<c_1<\zeta_k\leq C_1,\qquad
C_1=\frac{1+2LB\sigma/((1-\sigma)r)}{1-\xi_1}.
\end{align}
Indeed, the conditions in \eqref{22} give $\zeta_k>c_1$ and $1-\omega_k\geq1-\xi_1>0$. By \eqref{16}, it gives
\[
\zeta_k=\frac{1-A_k}{1-\omega_k}
\leq\frac{1+|A_k|}{1-\xi_1}.
\]
Using \eqref{18}, the identity \(-h(x^k,v(x^k))=\|v(x^k)\|^2\), and the Cauchy--Schwarz inequality, we obtain
\begin{align}\label{43}
|A_k|
&=\frac{|v(x^k)^Ty_{k-1}|}{\|v(x^k)\|^2}
  \frac{|h(x^k,s^{k-1})|}{(s^{k-1})^Ty_{k-1}}\leq\frac{\|y_{k-1}\|}{\|v(x^k)\|}
  \frac{|h(x^k,s^{k-1})|}{(s^{k-1})^Ty_{k-1}}.
\end{align}
Here, $y_{k-1}^T$ is the $i_k$th row of $JF(x^k)-JF(x^{k-1})$ by \eqref{eq:active}. Since $x^k,x^{k-1}\in\mathcal L$, we have $\|s^{k-1}\|\leq\|x^k\|+\|x^{k-1}\|\leq2B$. Thus \eqref{30} gives, for every $k\geq1$,
\begin{align}\label{40}
\|y_{k-1}\|
&\leq\|JF(x^k)-JF(x^{k-1})\|_{2,\infty}
\leq L\|s^{k-1}\|\leq 2LB.
\end{align}
Furthermore, by the positive homogeneity of \(h\) and the strong Wolfe curvature condition, we have
\[
|h(x^k,s^{k-1})|=\alpha_{k-1}|h(x^k,d^{k-1})|
\leq\alpha_{k-1}\sigma[-h(x^{k-1},d^{k-1})].
\]
The denominator is bounded below by $\alpha_{k-1}(1-\sigma)[-h(x^{k-1},d^{k-1})]>0$
by \eqref{eq:secant-positive}. Therefore, for every $k\geq1$,
\begin{align}\label{eq:secant-ratio}
\frac{|h(x^k,s^{k-1})|}{(s^{k-1})^Ty_{k-1}}
&\leq
\frac{\alpha_{k-1}\sigma[-h(x^{k-1},d^{k-1})]}
     {\alpha_{k-1}(1-\sigma)[-h(x^{k-1},d^{k-1})]}
=\frac{\sigma}{1-\sigma}.
\end{align}
Substituting \eqref{40} and \eqref{eq:secant-ratio} into \eqref{43} and using $\|v(x^k)\|\geq r$, we obtain $|A_k|\leq 2LB\sigma/((1-\sigma)r)$. This gives \eqref{44}.

For each \(k\geq1\), define \(Q_k\) and \(R_k\) based on the cases in \eqref{22} by
\begin{equation}\label{37}
Q_k=
\begin{cases}
\dfrac{v(x^k)}{\|d^k\|}, & \omega_k>\xi_1\ \text{or}\ \zeta_k\leq c_1,\\[7pt]
\dfrac{\zeta_kv(x^k)}{\|d^k\|}, & \text{otherwise},
\end{cases}
\quad
R_k=
\begin{cases}
\dfrac{\beta_k^{\rm MLS}\|d^{k-1}\|}{\|d^k\|}, & \omega_k>\xi_1\ \text{or}\ \zeta_k\leq c_1,\\[7pt]
\dfrac{\bar\beta_k\|s^{k-1}\|}{\|d^k\|}, & \text{otherwise}.
\end{cases}
\end{equation}
It remains to show that \(u^k = Q_k + R_k u^{k-1}\).

If \(d^k=v(x^k)+\beta_k^{\rm MLS}d^{k-1}\), dividing by \(\|d^k\|\) directly gives
\[
\frac{d^k}{\|d^k\|}
= Q_k + R_k u^{k-1}.
\]
If \(d^k=\zeta_kv(x^k)+\bar\beta_ks^{k-1}\), then since \(s^{k-1}=\alpha_{k-1}d^{k-1}\) and \(\alpha_{k-1}>0\), it follows that \(s^{k-1}=\|s^{k-1}\|u^{k-1}\). Dividing by \(\|d^k\|\) again yields
\[
\frac{d^k}{\|d^k\|}
= Q_k + R_k u^{k-1}.
\]
Thus, the recurrence for \(u^k\) holds. From \eqref{31} and the definition of \(Q_k\), the norm is bounded by
\[
\|Q_k\|\leq
\begin{cases}
\displaystyle\frac{\bar r}{\|d^k\|},&
\omega_k>\xi_1\ \text{or}\ \zeta_k\leq c_1,\\[7pt]
\displaystyle\frac{\zeta_k\bar r}{\|d^k\|},&\text{otherwise}.
\end{cases}
\]
Since \(C_1\geq1\) and \(\zeta_k\leq C_1\) by \eqref{44}, this bound simplifies uniformly to
\begin{align}\label{38}
\|Q_k\|\leq\frac{C_1\bar r}{\|d^k\|}.
\end{align}

If $R_k\geq0$, then $\|R_ku^{k-1}\|=R_k$. The reverse triangle inequality and \eqref{38} give $|1-R_k|\leq\|u^k-R_ku^{k-1}\|=\|Q_k\|$. Therefore,
\begin{align*}
\|u^k-u^{k-1}\|
 =\|(u^k-R_ku^{k-1})+(R_k-1)u^{k-1}\| \leq\|Q_k\|+|R_k-1|\leq2\|Q_k\|.
\end{align*}

If $R_k<0$, then \eqref{22} and \eqref{37} give $d^k=\zeta_kv(x^k)+\bar\beta_ks^{k-1}$ with $\bar\beta_k<0$. In this case, \eqref{eq:beta-damping} gives $0<|\bar\beta_k|<\lambda b_k^{\max}\leq b_k^{\max}$. The first bound in \eqref{eq:bmax} then yields $|\bar\beta_k|\|s^{k-1}\|\leq\kappa\zeta_k\|v(x^k)\|$.
Using the reverse triangle inequality, we obtain
\[
\|d^k\|
\geq\zeta_k\|v(x^k)\|-|\bar\beta_k|\|s^{k-1}\|
\geq(1-\kappa)\zeta_k\|v(x^k)\|.
\]
It follows from \eqref{37} that
\[
0<-R_k
=\frac{|\bar\beta_k|\|s^{k-1}\|}{\|d^k\|}
\leq\frac{\kappa\zeta_k\|v(x^k)\|}{(1-\kappa)\zeta_k\|v(x^k)\|}
=\frac{\kappa}{1-\kappa}.
\]
Thus $1+R_k\geq(1-2\kappa)/(1-\kappa)>0$ holds. Since $u^k$ and $u^{k-1}$ are unit vectors,
\[
\|R_ku^k-u^{k-1}\|^2
=R_k^2+1-2R_k(u^k)^Tu^{k-1}
=\|u^k-R_ku^{k-1}\|^2=\|Q_k\|^2.
\]
Noting that \(u^k-R_ku^{k-1} + R_ku^k-u^{k-1} = (1+R_k)(u^k-u^{k-1})\), the triangle inequality yields
\[
(1+R_k)\|u^k-u^{k-1}\|\leq2\|Q_k\|,
\qquad
\|u^k-u^{k-1}\|\leq2\frac{1-\kappa}{1-2\kappa}\|Q_k\|.
\]
Since $(1-\kappa)/(1-2\kappa)>1$, the last inequality also holds
when $R_k\geq0$.

Since all directions satisfy \eqref{28} and the strong Wolfe conditions imply
the standard Wolfe conditions, Lemma 4.1 applies. For $k\geq0$, by \eqref{28}, we can get $-h(x^k,d^k)\geq c\|v(x^k)\|^2\geq cr^2$.
Squaring both sides and dividing by \(c^2r^4\|d^k\|^2\) yields
\begin{align}\label{eq:inverse-summable}
\sum_{k\geq0}\frac{1}{\|d^k\|^2}
\leq\frac{1}{c^2r^4}
\sum_{k\geq0}\frac{h^2(x^k,d^k)}{\|d^k\|^2}<\infty.
\end{align}
Squaring the bound on $\|u^k-u^{k-1}\|$ and substituting the
bound on $\|Q_k\|$ from \eqref{38}, we obtain
\begin{align}\label{39}
\sum_{k\geq1}\|u^k-u^{k-1}\|^2
 \leq4\left(\frac{1-\kappa}{1-2\kappa}\right)^2
\sum_{k\geq1}\|Q_k\|^2\notag 
 \leq4\left(\frac{1-\kappa}{1-2\kappa}\right)^2
C_1^2\bar r^2\sum_{k\geq1}\frac{1}{\|d^k\|^2}
<\infty.
\end{align}
This completes the proof of \eqref{36}.\qed\\

\textbf{Theorem 4.1.}\label{thm:global}\label{chg:M2-theorem}
Suppose that Assumption 4.1 holds, and let $\{x^k\}$ be an infinite
sequence generated by Algorithm \ref{alg3}.
Then
\begin{equation}\label{35}
\liminf_{k\to\infty}\|v(x^k)\|=0.
\end{equation}
Moreover, $\{x^k\}$ has a $O$-critical accumulation point.

\textbf{Proof.}
Suppose, for contradiction, that
$\liminf_{k\to\infty}\|v(x^k)\|>0$.
Then there exist an integer $K\geq1$ and a constant $r_0>0$
such that $\|v(x^k)\|\geq r_0$ for all $k\geq K$.
Since Algorithm~\ref{alg3} stops whenever $v(x^k)=0$,
every iterate in the infinite sequence satisfies $v(x^k)\neq0$.
Thus, setting
\[
r=\min\left\{r_0,\min_{0\leq j<K}\|v(x^j)\|\right\}>0
\]
gives $\|v(x^k)\|\geq r$ for all $k\geq0$, as required by Lemma~4.2.
We now consider the three cases for $d^k$.

Case I: Suppose $d^k=v(x^k)+\beta_k^{\rm MLS}d^{k-1}$. For $H\geq 0$ and $z\in\mathbb R$, we have $\max\{H-|z|,0\}\leq |H+z|$. Indeed, the left-hand side is zero when $H\leq |z|$. When $H>|z|$, the reverse triangle inequality gives $|H+z|\geq H-|z|=\max\{H-|z|,0\}$. We apply this inequality in \eqref{eq:MLS} with $H= -h(x^k,v(x^k))=\|v(x^k)\|^2$ and $z=h(x^{k-1},v(x^k))$, we have
\begin{align}\label{122}
0\leq\beta_k^{\rm MLS}
&\leq
\frac{|-h(x^k,v(x^k))+h(x^{k-1},v(x^k))|}
     {-h(x^{k-1},d^{k-1})}\leq\frac{L\|s^{k-1}\|\|v(x^k)\|}{cr^2}
\leq\frac{L\bar r}{cr^2}\|s^{k-1}\|.
\end{align}
Here, the numerator is bounded by $L\|s^{k-1}\|\|v(x^k)\|$ by \eqref{eq:h-lipschitz} with $d=v(x^k)$. The sufficient descent condition \eqref{28} gives $-h(x^{k-1},d^{k-1})\geq c\|v(x^{k-1})\|^2\geq cr^2>0$. The last inequality in \eqref{122} uses $\|v(x^k)\|\leq\bar r$ from \eqref{31}. 

The triangle inequality and $(a+b)^2\leq2a^2+2b^2$, together with
\eqref{31} and \eqref{122}, yield
\begin{align}\label{123}
\|d^k\|^2
&\leq \bigl(\|v(x^k)\|+\beta_k^{\rm MLS}\|d^{k-1}\|\bigr)^2
\notag\\
&\leq 2\|v(x^k)\|^2+2(\beta_k^{\rm MLS})^2\|d^{k-1}\|^2
\notag\\
&\leq 2\bar r^2
+2\left(\frac{L\bar r}{cr^2}\right)^2
  \|s^{k-1}\|^2\|d^{k-1}\|^2.
\end{align}

Case II: Suppose $d^k=\zeta_kv(x^k)+\beta_ks^{k-1}$, where $\beta_k\geq0$. The three summands in \eqref{19} are bounded one at a time. Since $0\leq\omega_k\leq\xi_1<1$, $|1-2\omega_k|\leq1$ and $1-\omega_k\geq1-\xi_1$. For the first term, the Cauchy--Schwarz inequality gives
\[
|v(x^k)^Ty_{k-1}|
\leq \|v(x^k)\|\,\|y_{k-1}\|
\leq \bar r L\|s^{k-1}\|,
\]
where the last inequality follows from \eqref{31} and \eqref{40}.
For the denominator, the lower bound in \eqref{eq:secant-positive}
and the sufficient descent condition \eqref{28} yield
\[
(s^{k-1})^Ty_{k-1}
\geq \alpha_{k-1}(1-\sigma)[-h(x^{k-1},d^{k-1})]
\geq \alpha_{k-1}(1-\sigma)cr^2.
\]
Combining these bounds, we obtain
\begin{align}\label{eq:beta-bound-1}
&\frac{|1-2\omega_k|\,|v(x^k)^Ty_{k-1}|}
          {(1-\omega_k)(s^{k-1})^Ty_{k-1}}\leq
\frac{\bar r L\|s^{k-1}\|}
 {(1-\xi_1)\alpha_{k-1}(1-\sigma)c r^2}
=\frac{L\bar r}{(1-\xi_1)(1-\sigma)c r^2}\|d^{k-1}\|.
\end{align}
For the second term, applying \eqref{eq:secant-ratio}, \eqref{40}, and the lower bound on $(s^{k-1})^Ty_{k-1}$ yields
\begin{align}\label{eq:beta-bound-2}
&\mu\frac{\|y_{k-1}\|^2|h(x^k,s^{k-1})|}
                        {[(s^{k-1})^Ty_{k-1}]^2}\notag\\
&\quad\leq
\frac{\mu\sigma}{1-\sigma}
\frac{L^2\|s^{k-1}\|^2}{(s^{k-1})^Ty_{k-1}}\notag\\
&\quad\leq
\frac{\mu\sigma L^2\|s^{k-1}\|^2}
     {\alpha_{k-1}(1-\sigma)^2c r^2}
=\frac{\mu\sigma L^2\|s^{k-1}\|\|d^{k-1}\|}
     {(1-\sigma)^2c r^2}\notag\\
&\quad\leq\frac{2\mu\sigma L^2B}
                      {(1-\sigma)^2c r^2}\|d^{k-1}\|.
\end{align}
For the third term, the definition of \(h\) and \eqref{31} yield
\begin{align*}
|h(x^k,s^{k-1})|
&\leq \|JF(x^k)s^{k-1}\|_\infty
\leq \|JF(x^k)\|_{2,\infty}\|s^{k-1}\|
\leq \bar c\|s^{k-1}\|.
\end{align*}
It remains to bound the reciprocal of \(\|s^{k-1}\|\). Combining the lower bound on \((s^{k-1})^Ty_{k-1}\) from the first term with the Cauchy--Schwarz inequality and \eqref{40}, we obtain
\begin{align*}
\alpha_{k-1}(1-\sigma)cr^2
&\leq (s^{k-1})^Ty_{k-1}
\leq \|s^{k-1}\|\|y_{k-1}\|\leq L\|s^{k-1}\|^2
= L\alpha_{k-1}\|s^{k-1}\|\|d^{k-1}\|.
\end{align*}
Cancelling the positive factor \(\alpha_{k-1}\) and rearranging yields
\begin{equation}\label{47}
\frac{1}{\|s^{k-1}\|}
\leq \frac{L\|d^{k-1}\|}{(1-\sigma)cr^2}.
\end{equation}
Since \(1-\omega_k\geq1-\xi_1\), the third term is bounded by
\begin{align}\label{eq:beta-bound-3}
\frac{|h(x^k,s^{k-1})|}{(1-\omega_k)\|s^{k-1}\|^2}
&\leq \frac{\bar c}{(1-\xi_1)\|s^{k-1}\|}
\leq \frac{L\bar c}{(1-\xi_1)(1-\sigma)cr^2}\|d^{k-1}\|,
\end{align}
where the last inequality follows from \eqref{47}.

Applying the triangle inequality to the three termwise bounds for \eqref{19}, we obtain
\begin{equation}\label{49}
|\beta_k|\leq C_3\|d^{k-1}\|,
\end{equation}
where
\begin{equation}\label{eq:C3}
C_3=\max\left\{\frac{L\bar r}{cr^2},\
\frac{L(\bar r+\bar c)}{(1-\xi_1)(1-\sigma)cr^2}
+\frac{2\mu\sigma L^2B}{(1-\sigma)^2cr^2}\right\}.
\end{equation}

In this case $\bar\beta_k=\beta_k$, so by \eqref{22} and the triangle inequality,
\[
\|d^k\|\leq\zeta_k\|v(x^k)\|+|\beta_k|\|s^{k-1}\|
\leq C_1\bar r+C_3\|s^{k-1}\|\|d^{k-1}\|.
\]
Squaring and using $(a+b)^2\leq2a^2+2b^2$ gives
\begin{align}\label{eq:positive-norm}
\|d^k\|^2\leq
2C_1^2\bar r^2+2C_3^2\|s^{k-1}\|^2\|d^{k-1}\|^2.
\end{align}

Case III: Suppose \(d^k=\zeta_kv(x^k)+\frac{\lambda\beta_k}{1-\beta_k/b_k^{\max}}s^{k-1}\), where \(\beta_k<0\). By \eqref{eq:beta-damping} and the first bound in \eqref{eq:bmax}, $|\bar\beta_k|\|s^{k-1}\|\leq\kappa\zeta_k\|v(x^k)\|$. Applying the triangle inequality, we obtain
\begin{align}\label{eq:negative-norm}
\|d^k\|^2
&\leq \bigl(\zeta_k\|v(x^k)\|
             +|\bar\beta_k|\|s^{k-1}\|\bigr)^2 \leq (1+\kappa)^2\zeta_k^2\|v(x^k)\|^2
\leq (1+\kappa)^2 C_1^2\bar r^2,
\end{align}
where the last inequality follows from \eqref{31} and \eqref{44}.

Since \(C_1\geq1\) and \(C_3\geq L\bar r/(cr^2)\), combining \eqref{123} with \eqref{eq:positive-norm} and \eqref{eq:negative-norm}, for every \(k\geq1\) we have
\begin{align}\label{56}
\|d^k\|^2
\leq 2(1+\kappa)^2 C_1^2\bar r^2
   +2C_3^2\|s^{k-1}\|^2\|d^{k-1}\|^2.
\end{align}\noindent
We now bound the cumulative step. For $l \geq k$, let $u^k = \frac{d^k}{\|d^k\|}$ in Lemma 4.2. Then
\begin{align}\label{50}
x^l-x^k
&=\sum_{j=k}^{l-1}(x^{j+1}-x^j)=\sum_{j=k}^{l-1}\|s^j\|u^j=\sum_{j=k}^{l-1}\|s^j\|u^k+\sum_{j=k}^{l-1}\|s^j\|(u^j-u^k),
\end{align}
and the triangle inequality yields
\begin{align}\label{51}
\sum_{j=k}^{l-1}\|s^j\|
&\leq \|x^l-x^k\|+\sum_{j=k}^{l-1}\|s^j\|\|u^j-u^k\|\leq 2B+\sum_{j=k}^{l-1}\|s^j\|\|u^j-u^k\|.
\end{align}

Choose a positive integer $\Delta$ such that
\begin{align}\label{52}
\Delta\geq 8C_3B.
\end{align}
By Lemma 4.2, we can pick $k_0>0$ large enough so that
\begin{align}\label{53}
\sum_{i\geq k_0}\|u^{i+1}-u^i\|^2\leq\frac{1}{4\Delta}.
\end{align}

For indices $j>k\geq k_0$ and $j-k\leq\Delta$, the Cauchy--Schwarz inequality together with \eqref{53} gives
\begin{align}\label{54}
\|u^j-u^k\|
&\leq\sum_{i=k}^{j-1}\|u^{i+1}-u^i\|\leq\sqrt{j-k}\left(\sum_{i=k}^{j-1}\|u^{i+1}-u^i\|^2\right)^{1/2}\leq\sqrt{\Delta}\left(\frac{1}{4\Delta}\right)^{1/2}
=\frac12.
\end{align}
Substituting \eqref{54} into \eqref{51} and rearranging, we obtain
\begin{align}\label{55}
\sum_{j=k}^{l-1}\|s^j\|\leq4B,
\quad \text{where } l>k\geq k_0 \text{ and } l-k\leq\Delta.
\end{align}

Finally, we prove that $\{d^l\}$ is uniformly bounded.
Setting $k=l$ in \eqref{56} gives
\[
\|d^l\|^2
\leq 2(1+\kappa)^2 C_1^2\overline r^{\,2}
+2C_3^2\|s^{l-1}\|^2\|d^{l-1}\|^2.
\]
Defining $S_i=2C_3^2\|s^i\|^2$ and expanding the recurrence relation, we obtain
\begin{align}\label{57}
\|d^l\|^2
&\leq 2{(1+\kappa)^2} C_1^2\overline{r}^{\,2}
\left(\sum_{i=k_0+1}^{l}\prod_{j=i}^{l-1}S_j\right)
+\|d^{k_0}\|^2\prod_{j=k_0}^{l-1}S_j,
\quad \forall l>k_0.
\end{align}

We now bound the product of any $\Delta$ consecutive terms $S_j$. For every $k\geq k_0$, the arithmetic--geometric mean inequality, together with \eqref{52} and \eqref{55}, we can get
\begin{align}\label{58}
\prod_{j=k}^{k+\Delta-1}S_j
&=\prod_{j=k}^{k+\Delta-1}2C_3^2\|s^j\|^2\notag\\
&=\left(\prod_{j=k}^{k+\Delta-1}\sqrt{2}C_3\|s^j\|\right)^2\notag\\
&\leq\left(\frac{\sum_{j=k}^{k+\Delta-1}\sqrt{2}C_3\|s^j\|}
{\Delta}\right)^{2\Delta}\notag\\
&\leq\left(\frac{4\sqrt{2}C_3B}{\Delta}\right)^{2\Delta}\notag\\
&\leq\left(\frac{1}{\sqrt{2}}\right)^{2\Delta}
=\frac{1}{2^\Delta},
\end{align}
which implies that every complete block of $\Delta$ consecutive terms
provides a decay factor of $2^{-\Delta}$. For an arbitrary number of
terms $l-i$, we decompose the product into
$\lfloor(l-i)/\Delta\rfloor$ complete blocks and a remainder block of
at most $\Delta-1$ terms. Since the sequence $\{x^k\}$ remains in the
level set $\mathcal L$, the triangle inequality and Assumption 4.1(b)
guarantee that $\|s^j\|=\|x^{j+1}-x^j\|\leq2B$. This implies
\begin{align*}
S_j=2C_3^2\|s^j\|^2\leq8C_3^2B^2.
\end{align*}
Thus, the product of the terms in the remainder block is bounded
by a constant $M$,
\begin{align*}
M=\max\{1,(8C_3^2B^2)^{\Delta-1}\}.
\end{align*}
By isolating the remainder block, the products appearing in
\eqref{57} are dominated by a geometric series
\begin{align*}
\prod_{j=i}^{l-1}S_j
\leq M\left(2^{-\Delta}\right)^{\lfloor(l-i)/\Delta\rfloor}
\leq M2^{-\lfloor(l-i)/\Delta\rfloor}.
\end{align*}
Thus, a uniform positive constant $C_4>0$ exists, ensuring that
\begin{align}\label{59}
\|d^l\|^2
&\leq 2{(1+\kappa)^2}C_1^2\overline{r}^{\,2}M
\left(\sum_{i=k_0+1}^{l}2^{-\lfloor(l-i)/\Delta\rfloor}\right)+M\|d^{k_0}\|^2 2^{-\lfloor(l-k_0)/\Delta\rfloor}
\leq C_4^2,
\end{align}

for all $l>k_0$. Enlarging $C_4$ to cover the finitely many
indices $0\leq l\leq k_0$, we obtain $\|d^l\|\leq C_4$
for all $l\geq0$. From \eqref{28}, $h^2(x^k,d^k) \geq c^2h^2(x^k,v(x^k))$. Combined with $\|v(x^k)\| \geq r$ and Lemma 2.3(b), this yields
\begin{align*}
	\sum_{k \geq 1}\frac{h^{2}(x^{k},d^{k})}{\|d^{k}\|^{2}} 
	&\geq \sum_{k \geq 1}\frac{c^2h^{2}(x^{k},v(x^{k}))}{\|d^{k}\|^{2}} \geq \sum_{k \geq 1}\frac{c^2\|v(x^{k})\|^{4}}{4\|d^{k}\|^{2}}\geq \sum_{k \geq 1}\frac{c^2r^{4}}{4 C_4^2} = \infty.
\end{align*}
This contradicts the Zoutendijk-type condition \eqref{33}
and establishes \eqref{35}. By \eqref{35}, there exists a subsequence $\{x^{k_j}\}$ such that
$\|v(x^{k_j})\|\to0$. Since all iterates lie in the compact set
$\mathcal L$, this subsequence has a further subsequence converging
to some $x^*\in\mathcal L$. By continuity of $v$, we have
$v(x^*)=0$. Hence $x^*$ is an $O$-critical accumulation point of
$\{x^k\}$ by Lemma 2.3(a)--(b).\qed
\label{chg:convergence-end}

\section{Numerical Results}
\label{sec:numerics}\label{chg:experiment-start}\label{sec:experiment-settings}

In this section,   numerical experiments  are presented to evaluate the practical performance and computational efficiency of the proposed SMCG-W method (Algorithm~\ref{alg3}) for solving unconstrained vector optimization problems. The SMCG-W method is compared against the alternative Hager--Zhang (AVHZ) \cite{hu2024alternative}, the nonnegative Hestenes--Stiefel (HS+) \cite{lucambio2018nonlinear}, the nonnegative Liu--Storey (LS+) \cite{goncalves2022liu}, and the classical steepest descent (SD) \cite{sd2000} methods. All numerical experiments were executed on a personal computer equipped with MATLAB R2023b, an Intel(R) Core(TM) i5-10210U CPU operating at 1.60 GHz, and 16 GB of RAM. All methods use MATLAB's \texttt{quadprog} solver for the quadratic programming formulation of the vector steepest descent subproblem \eqref{6}.

The baseline nonlinear CG methods and their respective parameter settings are specified as follows.
\begin{enumerate}
	\item[(i)] The AVHZ method \cite{hu2024alternative}: $\beta_k^{AVHZ} = \max \left\{ 0, \beta_k^{VHZ} \right\}$, where 
	\begin{align*}
		\beta_k^{VHZ} = \frac{-h(x^k, v(x^k))+h(x^{k-1}, v(x^k))}{h(x^k, d^{k - 1})-h(x^{k-1}, d^{k - 1})} - \mu_0 h(x^k, d^{k-1}) \frac{\| JF(x^k) - JF(x^{k-1}) \|_{2,\infty}^2}{( h(x^k, d^{k-1}) - h(x^{k-1}, d^{k-1}) )^2},
	\end{align*}
	with $\mu_0 = 1$.
	
	\item[(ii)] The HS+ method \cite{lucambio2018nonlinear}:  $\beta_k^{HS+} = \max \left\{ 0, \beta_k^{HS} \right\}$, where 
	\begin{align*}
		\beta_k^{HS} = \frac{-h(x^k, v(x^k)) + h(x^{k-1}, v(x^k))}{h(x^k, d^{k-1}) - h(x^{k-1}, d^{k-1})}.
	\end{align*}
	
	\item[(iii)] The LS+ method \cite{goncalves2022liu}:  $\beta_k^{LS+} = \max \left\{ 0, \beta_k^{LS} \right\}$, where 
	\begin{align*}
		\beta_k^{LS} = \frac{-h(x^k, v(x^k)) + h(x^{k-1}, v(x^k))}{-h(x^{k-1}, d^{k-1})}.
	\end{align*}
	
	\item[(iv)] The SD method \cite{sd2000}: The classical steepest descent approach, where the search direction is  $d^k = v(x^k)$.
	
\item[(v)] The SMCG-W method: Algorithm \ref{alg3} with direction parameters $\xi_1=0.75$, $c_1=10^{-4}$, and $\mu=1.1$, $\kappa=0.25$, and $\lambda=0.75$. The adaptive initial stepsize strategy uses $\sigma_0=\sigma_1=1$ and $N=3$, together with $\tau_0=95$, $\eta=0.3$, $\alpha_{\max}=10^{10}$, $\alpha_{\min}=10^{-4}$, and $[\tau_{\min},\tau_{\max}]=[10,200]$.
\end{enumerate}

\label{sec:line-implementation}\label{chg:line-implementation}
\hspace{2em}For a fair comparison, all methods employ the strong Wolfe line search  \eqref{10}--\eqref{11} with  $\rho = 10^{-4}$, $\sigma = 0.1$, and $e=(1,\ldots,1)^T$. The line search tests the componentwise Armijo decrease and the strong curvature condition based on the maximum directional derivative, employing componentwise bracketing and midpoint zoom to find the accepted step. For the AVHZ, HS+, LS+, and SD methods, we use the classical strategy proposed in \cite{lucambio2018nonlinear}:
\begin{equation}\label{eq:classstepsize}
	\alpha_k^{(0)} =
	\begin{cases}
		\min \left( \max \left( \dfrac{1}{\|v(x^0)\|}, 1 \right), \alpha_{\max} \right), & \text{if } k = 0, \\[10pt]
		\min \left( \max \left( \alpha_{k-1} \dfrac{h(x^{k-1}, d^{k-1})}{h(x^k, d^k)}, 0.02 \right), 100 \right), & \text{if } k \geq 1,
	\end{cases}
\end{equation}
where $\alpha_{\max} = 10^{10}$. The proposed SMCG-W method employs the memoryless BFGS and history-based adaptive stepsize strategy in Section \ref{sec:initializer}.

\hspace{2em} It follows from Lemma 2.3  that $D(x) = 0$ if and only if $x \in \mathbb{R}^n$ is an $O$-critical point for the vector optimization problem \eqref{1}. Thus, we terminate runs successfully once $-D(x^k) \leq 5 \times \text{eps}^{1/2}$, where $\text{eps} = 2^{-52} \approx 2.22 \times 10^{-16}$ is the machine precision. Additionally, runs exceeding a maximum budget of 5000 iterations are declared unsuccessful. To avoid numerical scaling difficulties, a preconditioning strategy \cite{goncalves2022liu} is applied to problem \eqref{1}, yielding the scaled problem\label{chg:scaling}
\begin{align} \label{eq:scaled_problem}
\min_{x\in\mathbb{R}^n} \big(\gamma_1 F_1(x),\dots,\gamma_m F_m(x)\big),
\end{align}
where $\gamma_j = 1/\max\big(1,\|\nabla F_j(x_0)\|_\infty\big)$ for $j=1,\dots,m$, and $x_0\in\mathbb{R}^n$ is a given starting point. For $O=\mathbb R_+^m$, scaling preserves the Pareto-optimal solutions of the original problem.

\label{sec:metrics}\label{chg:metrics}
\hspace{2em}We benchmark algorithmic performance using the performance profiles introduced by Dolan and Mor\'{e} \cite{dolan2002benchmarking}. We construct these profiles based on four representative computational metrics: the number of iterations (IT), the number of function evaluations (NF), the number of gradient evaluations (NG), and the CPU computing time (CPU) in seconds. For a given problem, NF and NG are counted uniformly. Specifically, each function or gradient call is counted as one evaluation. Let $S$ denote the set of solvers under evaluation, $P$ denote the set of test problems, and $t_{p,s}$ denote the specific performance metric of solver $s \in S$ on problem $p \in P$. The performance ratio $r_{p,s}$ is defined by
\begin{align*}
	r_{p,s} = \frac{t_{p,s}}{\min \{ t_{p,s} \mid s \in S \}}.
\end{align*}
If a solver fails on a problem, we set its performance ratio \(r_{p,s} = \infty\).

Consequently, the cumulative distribution function $\rho_s(\tau)$ for solver $s$ is given by
\begin{align*}
	\rho_s(\tau) = \frac{|\{p \in P \mid r_{p,s} \leq \tau\}|}{|P|}, \quad \tau \geq 1.
\end{align*}
In the performance profile plots, the value $\rho_s(1)$  represents the fraction of problems for which solver $s$ is the most efficient including ties. As $\tau$ increases, $\rho_s(\tau)$ converges to the fraction of problems for which $s$ has a finite performance ratio. Solvers whose profile curves lie highest and furthest left are thus considered the most efficient and robust.

\label{sec:starts}
\hspace{2em}Table \ref{tab:test_problems} summarizes the main characteristics of the 50 vector optimization test problems, all taken from the standard multiobjective optimization literature. For each instance, $m$ and $n$ denote the numbers of objective functions and decision variables, respectively. Each test problem is solved 100 times with initial points drawn uniformly from the box $\{x\in\mathbb{R}^n\mid lb\leq x\leq ub\}$, where $lb$ and $ub$ are the lower and upper bounds. For each problem, the initial points are generated before the experiments and stored in a matrix. In a given experimental run, all methods use the same initial point from this saved matrix. A run is considered successful if an approximate $O$-critical point is found within the prescribed iteration limit. Tables~\ref{tab:performance_1} and \ref{tab:performance_2} report the success rates and the median values of IT, NF, NG, and CPU over the successful runs of each method.

\begin{table}[!htbp]  % 添加! 提高浮动优先级，尝试放在here、top、bottom、page 等位置
		\centering
		\caption{Test problems}
		\label{tab:test_problems}\label{chg:testtable}
		\begin{tabular}{l@{\hspace{0.5em}}c@{\hspace{0.5em}}l@{\hspace{0.5em}}c@{\hspace{0.5em}}c@{\hspace{0.5em}}c@{\hspace{0.5em}}c}
			\toprule
			Number& Problem & References & \(m\) & \(n\)& \(lb^T\) & \(ub^T\) \\
			\midrule
        1 & BK1   & \cite{huband2006review} & 2 & 2 & \((-5,-5)\) & \((10,10)\) \\
        2 & DGO1    & \cite{huband2006review} & 2 & 1 & \(-10\) & \(13\) \\
        3 & KW2    & \cite{kim2005adaptive} & 2 & 2 & \((-3,-3)\) & \((3,3)\) \\
        4 & JOS1-1    & \cite{01jj} & 2 & 10 & \((-10000,\dots,-10000)\) & \((10000,\dots,10000)\) \\
        5 & JOS1-2        & \cite{01jj} & 2 & 100 & \((-10000,\dots,-10000)\) & \((10000,\dots,10000)\) \\
        6 & JOS1-3       & \cite{01jj} & 2 & 1000 & \((-10000,\dots,-10000)\) & \((10000,\dots,10000)\) \\
        7 & MLF1    & \cite{huband2006review} & 2 & 1 & \(0\) & \(20\) \\
        8 & MLF2    & \cite{huband2006review} & 2 & 2 & \((-10,-10)\) & \((10,10)\) \\
        9 & TE1    & \cite{t2019} & 2 & 2 & \((-1,-1)\) & \((1,1)\) \\
        10 & TE2 & \cite{t2019} & 2 & 2 & \((-2,-2)\) & \((2,2)\) \\
        11 & TE6 & \cite{t2019} & 2 & 2 & \((0,0)\) & \((100,100)\) \\
        12 & AP2  & \cite{ansary2015modified} & 2 & 1 & \(-100\) & \(100\) \\
        13 & SP1  & \cite{huband2006review} & 2 & 2 & \((-100,-100)\) & \((100,100)\) \\
        14 & SSFYY2  & \cite{huband2006review} & 2 & 1 & \(-100\) & \(100\) \\
        15 & SK1  & \cite{huband2006review} & 2 & 1 & \(-100\) & \(100\) \\
        16 & SK2  & \cite{huband2006review} & 2 & 4 & \((-10,-10,-10,-10)\) & \((10,10,10,10)\) \\
        17 & VU1    & \cite{huband2006review} & 2 & 2 & \((-3,-3)\) & \((3,3)\) \\
        18 & MOP1    & \cite{huband2006review} & 2 & 1 & \(-100000\) & \(100000\) \\
        19 & MOP2 & \cite{huband2006review} & 2 & 2 & \((-4,-4)\) & \((4,4)\) \\
        20 & MOP3    & \cite{huband2006review} & 2 & 2 & \((-\pi,-\pi)\) & \((\pi,\pi)\) \\
        21 & DD1    & \cite{das1998normal} & 2 & 5 & \((-20,\dots,-20)\) & \((20,\dots,20)\) \\
        22 & Toi4    & \cite{toint1983test} & 2 & 4 & \((-2,-2,-2,-2)\) & \((5,5,5,5)\) \\
        23 & Hil1    & \cite{hillermeier2001generalized} & 2 & 2 & \((0,0)\) & \((1,1)\) \\
        24 & PNR    & \cite{preuss2006pareto} & 2 & 2 & \((-2,-2)\) & \((2,2)\) \\
        25 & MMR1   & \cite{miglierina2008box} & 2 & 2 & \((0,0)\) & \((1,1)\) \\
        26 & Lov5   & \cite{lovison2011singular} & 2 & 3 & \((-2,-2,-2)\) & \((2,2,2)\) \\
        27 & TE7 & \cite{t2019} & 2 & 3 & \((0,0,0)\) & \((10,10,10)\) \\
        28 & IKK1   & \cite{huband2006review} & 3 & 2 & \((-50,-50)\) & \((50,50)\) \\
        29 & TE8-1 & \cite{t2019} & 3 & 15 & \((0,\dots,0)\) & \((10,\dots,10)\) \\
        30 & TE8-2 & \cite{t2019} & 3 & 30 & \((0,\dots,0)\) & \((10,\dots,10)\) \\
        31 & TE8-3 & \cite{t2019} & 3 & 50 & \((0,\dots,0)\) & \((10,\dots,10)\) \\
        32 & MOP5    & \cite{huband2006review} & 3 & 2 & \((-30,-30)\) & \((30,30)\) \\
        33 & MOP7    & \cite{huband2006review} & 3 & 2 & \((-400,-400)\) & \((400,400)\) \\
        34 & FDS-1   & \cite{fliege2009newton} & 3 & 10 & \((-2,\dots,-2)\) & \((2,\dots,2)\) \\
        35 & SLCDT2    & \cite{schutze2008convergence} & 3 & 10 & \((-100,\dots,-100)\) & \((100,\dots,100)\) \\
        36 & AP1  & \cite{ansary2015modified} & 3 & 2 & \((-100,-100)\) & \((100,100)\) \\
        37 & FDS-2     & \cite{fliege2009newton} & 3 & 100 & \((-2,\dots,-2)\) & \((2,\dots,2)\) \\
        38 & MGH16-1   & \cite{more1981testing} & 10 & 4 & \((-25,-25,-25,-25)\) & \((25,25,25,25)\) \\
        39 & MGH16-2   & \cite{more1981testing} & 50 & 4 & \((-25,-25,-25,-25)\) & \((25,25,25,25)\) \\
        40 & MGH16-3  & \cite{more1981testing} & 100 & 4 & \((-25,-25,-25,-25)\) & \((25,25,25,25)\) \\
        41 & MGH26    & \cite{more1981testing} & 4 & 4 & \((-1,-1,-1,-1)\) & \((1,1,1,1)\) \\
        42 & MGH27-1    & \cite{more1981testing} & 50 & 50 & \((-1,\dots,-1)\) & \((1,\dots,1)\) \\
        43 & MGH27-2    & \cite{more1981testing} & 100 & 100 & \((-1,\dots,-1)\) & \((1,\dots,1)\) \\
        44 & MGH27-3    & \cite{more1981testing} & 1000 & 1000 & \((-1,\dots,-1)\) & \((1,\dots,1)\) \\
        45 & Toi9-1    & \cite{toint1983test} & 4 & 4 & \((-1,-1,-1,-1)\) & \((1,1,1,1)\) \\
        46 & Toi9-2    & \cite{toint1983test} & 14 & 14 & \((-1,\dots,-1)\) & \((1,\dots,1)\) \\
        47 & Toi9-3    & \cite{toint1983test} & 24 & 24 & \((-1,\dots,-1)\) & \((1,\dots,1)\) \\
        48 & Toi10-1 & \cite{toint1983test} & 9 & 10 & \((-2,\dots,-2)\) & \((2,\dots,2)\) \\
        49 & Toi10-2 & \cite{toint1983test} & 49 & 50 & \((-2,\dots,-2)\) & \((2,\dots,2)\) \\
        50 & Toi10-3 & \cite{toint1983test} & 99 & 100 & \((-2,\dots,-2)\) & \((2,\dots,2)\) \\
			\bottomrule
		\end{tabular}
	\end{table}

\begin{sidewaystable}
    \centering
    \caption{Performance comparison of the five methods over test problems 1--25}
    \label{tab:performance_1}
    \setlength{\tabcolsep}{2pt}
    \begin{tabular}{l *{5}{c}}
        \toprule
        \multirow{1}{*}{Number} & \multicolumn{1}{c}{SMCG-W} & \multicolumn{1}{c}{AVHZ} & \multicolumn{1}{c}{HS+} & \multicolumn{1}{c}{LS+} & \multicolumn{1}{c}{SD} \\
        \hline
        & \%/IT/NF/NG/CPU & \%/IT/NF/NG/CPU & \%/IT/NF/NG/CPU & \%/IT/NF/NG/CPU & \%/IT/NF/NG/CPU \\
        \midrule
        1 & 100/4.5/145.5/56/0.0187 & 100/5/420.5/85/0.0214 & 100/5/499/99.5/0.0293 & 100/5/499/100/0.0198 & 100/5/420.5/85/0.0416 \\
        2 & 100/2/42/19/0.0130 & 100/2/71.5/24.5/0.0111 & 100/2/71.5/23.5/0.0195 & 100/2/71.5/23.5/0.0121 & 100/2/71.5/23.5/0.0151 \\
        3 & 100/2.5/49.5/31/0.0232 & 100/14.5/140/140/0.0730 & 100/15/131.5/134.5/0.1037 & 100/13/121.5/130/0.0663 & 100/10/100.5/98/0.0682 \\
        4 & 100/4/2211/75/0.0290 & 100/4/2211/75/0.0314 & 100/4/2211/75/0.0615 & 100/4/2211/75/0.0356 & 100/4/2211/75/0.0472 \\
        5 & 100/4/2211/75/0.0421 & 100/4/2211/75/0.0617 & 100/4/2211/75/0.0726 & 100/4/2211/75/0.0610 & 100/4/2211/75/0.0999 \\
        6 & 100/5/1575/69/0.6195 & 100/5/2947/99/0.6014 & 100/5/2947/99/0.6322 & 100/5/2947/99/0.6491 & 100/5/2947/99/0.6262 \\
        7 & 100/1/3/3/0.0110 & 100/1/3/3/0.0110 & 100/1/3/3/0.0114 & 100/1/3/3/0.0116 & 100/1/3/3/0.0115 \\
        8 & 100/5/246/70.5/0.0183 & 100/5/283.5/74/0.0232 & 100/5/351.5/89/0.0262 & 100/5/353.5/88/0.0279 & 100/5/275.5/67/0.0247 \\
        9 & 100/4/129/42/0.0154 & 100/4/382.5/53/0.0212 & 100/4/413/59.5/0.0285 & 100/4/413/59.5/0.0247 & 100/4/382.5/53/0.0221 \\
        10 & 100/4/211.5/55/0.0166 & 100/4/186/61/0.0222 & 100/4/179.5/61/0.0228 & 100/4/162.5/61/0.0249 & 100/4/139/55.5/0.0232 \\
        11 & 100/4/1455/71.5/0.0206 & 100/5/1494/82.5/0.0313 & 100/5/1885/108/0.0325 & 100/5/2074.5/119/0.0296 & 100/4/1345.5/72/0.0249 \\
        12 & 100/3/56/26/0.0131 & 100/3/195.5/36/0.0125 & 100/3/206.5/42/0.0131 & 100/3/206.5/43/0.0141 & 100/3/194/36/0.0131 \\
        13 & 100/6/317/58/0.0190 & 100/6/332.5/72.5/0.0327 & 100/6.5/462.5/78.5/0.0338 & 100/7/471.5/78.5/0.0357 & 100/11/380.5/105/0.0503 \\
        14 & 100/3/20/17/0.0120 & 100/3/197/37/0.0118 & 100/3/197/37/0.0122 & 100/3/204/40/0.0139 & 100/3/196.5/37/0.0128 \\
        15 & 100/3/54/12/0.0121 & 100/3/200/29/0.0122 & 100/3/203/32/0.0124 & 100/3/203/32/0.0138 & 100/3/200/29/0.0134 \\
        16 & 100/8/254.5/99/0.0311 & 100/8/511.5/123.5/0.0429 & 100/8/515.5/119/0.0429 & 100/8/503.5/115/0.0402 & 100/7/439/106.5/0.0363 \\
        17 & 100/78/1362.5/503/0.2704 & 100/96.5/797.5/623.5/0.4141 & 100/96/798/624.5/0.4164 & 100/96.5/833.5/609/0.4231 & 100/93/759/588/0.4336 \\
        18 & 100/4/1830/69/0.0155 & 100/4/1830/69/0.0204 & 100/4/1480.5/56.5/0.0223 & 100/4/1953/72/0.0237 & 100/4/1830/69/0.0224 \\
        19 & 100/1/3/3/0.0030 & 100/1/3/3/0.0088 & 100/1/3/3/0.0112 & 100/1/3/3/0.0101 & 100/1/3/3/0.0095 \\
        20 & 100/7/124.5/83/0.0283 & 100/7/264/101.5/0.0337 & 100/7/390/123/0.0474 & 100/7/363/118.5/0.0400 & 100/8/294/112/0.0445 \\
        21 & 100/9/100.5/64/0.0315 & 100/11/533/118.5/0.0535 & 100/11/511/111.5/0.0533 & 100/11/509/111.5/0.0519 & 100/10/511.5/105/0.0469 \\
        22 & 100/5/129/62/0.0176 & 100/4/292.5/81/0.0225 & 100/5/341.5/93/0.0253 & 100/5/395/98/0.0274 & 100/4/293/80/0.0227 \\
        23 & 100/8.5/220/109/0.0318 & 100/11/292/115.5/0.0532 & 100/11/232/110.5/0.0524 & 100/10.5/245/107.5/0.0505 & 100/10/162.5/96.5/0.0461 \\
        24 & 100/6/109.5/70.5/0.0257 & 100/7/105/79/0.0335 & 100/7/112.5/81/0.0339 & 100/7/112.5/81/0.0370 & 100/7/106.5/79/0.0347 \\
        25 & 100/8/291.5/168/0.0336 & 100/10/158.5/104.5/0.0449 & 100/9.5/176/109.5/0.0448 & 100/9.5/176/107.5/0.0480 & 100/9.5/172.5/108/0.0460 \\
        \bottomrule
    \end{tabular}
\end{sidewaystable}

\begin{sidewaystable}
    \centering
    \caption{Performance comparison of the five methods over test problems 26--50}
    \label{tab:performance_2}
    \setlength{\tabcolsep}{2pt}
    \begin{adjustbox}{max width=\linewidth}
    \begin{tabular}{l *{5}{c}}
        \toprule
        \multirow{1}{*}{Number} & \multicolumn{1}{c}{SMCG-W} & \multicolumn{1}{c}{AVHZ} & \multicolumn{1}{c}{HS+} & \multicolumn{1}{c}{LS+} & \multicolumn{1}{c}{SD} \\
        \hline
        & \%/IT/NF/NG/CPU & \%/IT/NF/NG/CPU & \%/IT/NF/NG/CPU & \%/IT/NF/NG/CPU & \%/IT/NF/NG/CPU \\
        \midrule
        26 & 100/2/7/7/0.0120 & 100/2/50/19/0.0115 & 100/2/50/19/0.0117 & 100/2/50/19/0.0125 & 100/2/50/19/0.0120 \\
        27 & 100/4/342/42/0.0198 & 100/4/294/38/0.0254 & 100/4/311/42.5/0.0239 & 100/4/326/43/0.0251 & 100/4/278/37/0.0238 \\
        28 & 100/3/59.5/23/0.0103 & 100/3/234.5/45.5/0.0155 & 100/3/253/47/0.0128 & 100/3/241.5/44.5/0.0084 & 100/3/234.5/43.5/0.0126 \\
        29 & 100/10.5/476/128.5/0.0615 & 100/12/850.5/206/0.0893 & 100/12/923/214/0.0814 & 100/12/925/210.5/0.0496 & 100/12/863/209.5/0.0769 \\
        30 & 100/13/510.5/155.5/0.0816 & 100/15.5/1032/225.5/0.1274 & 100/15.5/1060/225/0.0930 & 100/15.5/1060/225/0.0707 & 100/15.5/1019.5/225.5/0.0953 \\
        31 & 100/13/539/154.5/0.0858 & 100/15/1102/237/0.1546 & 100/15/1203/234/0.1141 & 100/15/1198.5/234/0.0953 & 100/15/1098/234/0.0983 \\
        32 & 100/1/4/4/0.0089 & 100/1/4/4/0.0120 & 100/1/4/4/0.0110 & 100/1/4/4/0.0121 & 100/1/4/4/0.0091 \\
        33 & 100/5/346/62/0.0269 & 100/5/404.5/72/0.0457 & 100/6/527.5/84.5/0.0369 & 100/6/547/87.5/0.0433 & 100/15/1239/221.5/0.0899 \\
        34 & 100/20/548/181.5/0.1199 & 100/24.5/1109/237/0.1663 & 100/24/1088/232/0.1351 & 100/24/1088/232/0.1834 & 100/24/1088/232/0.1422 \\
        35 & 100/4/849/54.5/0.0332 & 100/5/1484.5/92.5/0.0443 & 100/4/927/58/0.0319 & 100/4/927/58/0.0269 & 100/4/1105/69.5/0.0390 \\
        36 & 100/2/11/12/0.0124 & 100/2/183/19/0.0115 & 100/2/183/19/0.0120 & 100/2/183/19/0.0047 & 100/2/183/19/0.0146 \\
        37 & 100/47/11885.5/960.5/0.8103 & 100/55/1085/479.5/0.5873 & 100/55/1060.5/483.5/0.5859 & 100/55/1060.5/483.5/0.6691 & 100/55/1060.5/483.5/0.5768 \\
        38 & 100/6/388/224.5/0.0412 & 100/8/624/355.5/0.0601 & 100/7/655/374.5/0.1104 & 100/8/768.5/438/0.0939 & 100/23.5/1140/688/0.1763 \\
        39 & 100/8/1194/665.5/0.2532 & 100/12/910/529.5/0.2729 & 100/9/784/455/0.2703 & 100/9/786/458/0.2199 & 100/19/1086/639.5/0.3556 \\
        40 & 100/9.5/1553/869.5/0.8920 & 100/12/930/537/0.6674 & 100/9/710/421/0.5970 & 100/10/706/420.5/0.4957 & 100/15/936/553.5/0.7143 \\
        41 & 100/4/302/173.5/0.0196 & 100/4/173/101.5/0.0267 & 99/4/444.5/245.5/0.0357 & 100/4/443/245.5/0.0350 & 100/4/162/95/0.0240 \\
        42 & 100/1/2/2/0.0136 & 100/1/2/2/0.0171 & 100/1/2/2/0.0143 & 100/1/2/2/0.0145 & 100/1/2/2/0.0148 \\
        43 & 100/1/2/2/0.0173 & 100/1/2/2/0.0240 & 100/1/2/2/0.0191 & 100/1/2/2/0.0198 & 100/1/2/2/0.0201 \\
        44 & 100/1/2/2/1.5859 & 100/1/2/2/1.8227 & 100/1/2/2/1.8662 & 100/1/2/2/1.5581 & 100/1/2/2/1.5450 \\
        45 & 100/9/312/197/0.0378 & 100/11/340/207.5/0.0674 & 100/10/330/197/0.0665 & 100/10/361/208/0.0554 & 100/11.5/347/208/0.0609 \\
        46 & 100/7/348/201.5/0.0483 & 100/7/483/273/0.0676 & 100/7/457/266.5/0.0735 & 100/8/441/255.5/0.0670 & 100/14.5/383/226/0.0975 \\
        47 & 100/7/311/187.5/0.0586 & 100/7/513/295/0.0885 & 100/8/565/324/0.1010 & 100/8/556/326.5/0.0835 & 100/16/437/277.5/0.1472 \\
        48 & 100/9.5/1909/1082.5/0.1021 & 100/13/1715/970/0.1365 & 100/10/1122/660/0.0839 & 100/11/1594/890.5/0.1065 & 100/247/8109/5008.5/1.4166 \\
        49 & 100/22.5/4085/2287/0.8269 & 100/24/3061/1713/0.8108 & 100/30.5/4602.5/2562/1.1296 & 100/30.5/3882.5/2177.5/0.9037 & 99/353.5/14384/8403.5/7.7728 \\
        50 & 100/23/3530/1988.5/1.6217 & 100/28.5/4108/2343.5/2.1099 & 100/24/3719/2036/1.6106 & 100/23/3416.5/1913.5/1.4631 & 100/270.5/14195/8157/12.2726 \\
        
        \bottomrule
    \end{tabular}
    \end{adjustbox}
\end{sidewaystable}

\begin{figure}[p]
		\centering
		\begin{subfigure}[b]{0.45\textwidth}
			\includegraphics[width=\textwidth]{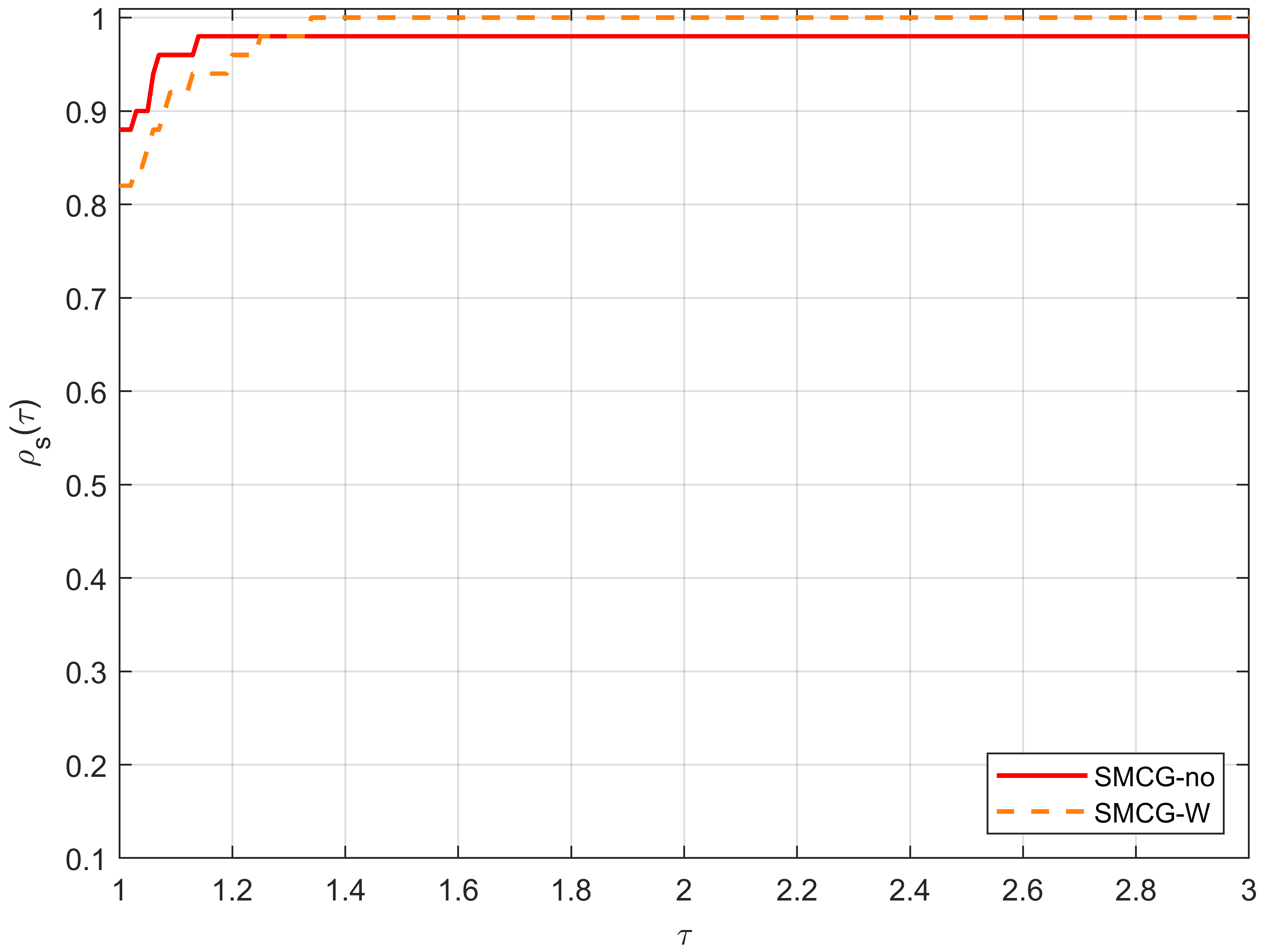}
			\caption{Performance in terms of number of iterations}
		\end{subfigure}
		\hfill
		\begin{subfigure}[b]{0.45\textwidth}
			\includegraphics[width=\textwidth]{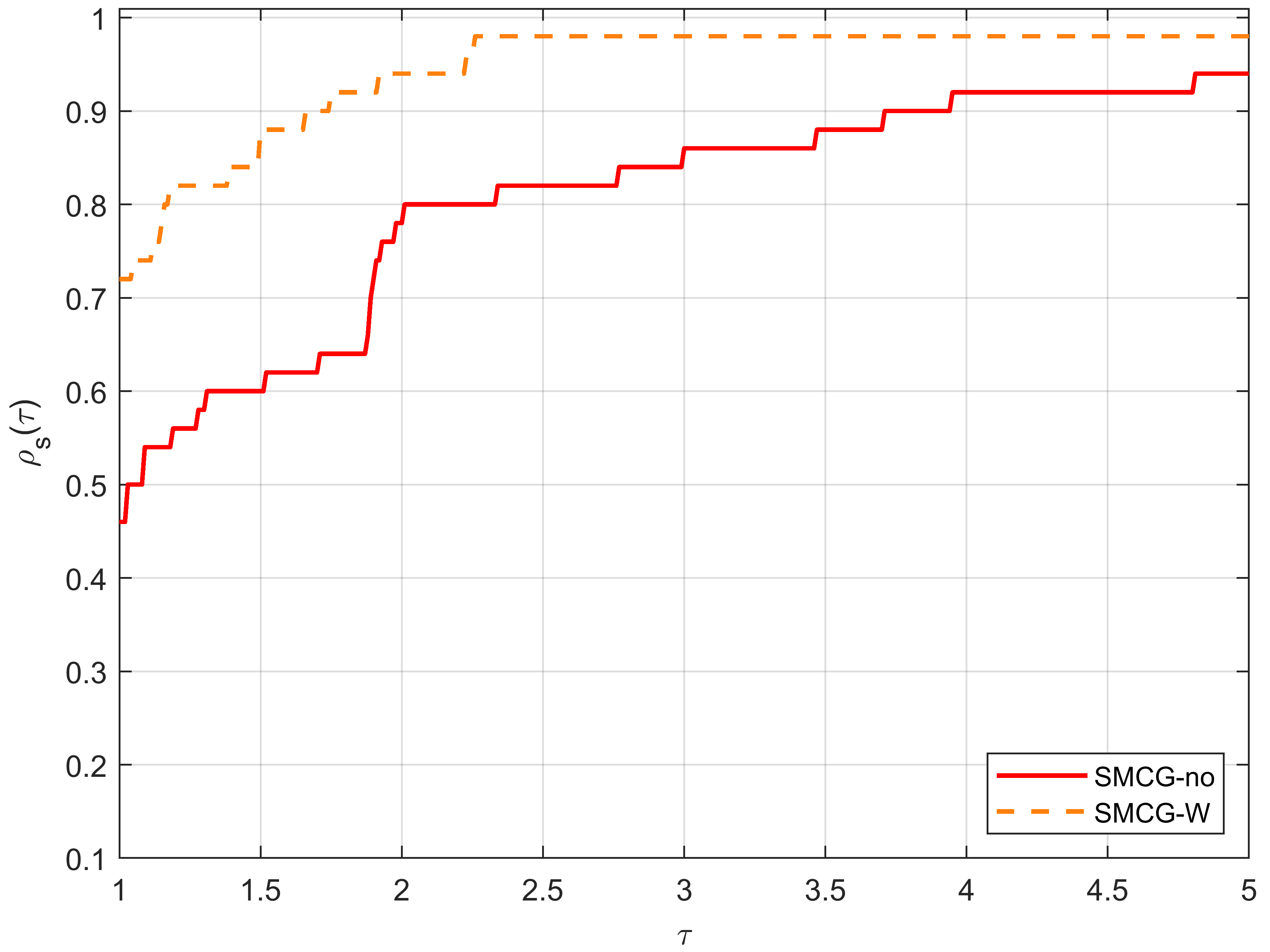}
			\caption{Performance in terms of number of function evaluations}
		\end{subfigure}
		
		\vspace{1em}
		\begin{subfigure}[b]{0.45\textwidth}
			\includegraphics[width=\textwidth]{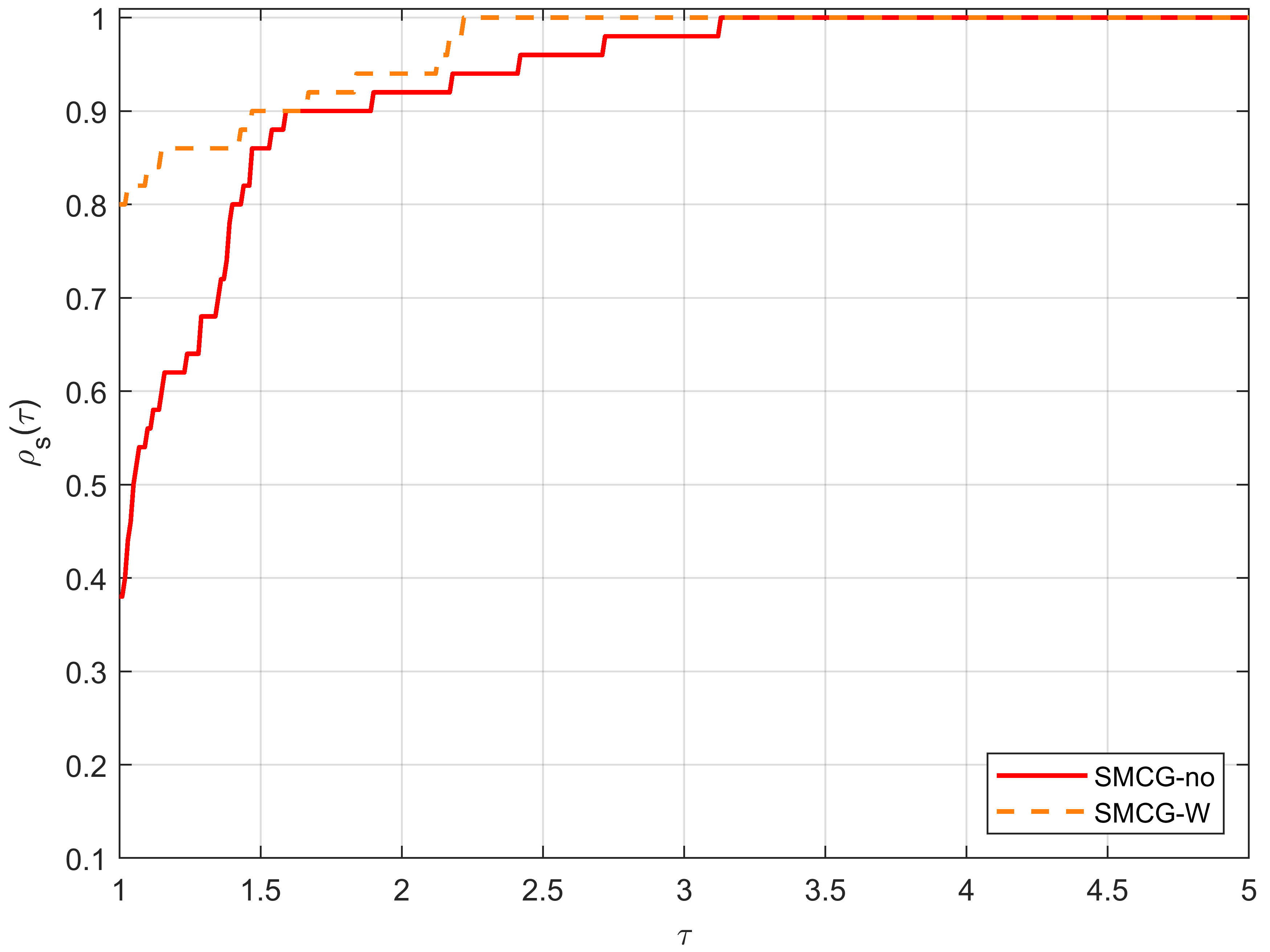}
			\caption{Performance in terms of number of gradient evaluations}
		\end{subfigure}
		\hfill
		\begin{subfigure}[b]{0.45\textwidth}
			\includegraphics[width=\textwidth]{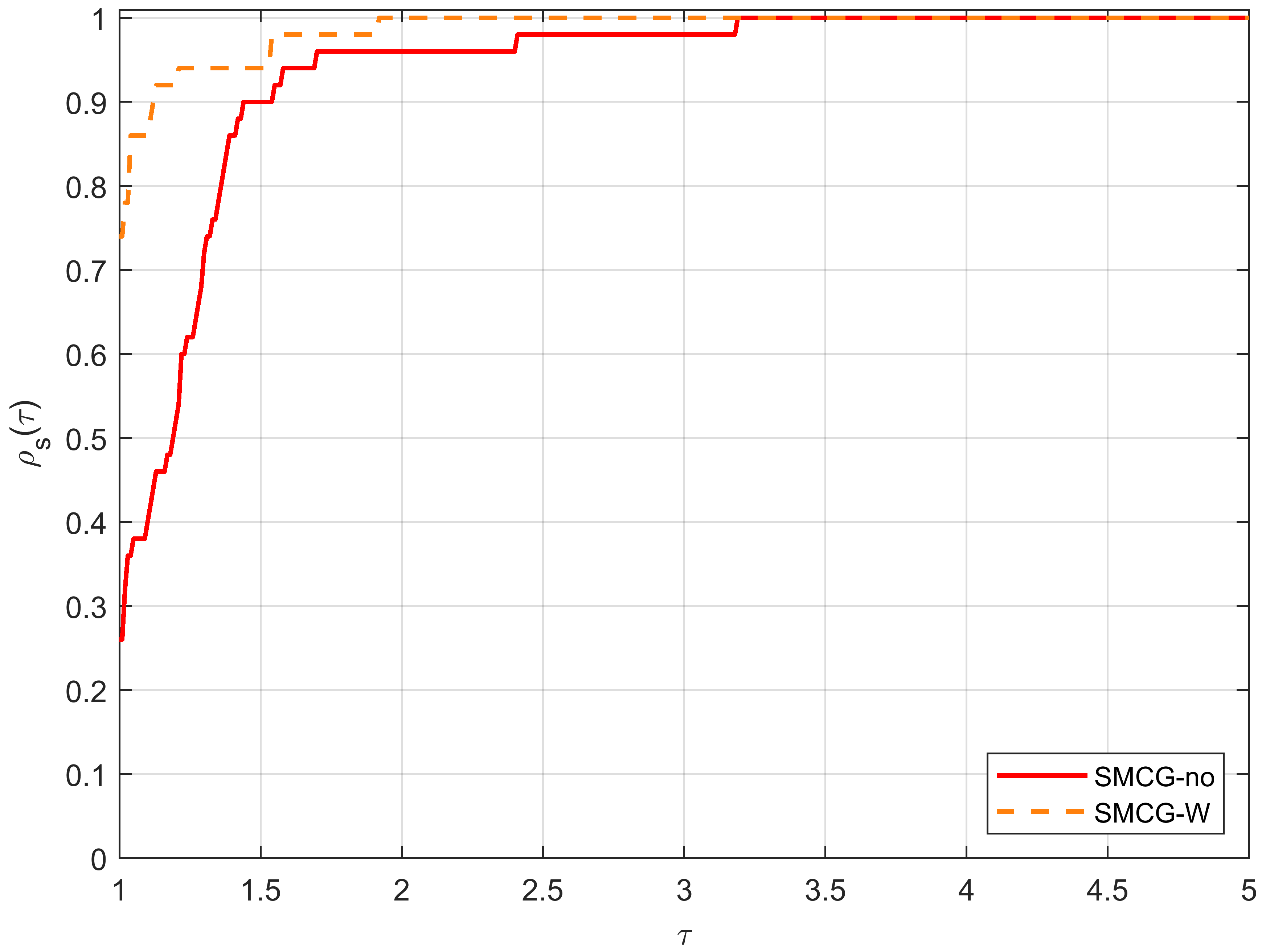}
			\caption{Performance in terms of CPU time}
		\end{subfigure}
		
		% 直接使用 figure 环境的 \caption
		\caption{Comparison of performance profiles with and without the adaptive initial stepsize.}
		\label{fig:stepsize-ablation}
	\end{figure}

\label{sec:ablation}\label{chg:ablation}
\hspace{2em}To assess the effect of the adaptive initial stepsize, we compare it with the classical strategy from \cite{lucambio2018nonlinear}. In Figure \ref{fig:stepsize-ablation}, the SMCG-no method denotes Algorithm \ref{alg3} with the classical initial stepsize rule \eqref{eq:classstepsize}; the only difference between SMCG-no and SMCG-W lies in the initial stepsize rule. As shown in Figure \ref{fig:stepsize-ablation}, at $\tau=1$, the two methods attain 72\% and 46\% of the NF,  and 74\% and 26\% of the CPU time, respectively. The NG profile also favors the adaptive rule, while the IT profiles are close and intersect. The adaptive initial stepsize therefore mainly reduces the evaluation counts and CPU time.

\begin{figure}[p]
		\centering
		\begin{subfigure}[b]{0.45\textwidth}
			\includegraphics[width=\textwidth]{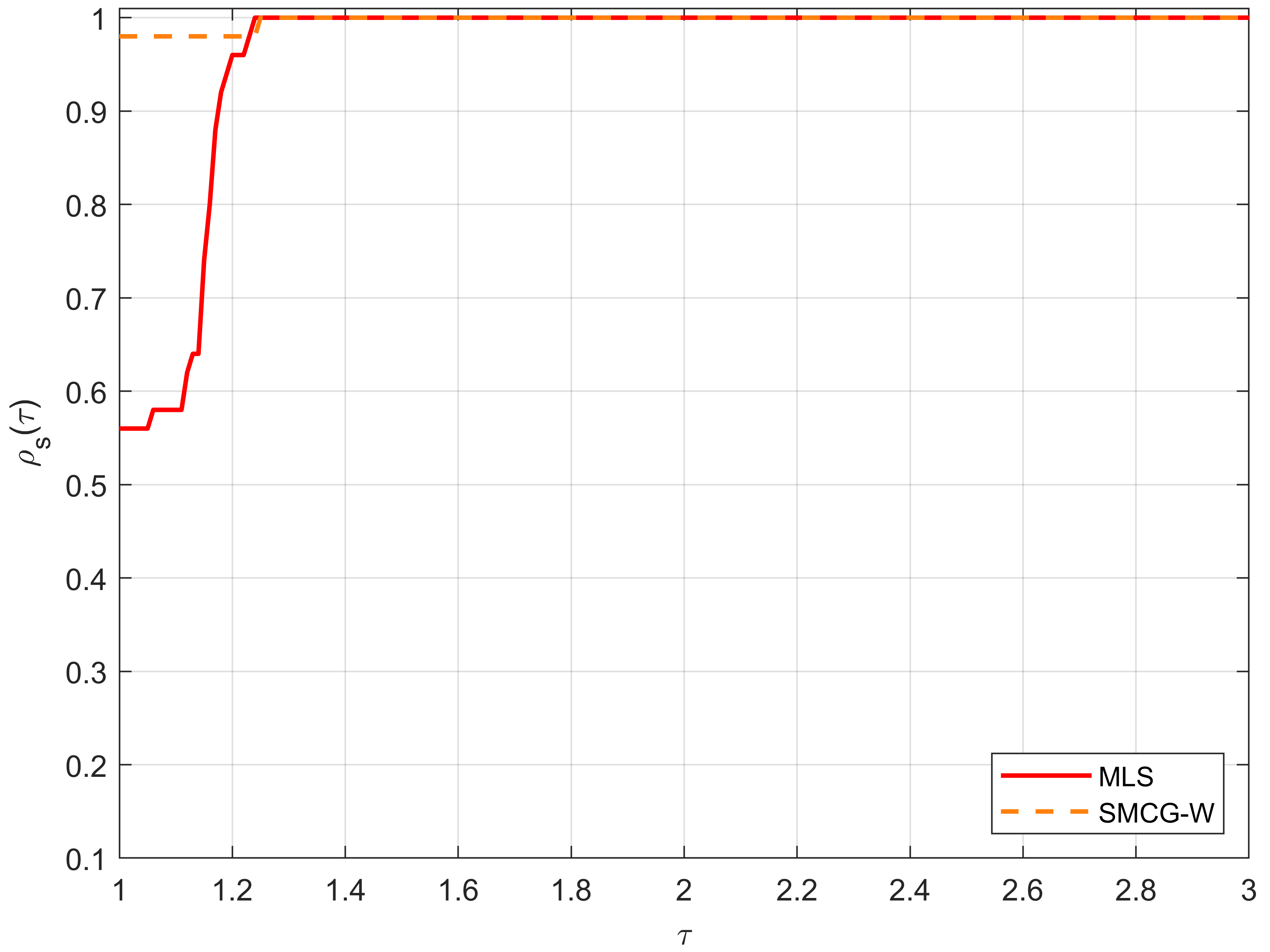}
			\caption{Performance in terms of number of iterations}
		\end{subfigure}
		\hfill
		\begin{subfigure}[b]{0.45\textwidth}
			\includegraphics[width=\textwidth]{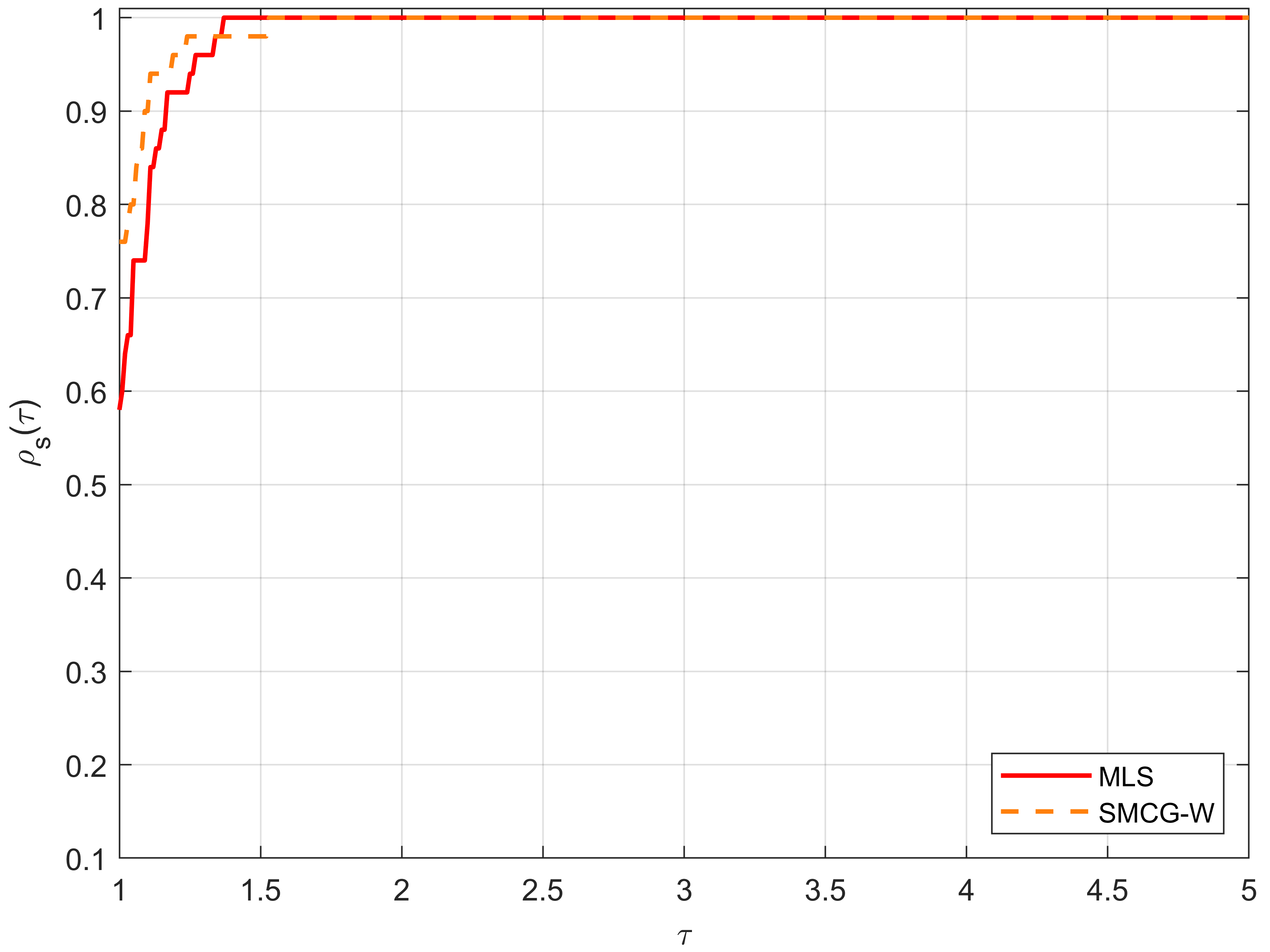}
			\caption{Performance in terms of number of function evaluations}
		\end{subfigure}
		
		\vspace{1em}
		\begin{subfigure}[b]{0.45\textwidth}
			\includegraphics[width=\textwidth]{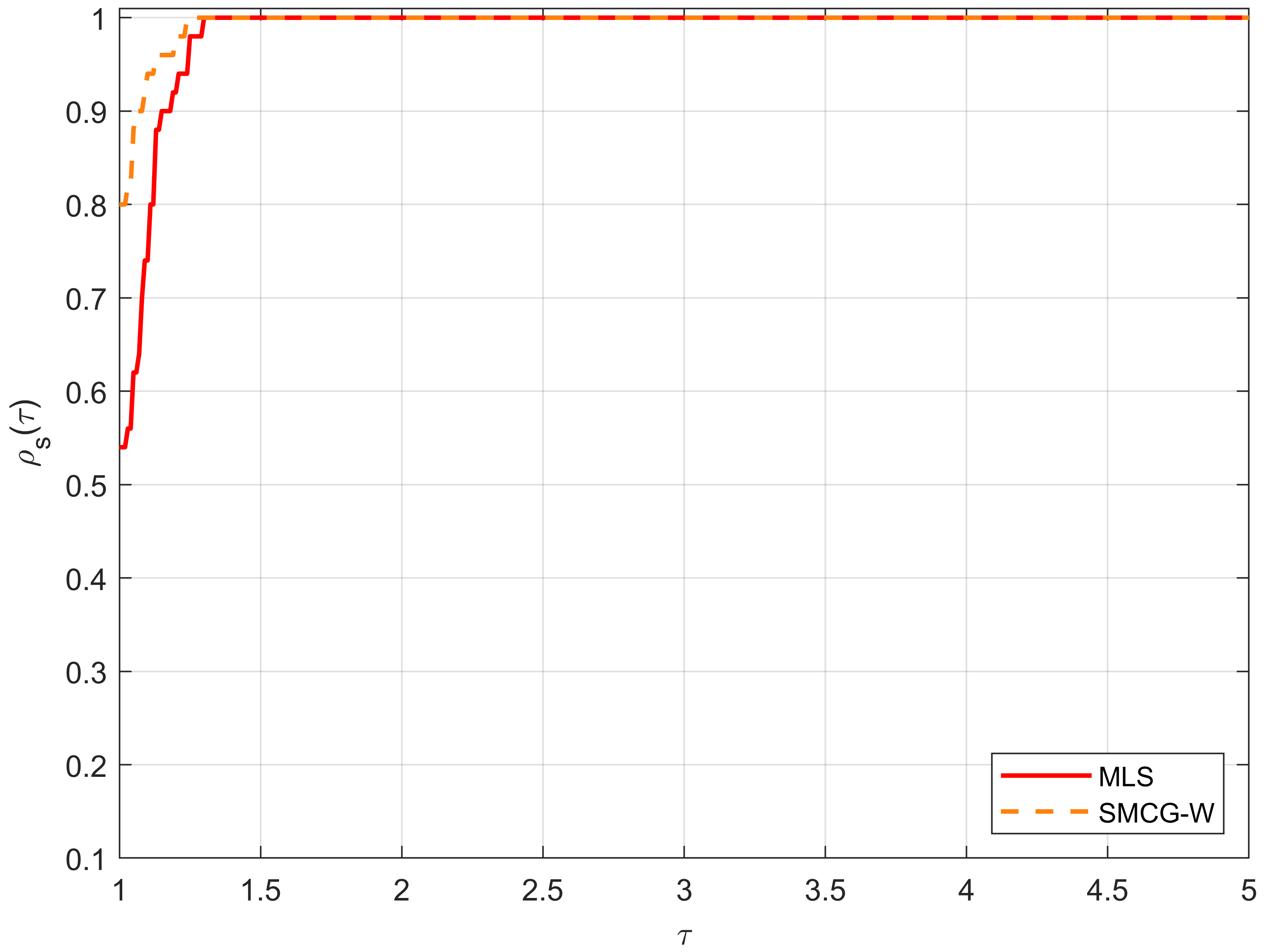}
			\caption{Performance in terms of number of gradient evaluations}
		\end{subfigure}
		\hfill
		\begin{subfigure}[b]{0.45\textwidth}
			\includegraphics[width=\textwidth]{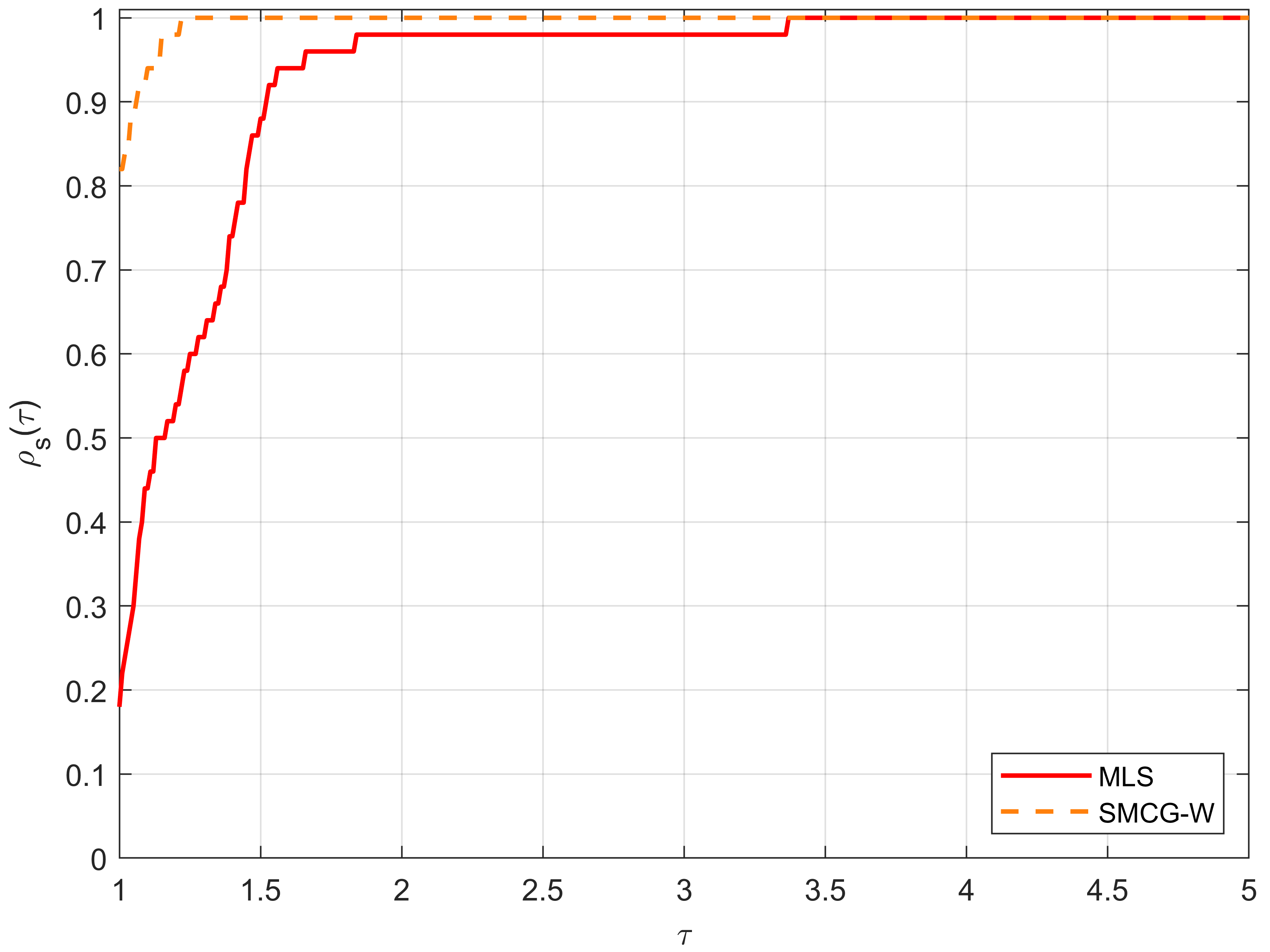}
			\caption{Performance in terms of CPU time}
		\end{subfigure}
		
		% 直接使用 figure 环境的 \caption
		\caption{Comparison of SMCG-W and the MLS-only variant under the same initial stepsize strategy.}
		\label{fig:mls-ablation}
	\end{figure}

\hspace{2em}Figure \ref{fig:mls-ablation} compares SMCG-W with the MLS-only variant using the same adaptive initial stepsize rule. At $\tau=1$, the two methods attain the IT on 98\% and 56\%, respectively, and the CPU time on 82\% and 18\%, respectively. The NF and NG profiles draw closer as $\tau$ increases. The subspace update thus makes its clearest contribution to IT and CPU time.

\begin{table}[!htbp]
\centering\small
\caption{Direction-branch frequencies and occurrence of negative raw coefficients}
\label{tab:branch-frequency}
\setlength{\tabcolsep}{7pt}
\renewcommand{\arraystretch}{1.0}
\begin{tabular}{crrrrr}
\toprule
Problem & $m$ & Updates & MLS (\%) & Subspace (\%) & Negative raw coefficient (\%)\\
\midrule
1 & 2 & 285 & 22.11 & 77.89 & 98.25\\
2 & 2 & 39 & 100.00 & 0.00 & 100.00\\
3 & 2 & 825 & 0.24 & 99.76 & 96.97\\
4 & 2 & 182 & 100.00 & 0.00 & 100.00\\
5 & 2 & 242 & 100.00 & 0.00 & 100.00\\
6 & 2 & 300 & 100.00 & 0.00 & 100.00\\
7 & 2 & 28 & 100.00 & 0.00 & 100.00\\
8 & 2 & 339 & 22.12 & 77.88 & 88.79\\
9 & 2 & 198 & 39.90 & 60.10 & 98.99\\
10 & 2 & 344 & 1.45 & 98.55 & 96.22\\
11 & 2 & 576 & 8.16 & 91.84 & 57.29\\
12 & 2 & 123 & 100.00 & 0.00 & 100.00\\
13 & 2 & 368 & 15.76 & 84.24 & 66.30\\
14 & 2 & 73 & 100.00 & 0.00 & 100.00\\
15 & 2 & 55 & 100.00 & 0.00 & 100.00\\
16 & 2 & 683 & 1.32 & 98.68 & 76.87\\
17 & 2 & 9485 & 0.00 & 100.00 & 100.00\\
18 & 2 & 178 & 100.00 & 0.00 & 100.00\\
19 & 2 & 213 & 0.47 & 99.53 & 94.37\\
20 & 2 & 597 & 3.52 & 96.48 & 87.10\\
21 & 2 & 826 & 0.73 & 99.27 & 99.52\\
22 & 2 & 254 & 40.55 & 59.45 & 71.65\\
23 & 2 & 1088 & 1.19 & 98.81 & 98.62\\
24 & 2 & 502 & 6.37 & 93.63 & 96.22\\
25 & 2 & 565 & 2.65 & 97.35 & 98.94\\
26 & 2 & 11 & 63.64 & 36.36 & 90.91\\
27 & 2 & 267 & 8.24 & 91.76 & 58.05\\
28 & 3 & 87 & 100.00 & 0.00 & 100.00\\
29 & 3 & 1028 & 4.47 & 95.53 & 99.81\\
30 & 3 & 1130 & 2.12 & 97.88 & 99.73\\
31 & 3 & 1098 & 2.64 & 97.36 & 99.91\\
32 & 3 & 0 & -- & -- & --\\
33 & 3 & 299 & 18.73 & 81.27 & 52.17\\
34 & 3 & 1943 & 0.00 & 100.00 & 100.00\\
35 & 3 & 253 & 18.18 & 81.82 & 29.64\\
36 & 3 & 8 & 62.50 & 37.50 & 87.50\\
37 & 3 & 4500 & 0.00 & 100.00 & 100.00\\
38 & 10 & 519 & 10.02 & 89.98 & 56.84\\
39 & 50 & 2462 & 1.06 & 98.94 & 85.05\\
40 & 100 & 2434 & 1.19 & 98.81 & 84.14\\
41 & 4 & 397 & 21.66 & 78.34 & 97.23\\
42 & 50 & 0 & -- & -- & --\\
43 & 100 & 0 & -- & -- & --\\
44 & 1000 & 0 & -- & -- & --\\
45 & 4 & 1153 & 1.04 & 98.96 & 91.41\\
46 & 14 & 633 & 2.84 & 97.16 & 49.92\\
47 & 24 & 650 & 1.69 & 98.31 & 50.15\\
48 & 9 & 2570 & 1.48 & 98.52 & 52.57\\
49 & 49 & 4196 & 0.52 & 99.48 & 40.56\\
50 & 99 & 3789 & 0.42 & 99.58 & 40.22\\
\midrule
\multicolumn{2}{l}{$m=2$ (pooled)} & 18646 & 9.54 & 90.46 & 95.02\\
\multicolumn{2}{l}{$m=3$ (pooled)} & 10346 & 2.83 & 97.17 & 96.83\\
\multicolumn{2}{l}{$m>3$ (pooled)} & 18803 & 1.65 & 98.35 & 59.01\\
\bottomrule
\end{tabular}
\par\smallskip
\begin{minipage}{0.97\textwidth}\footnotesize
The counts cover the 100 starting points per problem and include only directions used to update an iterate after the
initial steepest descent step. Percentages are weighted by the number of counted updates. The last column gives the
percentage with a negative raw coefficient before truncation in MLS or scaling in the subspace branch.
\end{minipage}
\end{table}

\hspace{2em}Table \ref{tab:branch-frequency} shows that the subspace branch accounts for approximately 87\%, 96\%, and 98\% of the updates in the two-objective, three-objective, and higher-objective groups, respectively. The raw coefficient of the selected branch is negative in about 95\%, 96\%, and 59\% of the updates, respectively. In the higher-objective group, a subset of problems accounts for about two thirds of the updates and has a pooled negative-coefficient rate of about 48\%, which lowers the group rate.

\begin{figure}[p]
		\centering
		\begin{subfigure}[b]{0.45\textwidth}
			\includegraphics[width=\textwidth]{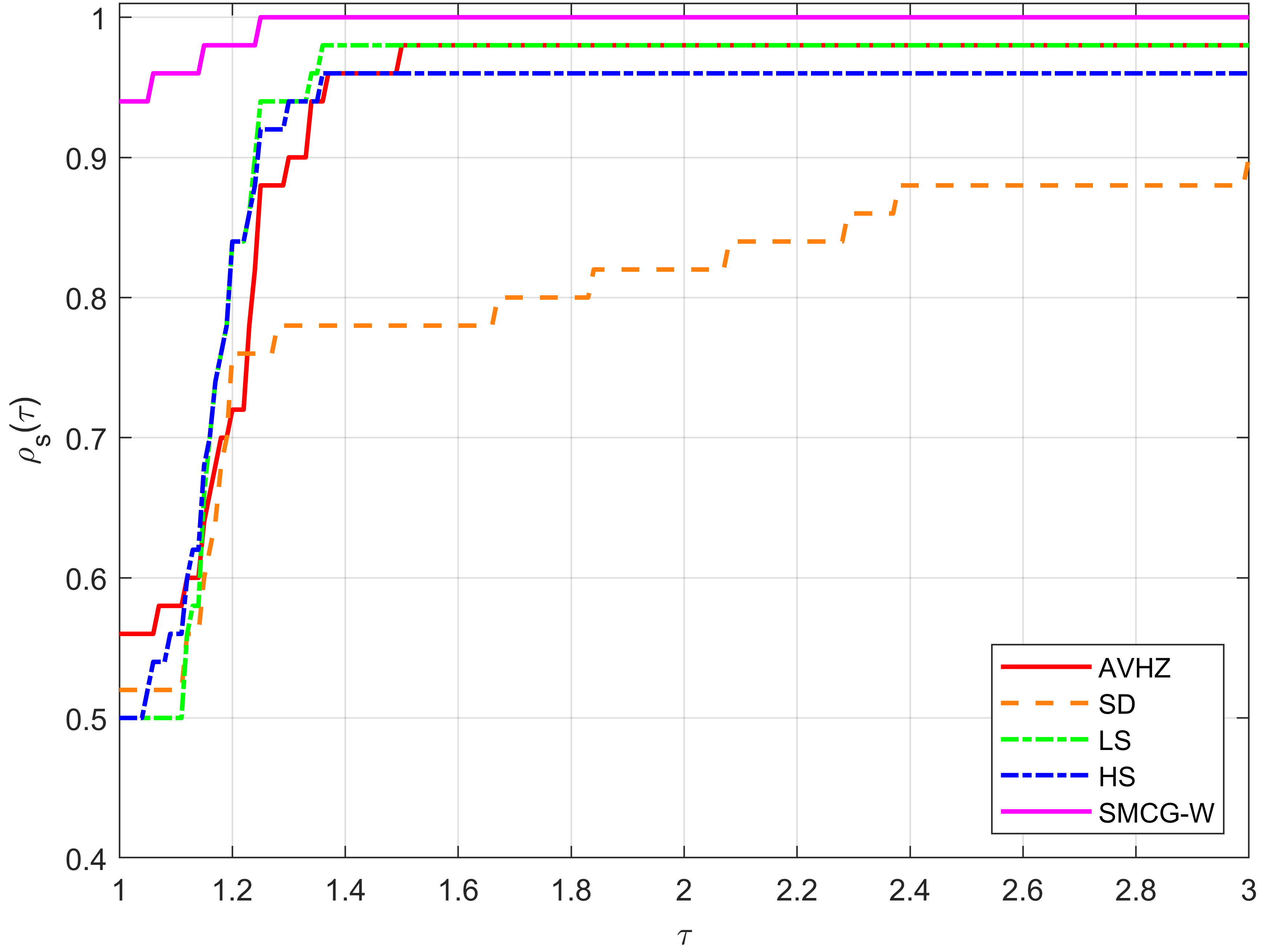}
			\caption{Performance in terms of number of iterations}
		\end{subfigure}
		\hfill
		\begin{subfigure}[b]{0.45\textwidth}
			\includegraphics[width=\textwidth]{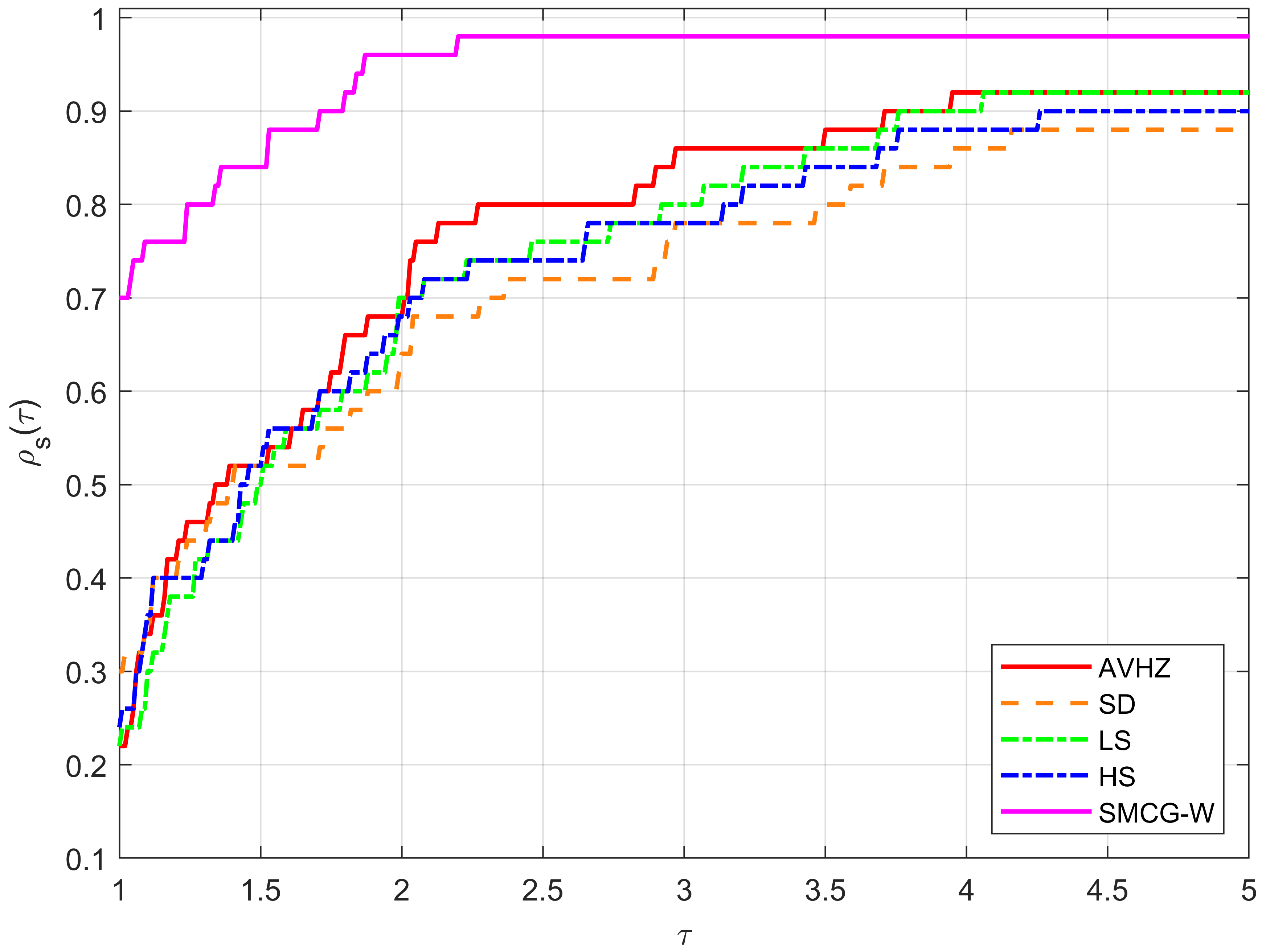}
			\caption{Performance in terms of number of function evaluations}
		\end{subfigure}
		
		\vspace{1em}
		\begin{subfigure}[b]{0.45\textwidth}
			\includegraphics[width=\textwidth]{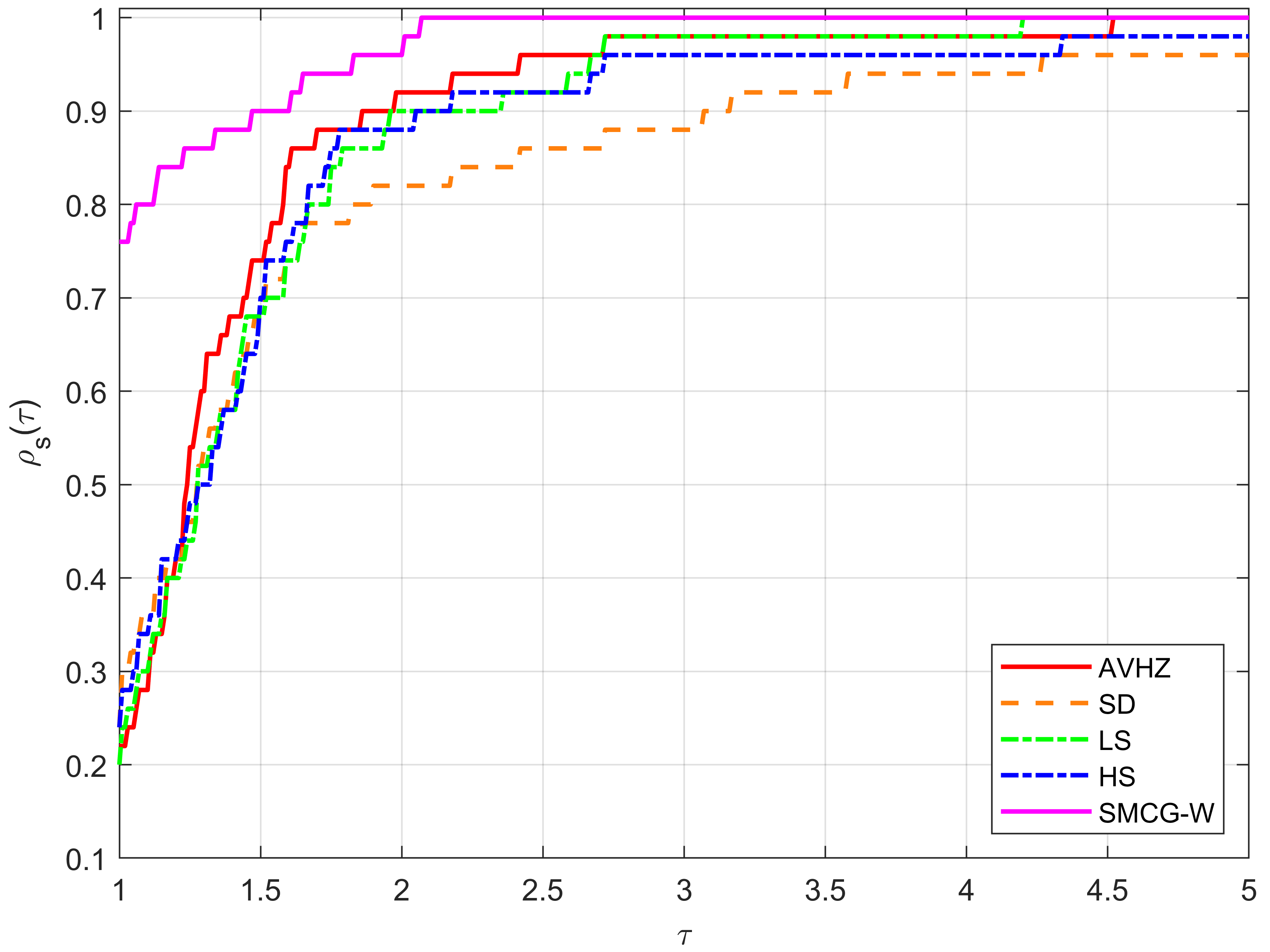}
			\caption{Performance in terms of number of gradient evaluations}
		\end{subfigure}
		\hfill
		\begin{subfigure}[b]{0.45\textwidth}
			\includegraphics[width=\textwidth]{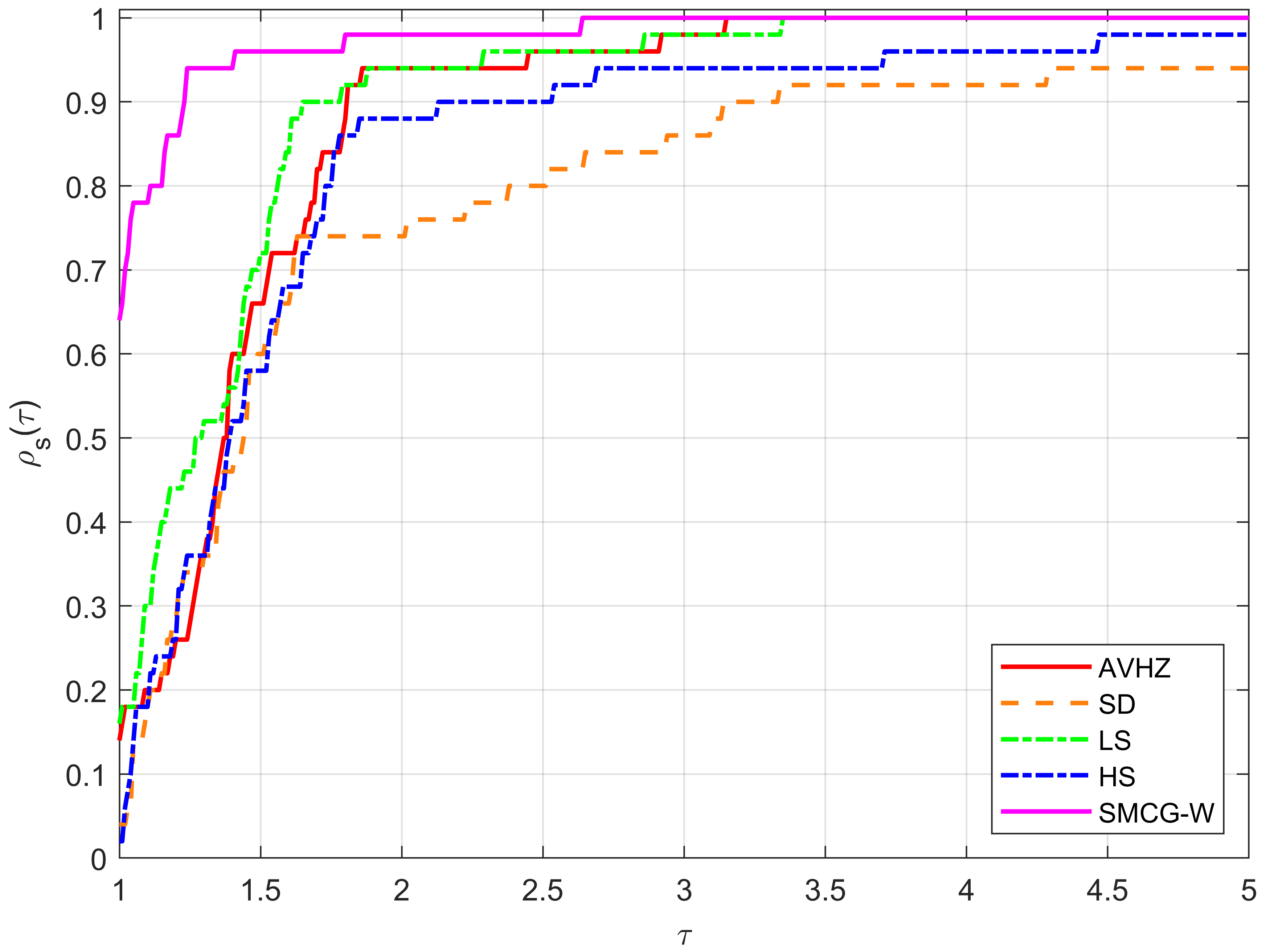}
			\caption{Performance in terms of CPU time}
		\end{subfigure}
		
		% 直接使用 figure 环境的 \caption
		\caption{Performance profiles using 100 initial points for each test problem in Table~\ref{tab:test_problems}.}
		\label{fig:algorithm-comparison}
	\end{figure}

\hspace{2em}Figure~\ref{fig:algorithm-comparison} depicts the performance profiles of the SMCG-W, AVHZ, HS+, LS+, and SD methods with respect to IT, NF, NG, and CPU. At $\tau=1$, SMCG-W attains the value on approximately 94\%, 70\%, 76\%, and 64\% of the problems for these four measures, respectively. Its profiles lie above those of the other methods over the plotted range, with the clearest differences near $\tau=1$.

\label{chg:quality-start}
\hspace{2em}We assess the quality of the approximate Pareto fronts produced by the tested algorithms using four standard performance metrics: Purity, Hypervolume, Spread $\Gamma$, and Spread $\Delta$. Purity measures how much of the common reference front a method recovers \cite{cu2011}. The Hypervolume metric characterizes the volume of the objective space dominated by the approximate Pareto front with respect to a reference point \cite{ansary2023}. The two Spread metrics evaluate the spacing and boundary coverage of the approximate front \cite{cu2011,miglierina2008box,hu2024alternative}.

\hspace{2em}Let $P$ denote the set of test problems, and let $S$ denote the set of compared algorithms. For a given problem $p\in P$ and an algorithm $s\in S$, let $F_{p,s}$ represent the approximate Pareto front obtained by algorithm $s$. It consists of the distinct nondominated objective vectors from successful runs, evaluated with the original mapping $F$. A reference Pareto front $F_p$ is constructed by taking the union $\bigcup_{s\in S}F_{p,s}$ of the approximate fronts generated by all evaluated algorithms and retaining the nondominated vectors.

\hspace{2em}Purity metric: For a given algorithm $s$ and a test problem $p$, the Purity ratio measures the proportion of reference points in $F_p$ contributed by algorithm $s$. It is defined by
\begin{align*}
	\bar{t}_{p,s} = \frac{|F_{p,s} \cap F_p|}{|F_p|},
\end{align*}
where $|\cdot|$ denotes the cardinality of a set. Since lower metric values indicate better performance in the profiles, we use the reciprocal $t_{p,s}=1/\bar{t}_{p,s}$ and set $t_{p,s}=+\infty$ when $\bar{t}_{p,s}=0$.

\hspace{2em}Hypervolume metric: The same evaluation region is used for all algorithms. We define a global reference point $P^{\rm ref}\in\mathbb R^m$ and a global ideal point $P^{\rm iv}\in\mathbb R^m$, whose $j$-th components are determined by the extremes of the reference front, $P_j^{\rm ref}=\max_{z\in F_p}z_j$ and $P_j^{\rm iv}=\min_{z\in F_p}z_j$. We generate 10,000 uniformly distributed points within the hyperrectangle bounded by $P^{\rm iv}$ and $P^{\rm ref}$. The same sample is used for all methods on a given problem. The normalized Hypervolume is estimated as $hv_{p,s}=P_{\rm dom}/10000$, where $P_{\rm dom}$ is the number of sampled points dominated by at least one vector in $F_{p,s}$, with dominance understood componentwise and strict in at least one component. For the performance profiles, we use $t_{p,s}=1/hv_{p,s}$ and set $t_{p,s}=+\infty$ when $hv_{p,s}=0$.

\hspace{2em}Spread metrics: To compute the spread, the $N$ vectors in $F_{p,s}$ are sorted independently for each objective. For $j\in\{1,\dots,m\}$, let $x_{1,j},\dots,x_{N,j}$ be the corresponding solutions, ordered so that $F_j(x_{1,j})\leq\cdots\leq F_j(x_{N,j})$. Let $x_{0,j}^{\rm ext}$ and $x_{N+1,j}^{\rm ext}$ denote solutions whose objective vectors attain the minimum and maximum in coordinate $j$ on the reference front $F_p$.

\hspace{2em}We define the consecutive objective distances as $\varrho_{i,j}=F_j(x_{i+1,j})-F_j(x_{i,j})$ for $i\in\{1,\dots,N-1\}$. The distances to the reference extremes are $\varrho_{0,j}=\textcolor{blue}{|}F_j(x_{1,j})-F_j(x_{0,j}^{\rm ext})\textcolor{blue}{|}$ and $\varrho_{N,j}=\textcolor{blue}{|}F_j(x_{N+1,j}^{\rm ext})-F_j(x_{N,j})\textcolor{blue}{|}$. For $N\geq2$, let $\bar\varrho_j$ denote the average of the consecutive distances $\varrho_{i,j}$ for $i\in\{1,\dots,N-1\}$. The two Spread metrics are given by
\begin{align*}
\Gamma_{p,s} = \max_{j \in \{1,\dots,m\}} \left( \max_{i \in \{0,\dots,N\}} \varrho_{i,j} \right),\;\;
	\Delta_{p,s} = \max_{j \in \{1,\dots,m\}} \left( \frac{\varrho_{0,j} + \varrho_{N,j} + \sum_{i=1}^{N-1} |\varrho_{i,j} - \bar{\varrho}_j|}{\varrho_{0,j} + \varrho_{N,j} + (N-1)\bar{\varrho}_j} \right).
\end{align*}
For the performance profile analysis, we directly assign $t_{p,s} = \Gamma_{p,s}$ and $t_{p,s} = \Delta_{p,s}$, as lower values inherently indicate a more uniformly distributed and well-extended Pareto front.

For singleton fronts, $\Gamma$ uses the two endpoint gaps and $\Delta$
is unavailable. Unavailable values have infinite cost. When the best
Spread cost is zero, zero costs receive ratio one and all others
receive infinite ratios. Purity and $\Gamma$ use all 50 problems.
For MGH27-1, MGH27-2, and MGH27-3 (Problems 42--44), the reference
front has zero range in at least one objective, so the reference
box has zero volume. These problems are omitted from the normalized
Hypervolume comparison. We use the same set of 47 problems for $\Delta$.

\begin{figure}[htbp]
		\centering
		\begin{subfigure}[b]{0.45\textwidth}
			\includegraphics[width=\textwidth]{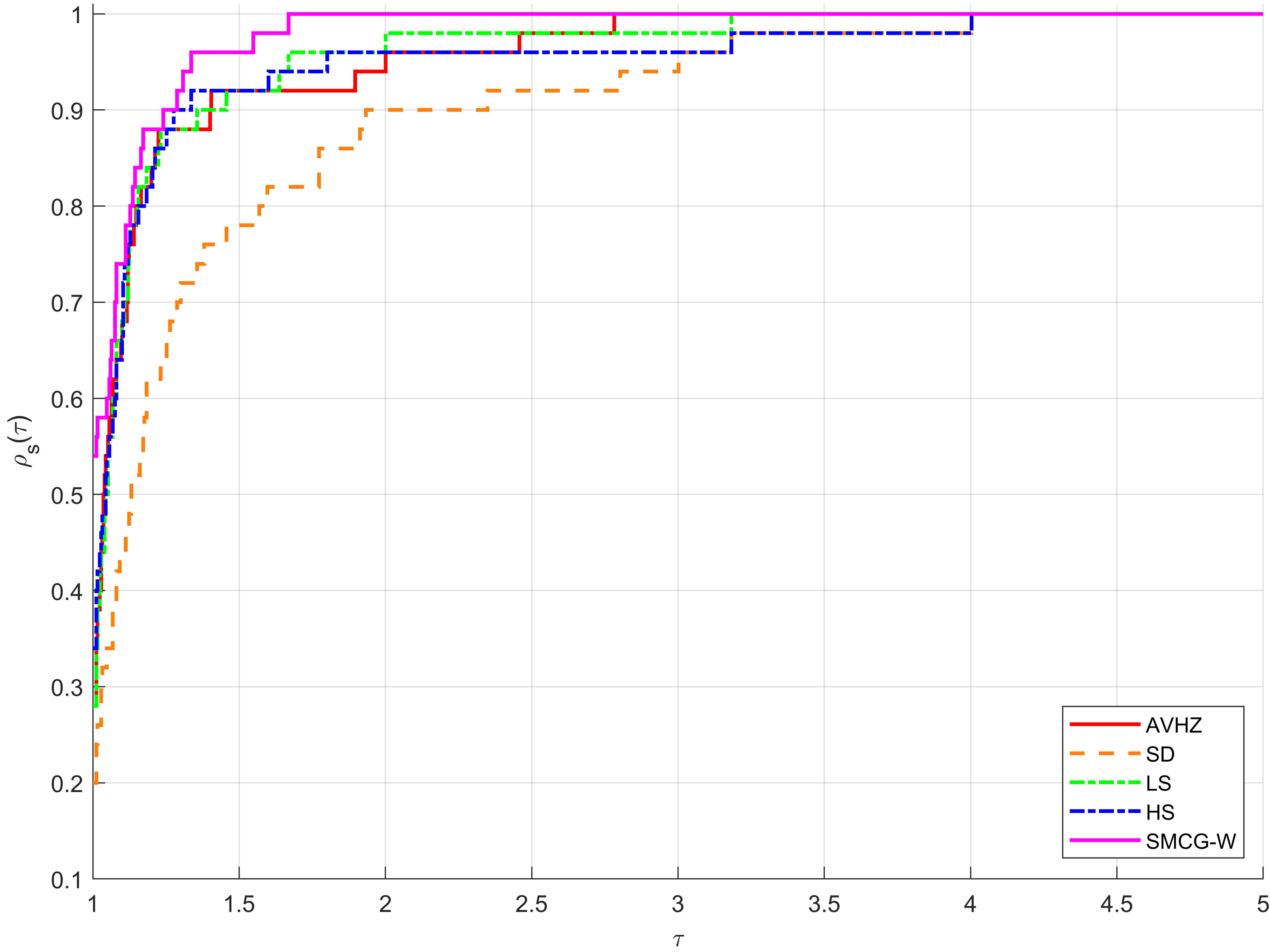}
			\caption{Purity}
		\end{subfigure}
		\hfill
		\begin{subfigure}[b]{0.45\textwidth}
			\includegraphics[width=\textwidth]{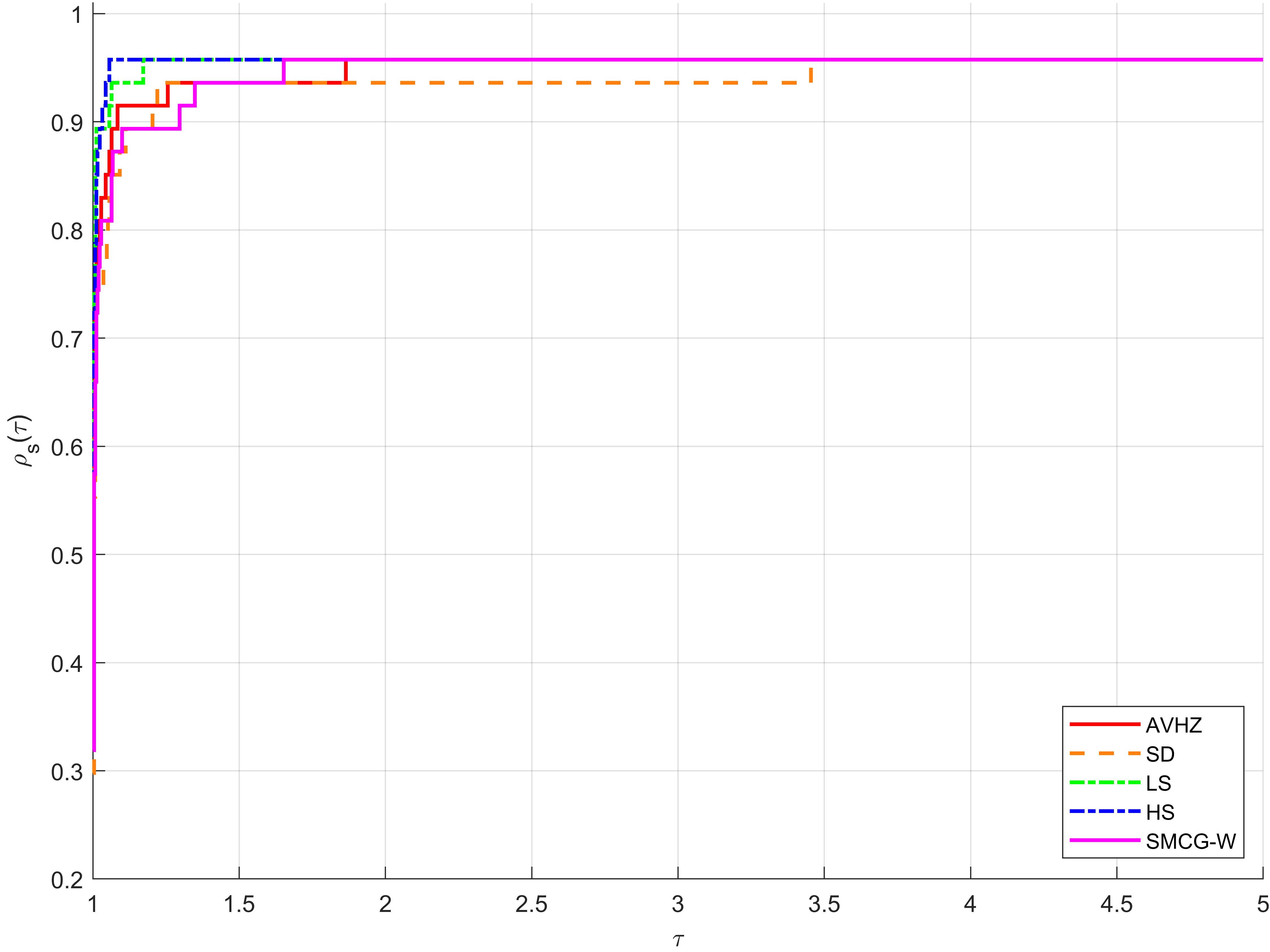}
			\caption{Hypervolume}
		\end{subfigure}
        
		\vspace{1em}
		\begin{subfigure}[b]{0.45\textwidth}
        \includegraphics[width=\textwidth]{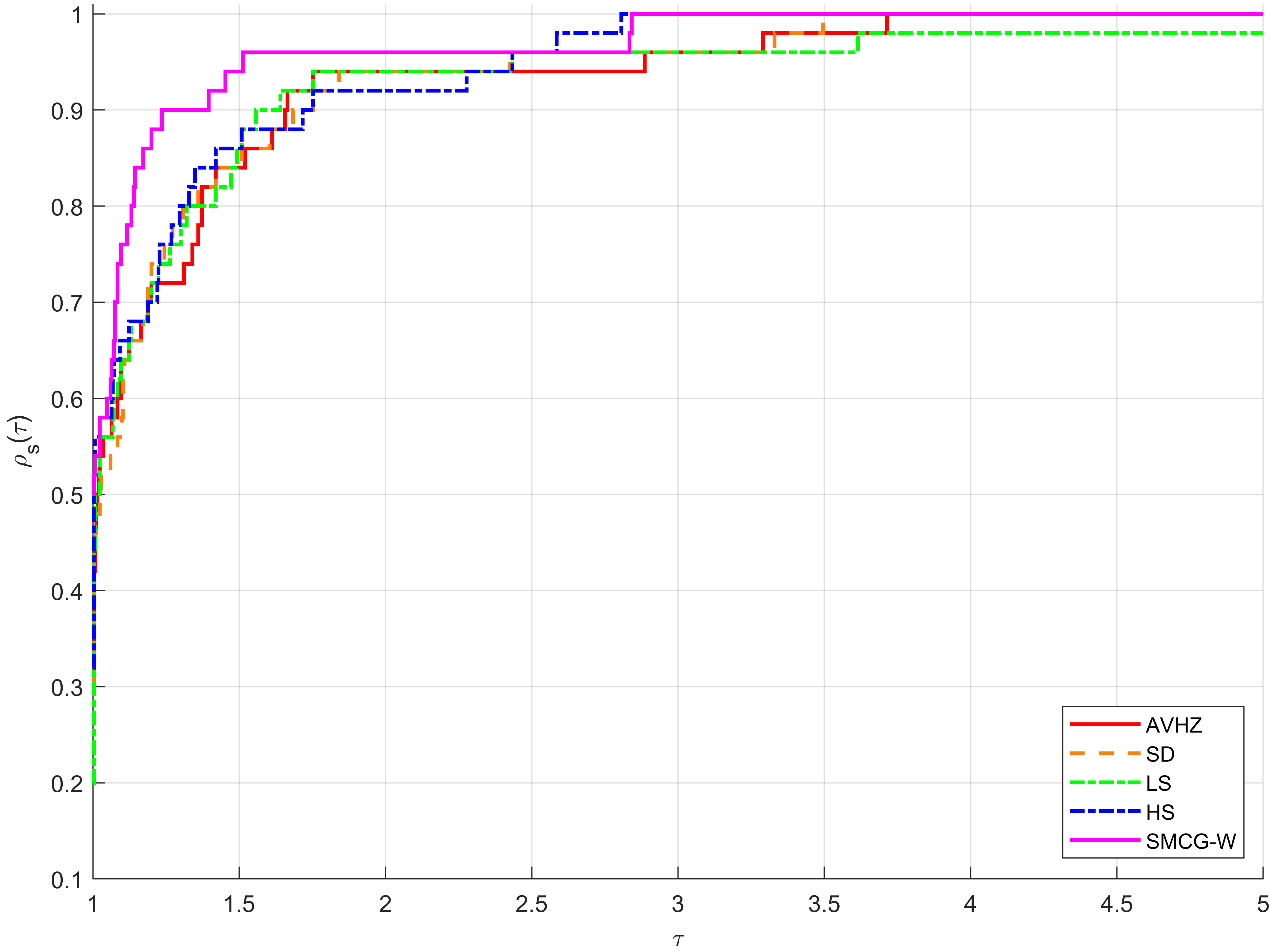}
			\caption{Spread $\Gamma$}
		\end{subfigure}
		\hfill
		\begin{subfigure}[b]{0.45\textwidth}
        \includegraphics[width=\textwidth]{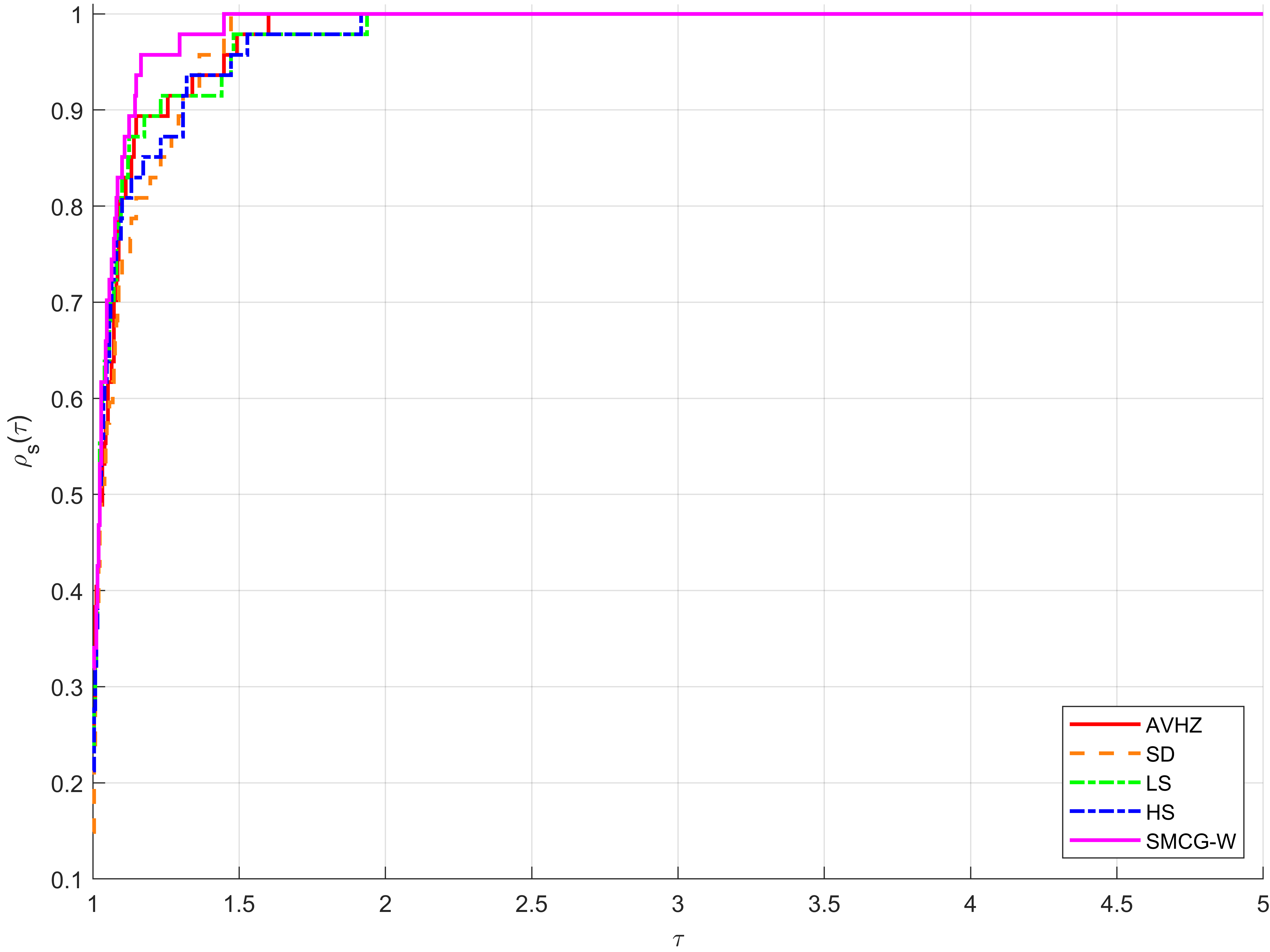}
			\caption{Spread $\Delta$}
		\end{subfigure}
        
		% 直接使用 figure 环境的 \caption
		\caption{Metric performance profiles for Purity, Hypervolume, Spread $\Gamma$, and Spread $\Delta$.}
        \label{chg:quality-end}
		\label{fig:quality-profiles}
    \end{figure}

\hspace{2em}Figure~\ref{fig:quality-profiles} depicts the solution-quality profiles. For Purity, Spread $\Gamma$, and Spread $\Delta$, SMCG-W has the highest profile at $\tau=1$, with proportions of approximately 54\%, 50\%, and 32\%, respectively. For Hypervolume, HS+ and LS+ attain the best estimates on more problems than SMCG-W. The five Hypervolume profiles level off at $45/47$ because all methods have zero estimates and infinite performance ratios on two of the 47 problems.

\begin{figure}[htbp]
		\centering  % 让 figure 内容居中
		% 第一行子图
		\begin{subfigure}[b]{0.45\textwidth}
			\includegraphics[width=\textwidth]{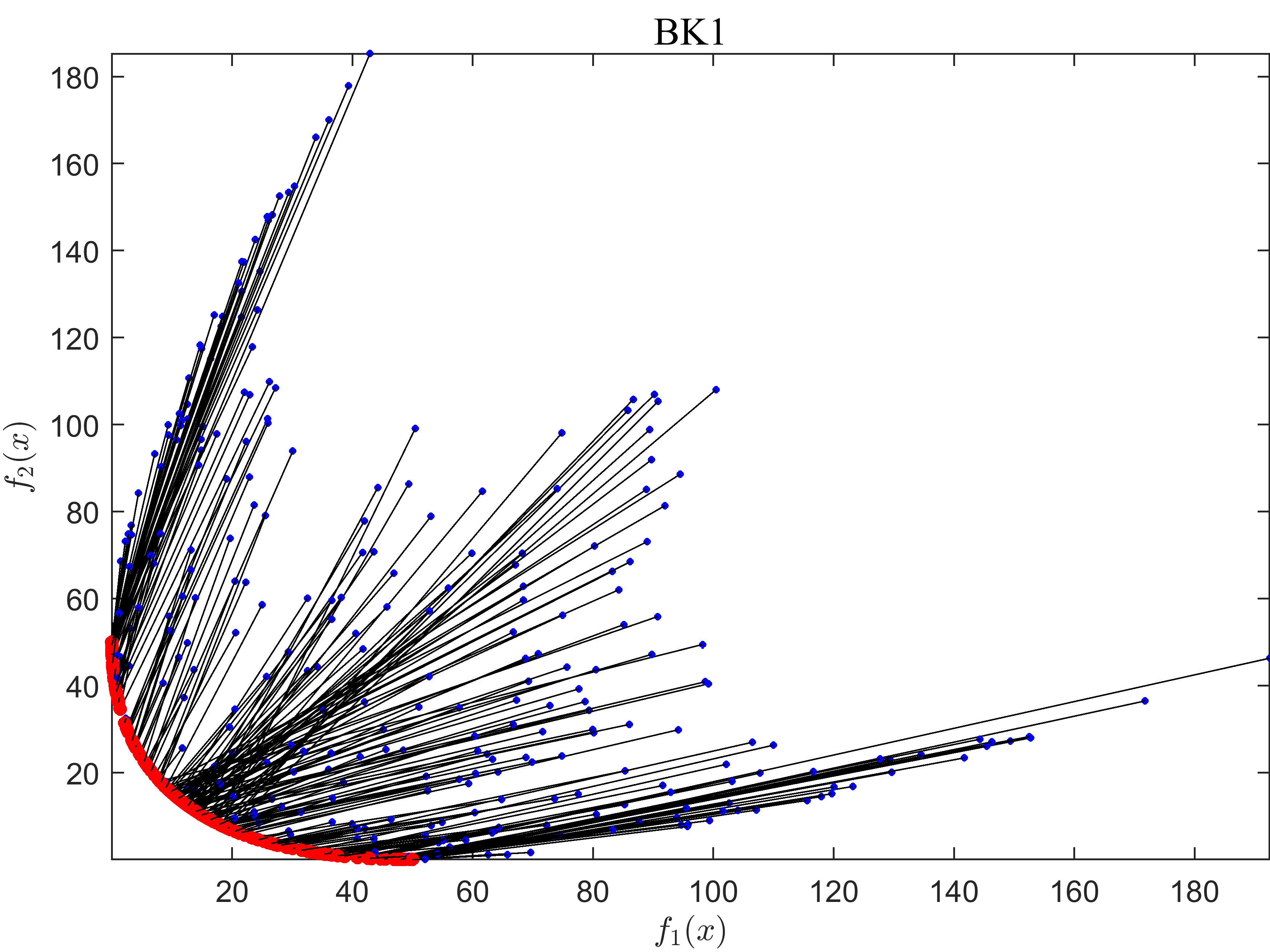}
		\end{subfigure}
		\hfill
		\begin{subfigure}[b]{0.45\textwidth}
			\includegraphics[width=\textwidth]{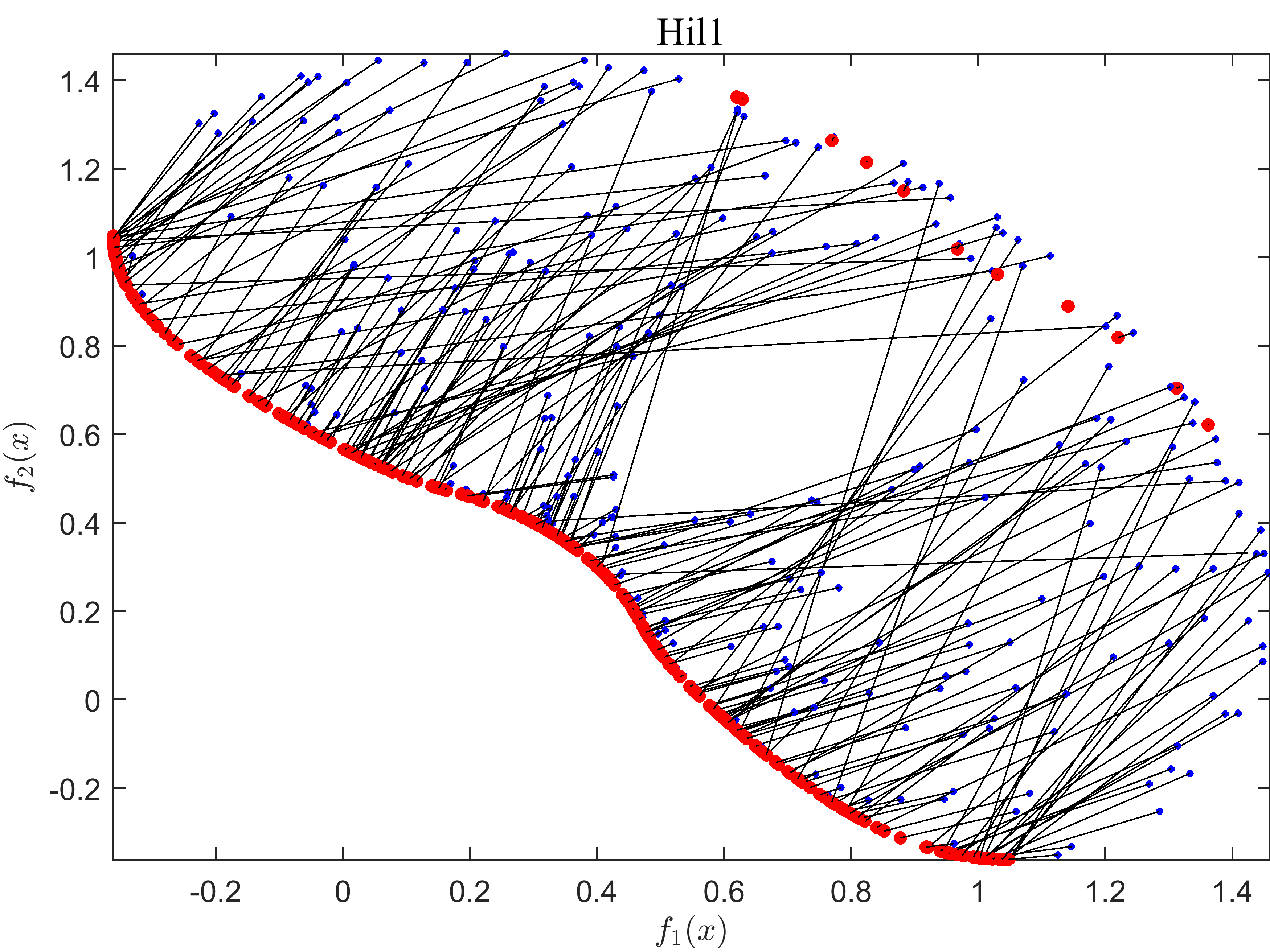}
		\end{subfigure}
		
		\vspace{1em} % 增加垂直间距
		% 第二行子图
		\begin{subfigure}[b]{0.45\textwidth}
			\includegraphics[width=\textwidth]{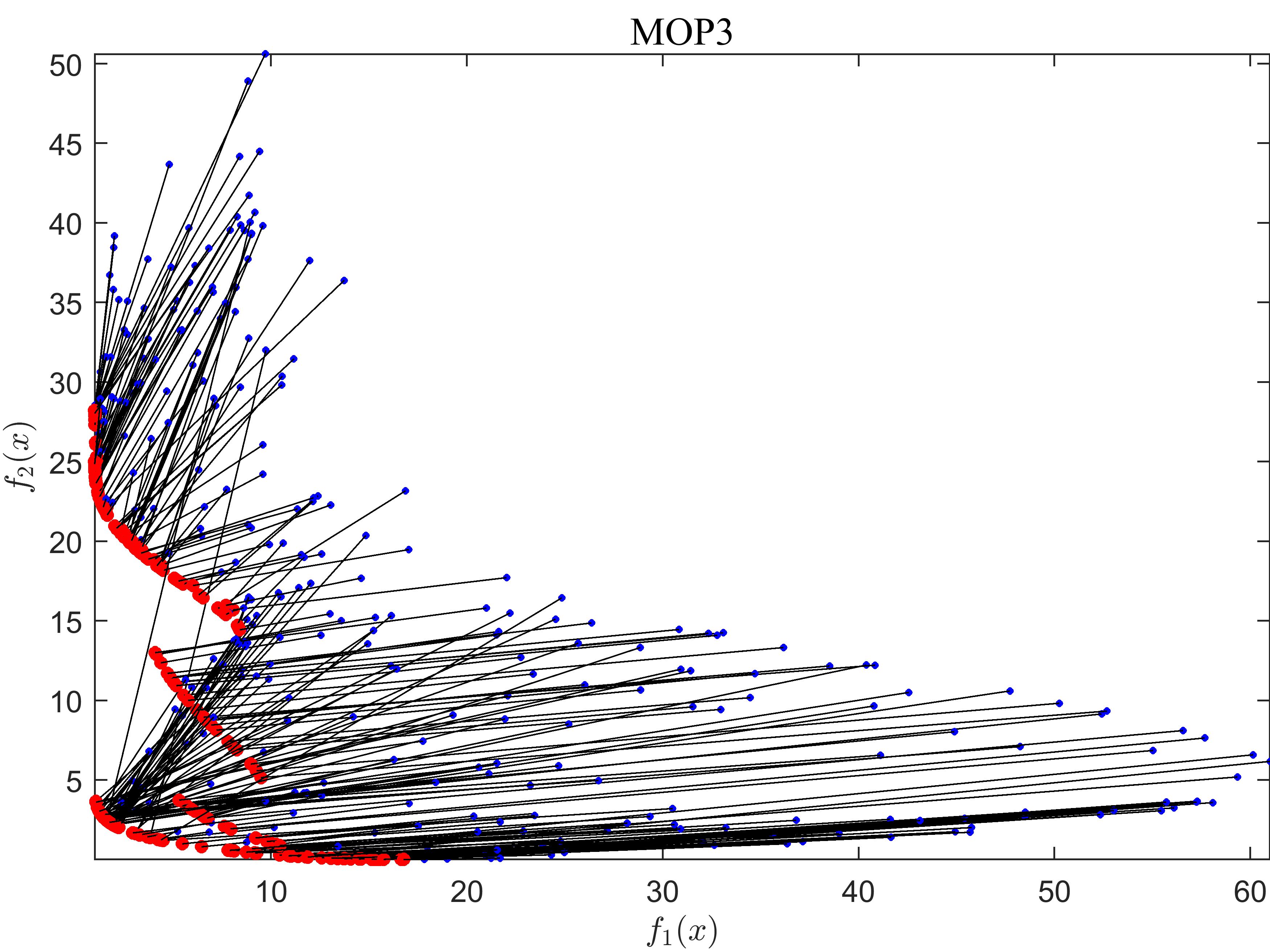}
		\end{subfigure}
		\hfill
		\begin{subfigure}[b]{0.45\textwidth}
			\includegraphics[width=\textwidth]{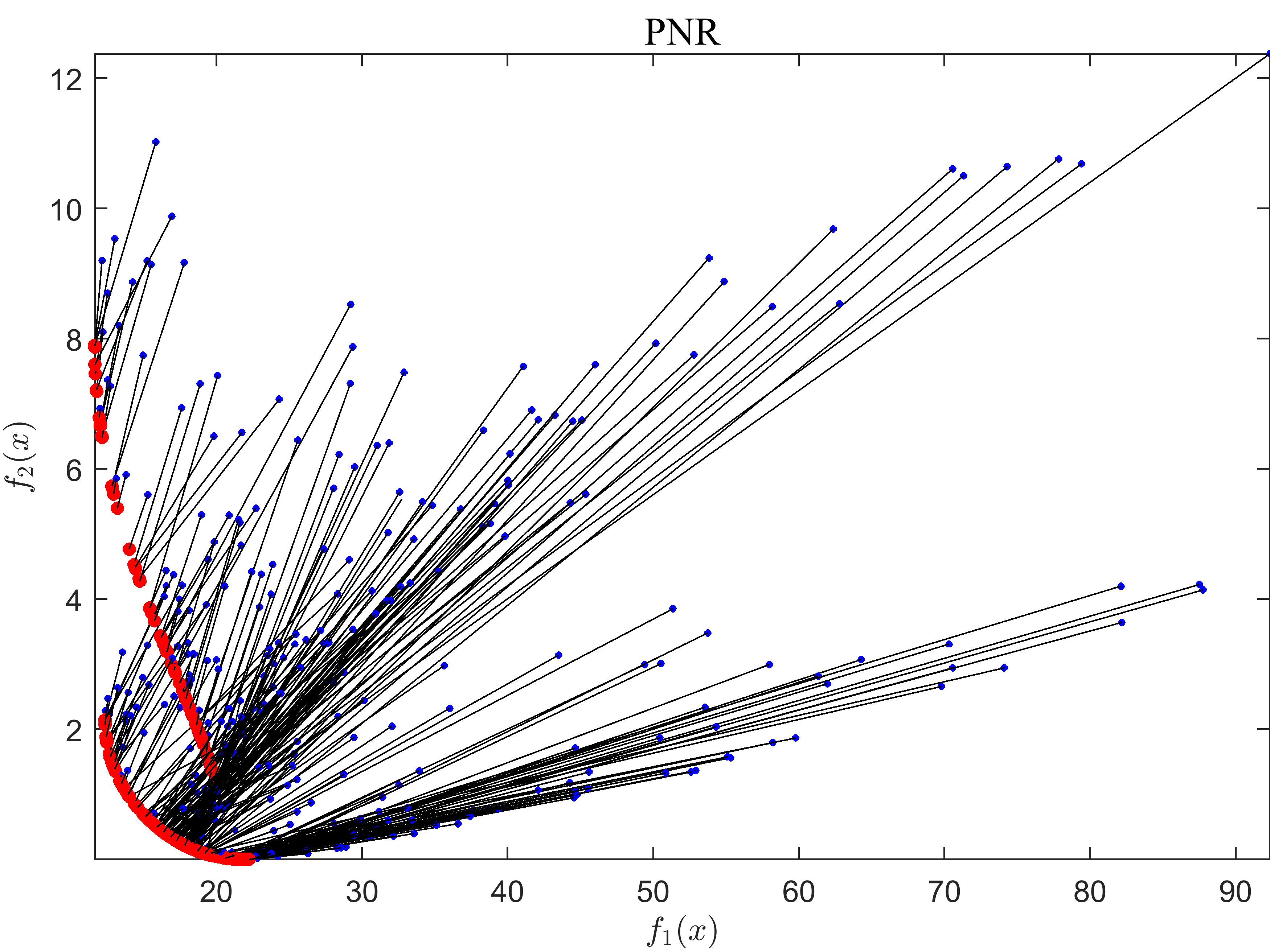}
		\end{subfigure}
		
		\vspace{1em} % 增加垂直间距
		% 第三行子图
		\begin{subfigure}[b]{0.45\textwidth}
			\includegraphics[width=\textwidth]{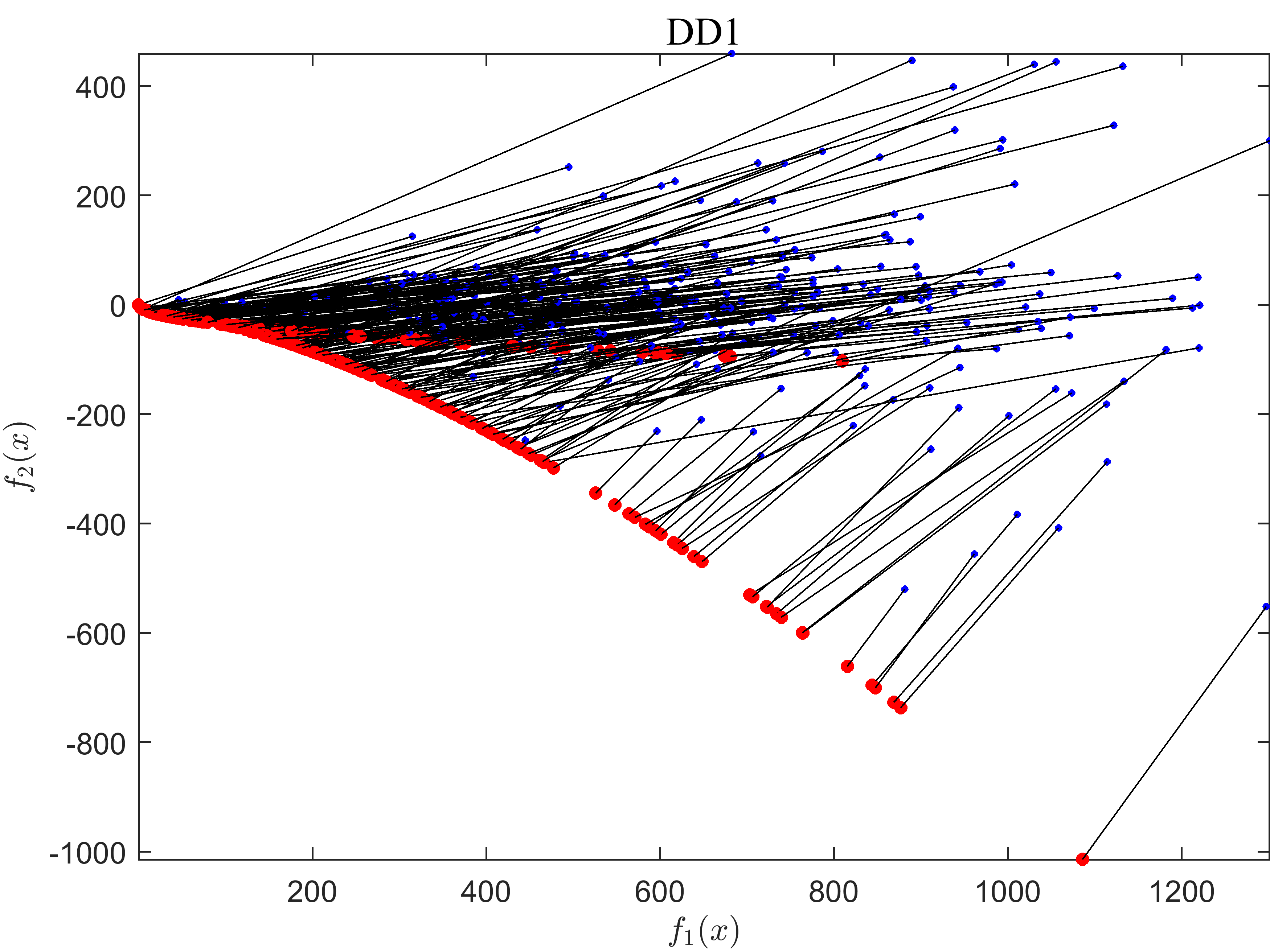}
		\end{subfigure}
		\hfill
		\begin{subfigure}[b]{0.45\textwidth}
			\includegraphics[width=\textwidth]{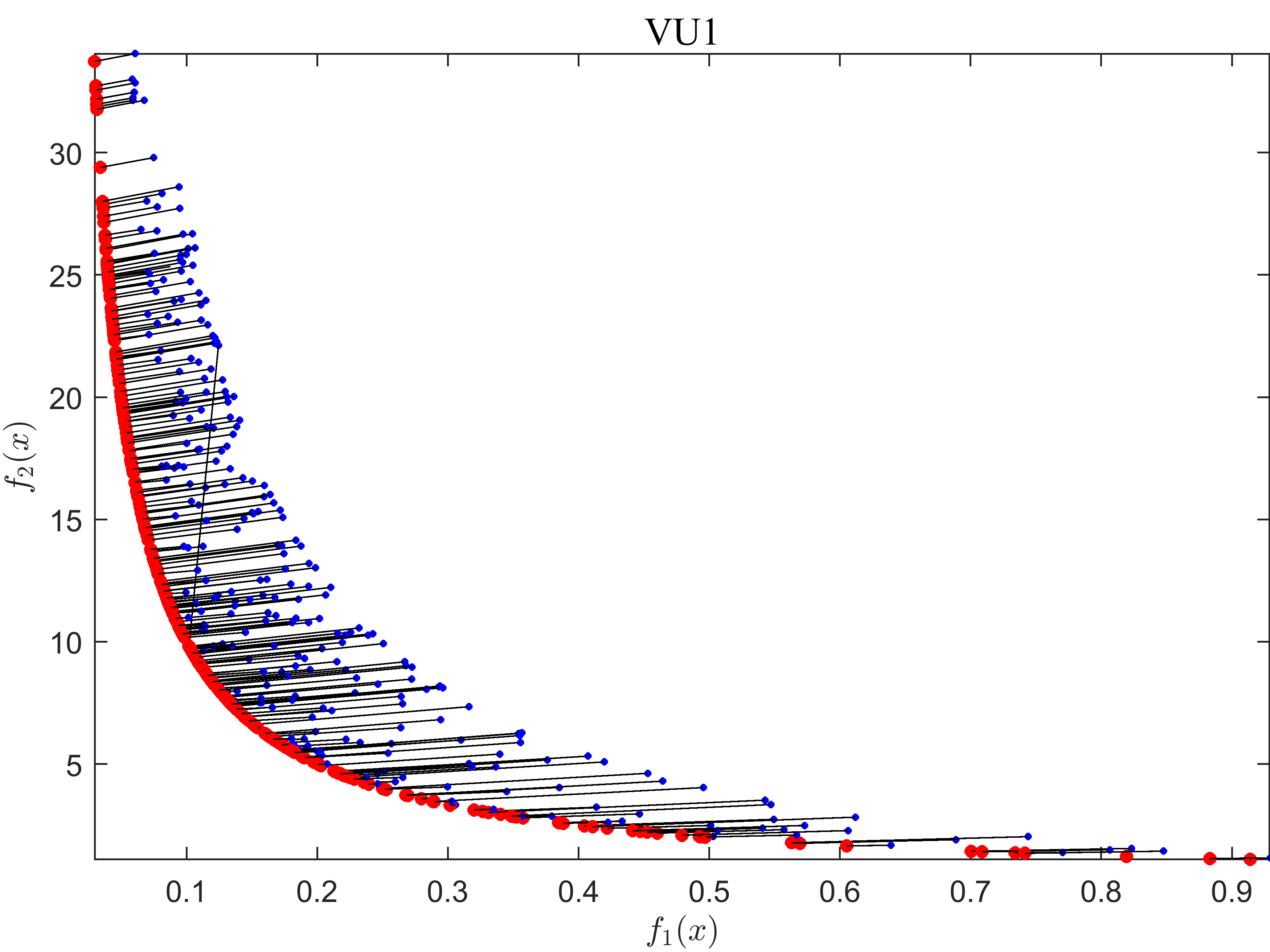}
		\end{subfigure}
		
		% 直接用 figure 环境的 \caption，无需 \captionof
		\caption{Image sets and value spaces generated by Algorithm~\ref{alg3} using 300 initial points for BK1, Hil1, MOP3, PNR, DD1, and VU1.}
		\label{fig:pareto-two}
	\end{figure}

\begin{figure}[htbp]
		\centering  % 让 figure 内容居中
		% 第一行子图
		\begin{subfigure}[b]{0.45\textwidth}
			\includegraphics[width=\textwidth]{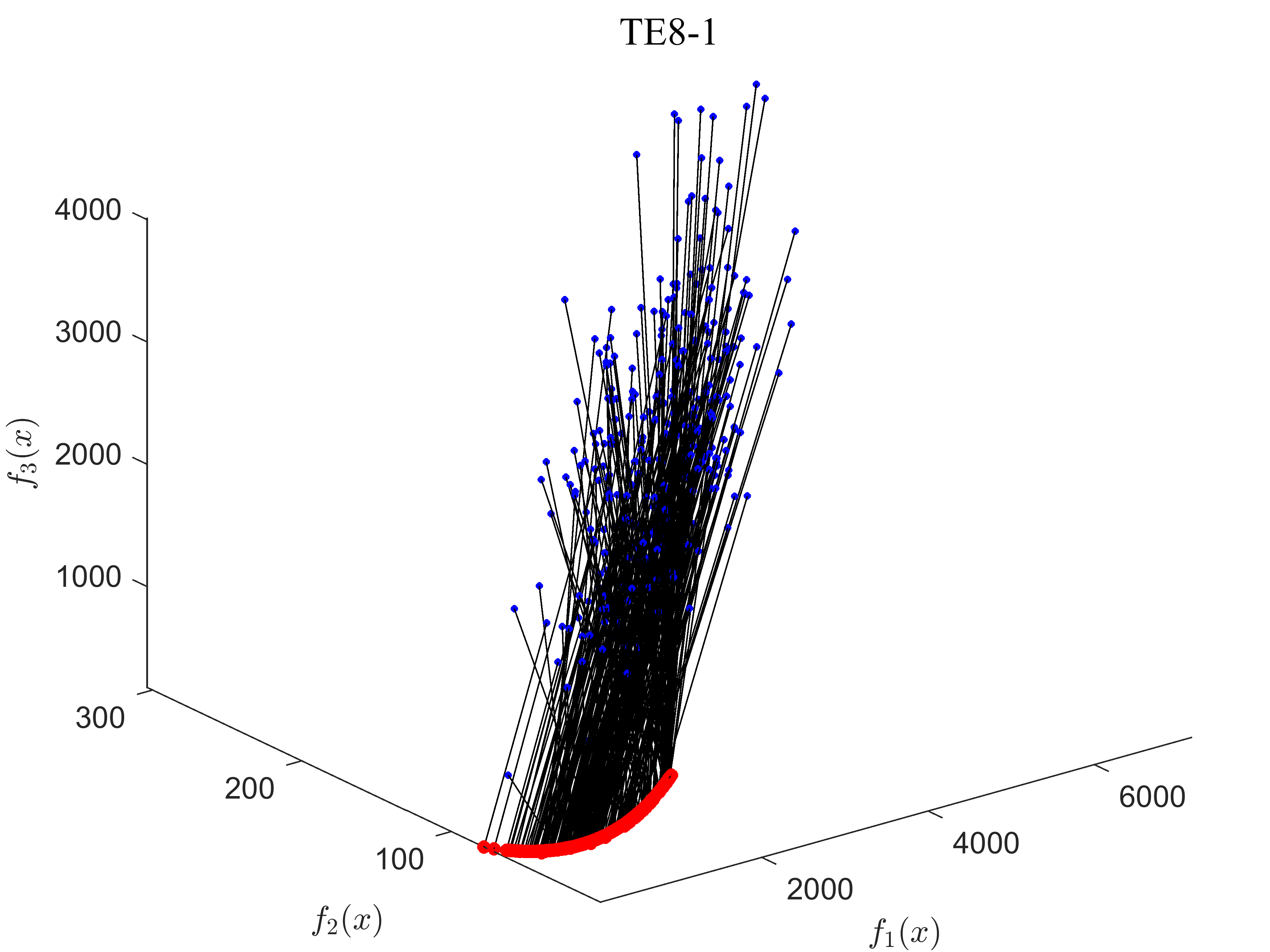}
		\end{subfigure}
		\hfill
		\begin{subfigure}[b]{0.45\textwidth}
			\includegraphics[width=\textwidth]{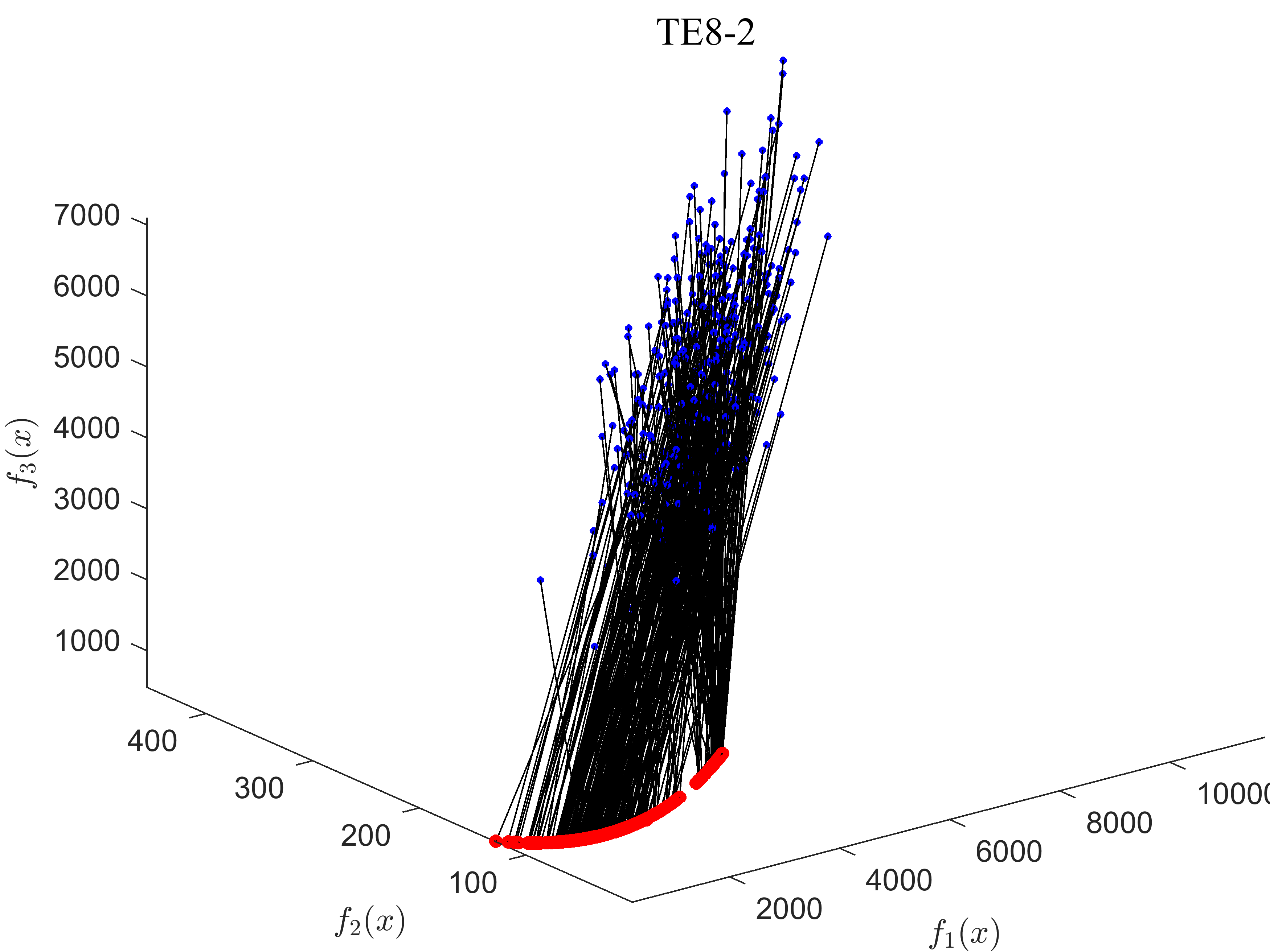}
		\end{subfigure}
		
		\vspace{1em} % 增加垂直间距
		% 第二行子图
		\begin{subfigure}[b]{0.45\textwidth}
			\includegraphics[width=\textwidth]{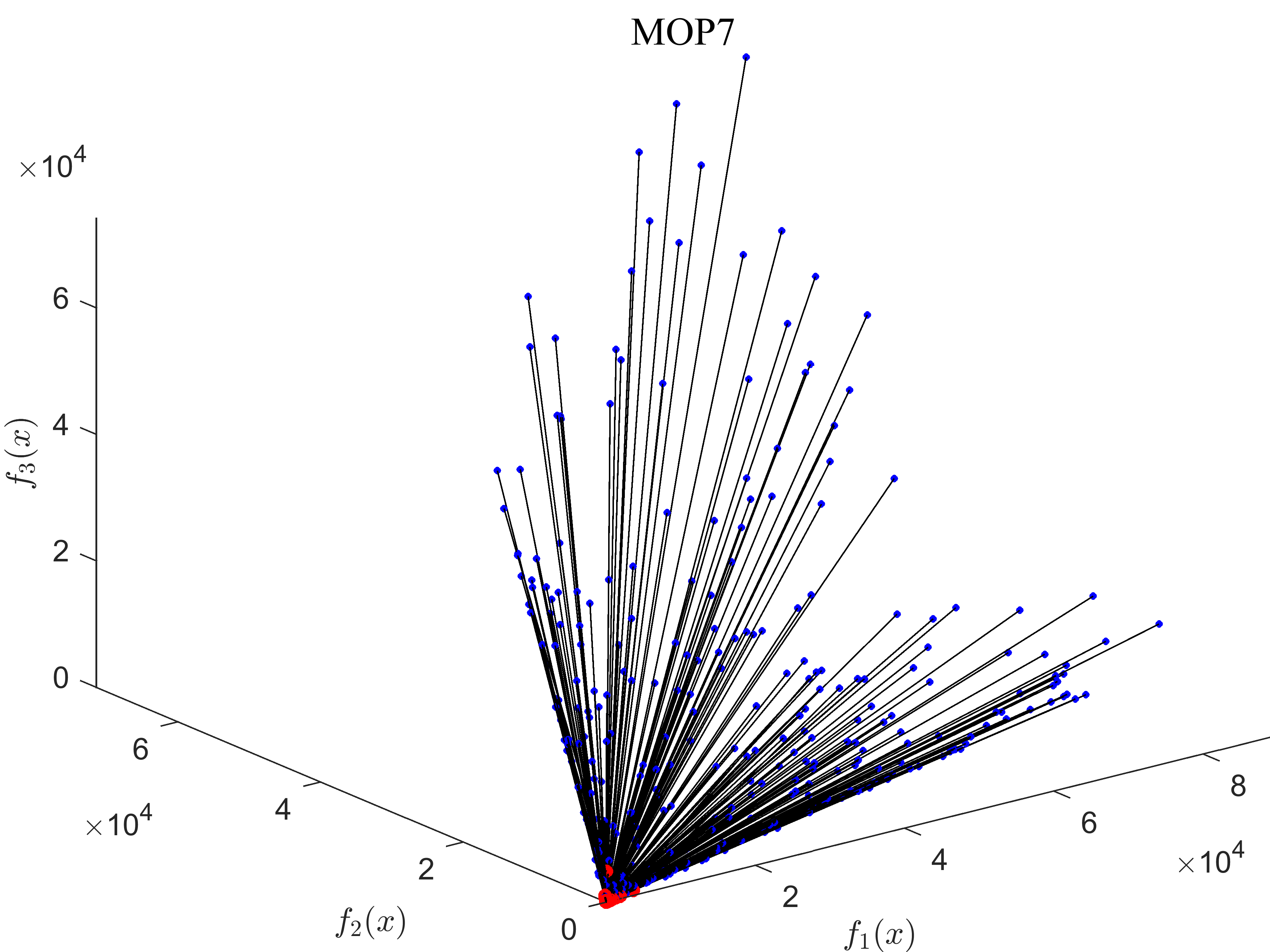}
		\end{subfigure}
		\hfill
		\begin{subfigure}[b]{0.45\textwidth}
			\includegraphics[width=\textwidth]{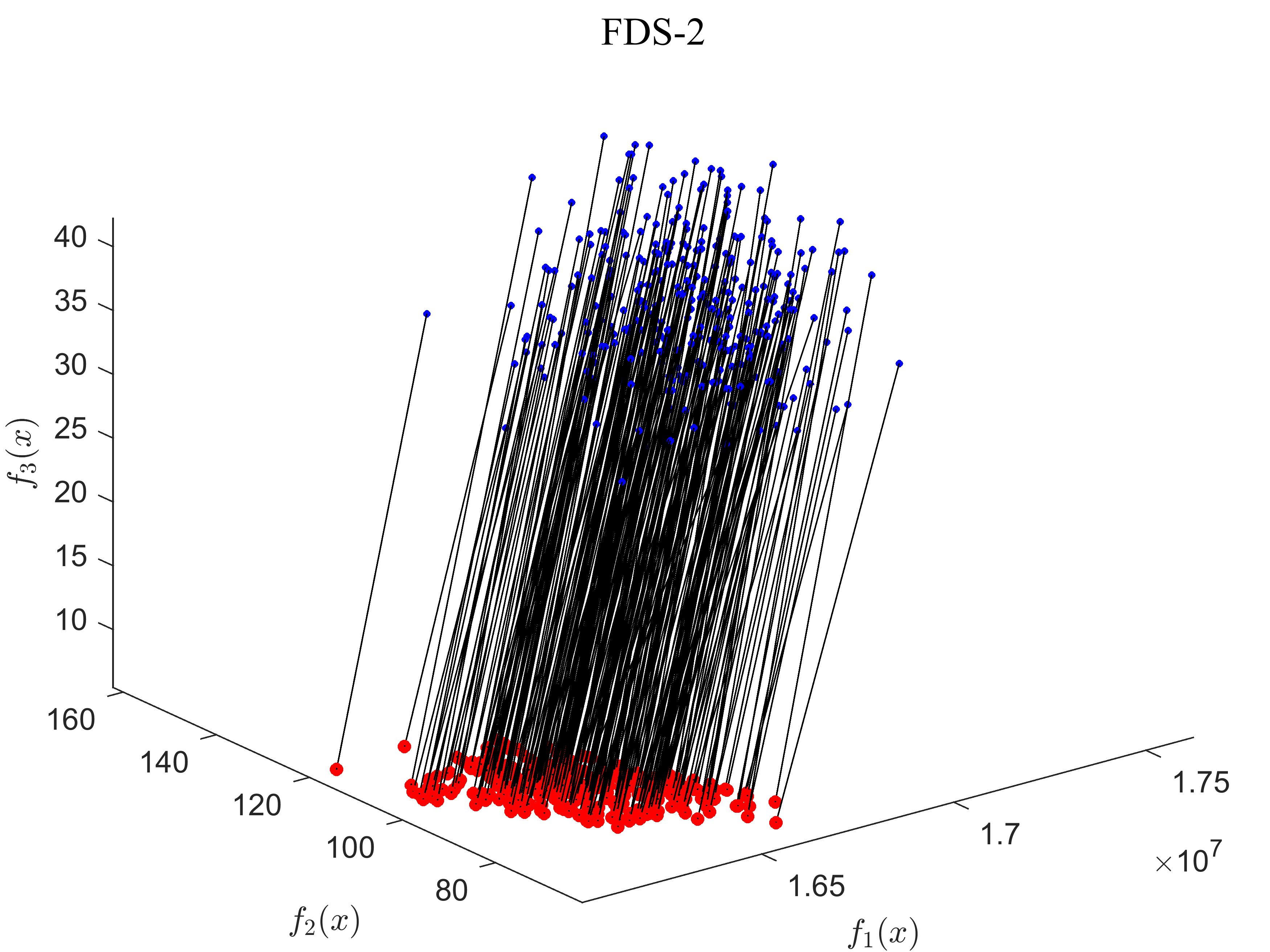}
		\end{subfigure}
		
		% 直接用 figure 环境的 \caption，无需 \captionof
		\caption{Image sets and value spaces generated by Algorithm~\ref{alg3} using 300 initial points for TE8-1, TE8-2, MOP7, and FDS-2.}
		\label{fig:pareto-three}
	\end{figure}

\hspace{2em}To visualize the Pareto fronts generated by the SMCG-W method, we selected 10 representative test problems comprising both bi-objective and tri-objective instances. For each problem, the algorithm was run 300 times from initial points uniformly sampled within the given box constraints. The initial and final objective vectors are marked as blue and red dots, respectively. Each black segment joins an initial objective vector to the final vector of the same run. Figures~\ref{fig:pareto-two} and \ref{fig:pareto-three} display the results for the bi-objective (BK1, Hil1, MOP3, PNR, DD1, VU1) and tri-objective (TE8-1, TE8-2, MOP7, FDS-2) problems, respectively.

\FloatBarrier

\label{chg:experiment-end}

\section{Conclusion}
\label{chg:conclusion}
In this paper, we proposed the SMCG-W method, a nonlinear conjugate gradient method for smooth unconstrained vector optimization. The method extends the scalar subspace minimization framework and combines the subspace update with a modified Liu--Storey update. The subspace direction is a linear combination of the vector steepest descent direction and the previous displacement, with a rule that allows a negative coefficient on the displacement. To reduce the cost of the line search, we develop an initial stepsize strategy based on memoryless BFGS approximations and recent stepsizes. We establish the sufficient descent property and prove global convergence with the strong Wolfe line search. The numerical comparisons showed favorable performance in computational cost, Purity, and the Spread measures. The ablation studies examine the contributions of the direction update and the initial stepsize strategy separately.
	
\hspace{2em}A fundamental open challenge in vector CG methods is generalizing the concept of conjugacy. Specifically, for vector-valued strongly convex quadratic functions, it is unknown whether a sequence of directions can be generated to be mutually conjugate with respect to the associated Hessian matrices. Furthermore, since classical scalar CG methods feature exact finite termination on quadratic models, investigating whether the SMCG framework can achieve a similar property for quadratic vector optimization is a valuable direction for future research.
	
\hspace{2em}Besides the above theoretical questions on conjugacy and finite termination, there remain other promising extensions rooted in the ordered structure of vector optimization.
\label{M-chg:reviewer1-future}In light of the cone-order existence and nonsmooth optimality results in \cite{farajzadeh2024,antczak2023,khazayel2022}, extending the present smooth finite-dimensional subspace method to nonsmooth or infinite-dimensional settings is important and interesting, and thus constitutes a major direction for our future research.\\

\noindent\textbf{Declaration of competing interest}\\
	
\hspace{2em}The authors declare that they have no known competing financial interests or personal relationships that could have appeared to influence the work reported in this paper.\\
	
\noindent\textbf{Acknowledgements}\\

\hspace{2em}We would like to thank the editors and anonymous referees.\\

\noindent\textbf{Funding}\\
	
\hspace{2em} This research is supported by the National Science Foundation of China (Nos. 12261019, \allowbreak{12161053}, \allowbreak{12571329}), and Guizhou Provincial Key Laboratory of Applied Mathematics and Computing Power Algorithms (Qiankehe Platform ZSYS[2025]039).\\
	
\noindent\textbf{Data availability}\\

\label{chg:m4}
\hspace{2em}The study generates numerical data from published test
problems. The MATLAB implementations, saved initial-point matrices,
parameter settings, and evaluation scripts are maintained with the
experimental files. These materials and the corresponding numerical
data are available from the corresponding author on reasonable
request. The materials include the numerical records used to produce the
performance profiles and branch-frequency table.
\\
	
\noindent\textbf{CRediT authorship contribution statement}\\
	
\textbf{Can He:} Writing - original draft, Investigation, Formal analysis, Conceptualization, Visualization. 
\textbf{Zexian Liu:} Writing - review \& editing, Conceptualization, Validation, Software, Methodology, Funding acquisition, Resources, Supervision, Validation.

\end{document}